\documentclass[11pt]{article}
\usepackage{layout,graphicx,amsmath,amsthm,amssymb,euscript,enumerate,enumitem,mathrsfs,mathtools}

\usepackage{caption}
\usepackage{subcaption}

\usepackage{lipsum}
\usepackage[numbers]{natbib} 
\numberwithin{equation}{section}
\usepackage{color}
\usepackage[normalem]{ulem}

\definecolor{webgreen}{rgb}{0,.5,0}
\definecolor{webbrown}{rgb}{.8,0,0}
\definecolor{emphcolor}{rgb}{0.95,0.95,0.95}
\definecolor{webblack}{rgb}{0.0,0.0,0.0}

\usepackage{blindtext} 
\usepackage{scrextend}

\addtokomafont{labelinglabel}{\sffamily}

\usepackage[margin=1.2in]{geometry}
\theoremstyle{plain}
\newtheorem{teor}{Theorem}[section]

\newtheorem{prop}[teor]{Proposition}
\newtheorem{lema}[teor]{Lemma}

\newtheorem{rem}[teor]{Remark}

\newtheoremstyle{hyp}{}{}{\itshape}{}{}{}{3pt}{}
\theoremstyle{hyp}

\newcommand{\tmf}{\mathpzc{f}}

\newcommand{\br}{\mathbf{b}}

\DeclareMathAlphabet{\mathpzc}{OT1}{pzc}{m}{it}

\DeclareMathOperator{\hol}{C}

\DeclareMathOperator{\expo}{e}

\DeclareMathOperator*{\argmax}{argmax}

\newif\ifshowrevisions
\showrevisionstrue

\newcommand{\mathbbm}[1]{\mathbb{#1}}
\newcommand{\E}{\mathbbm{E}}
\newcommand{\tmt}{\mathpzc{t}}
\newcommand{\tms}{\mathpzc{s}}

\newcommand{\uno}{\mathbf{1}}
\newcommand{\der}{\mathrm{d}}

\newcommand{\Pro}{\mathbbm{P}}
\newcommand{\BE}{\begin{equation*}}
	\newcommand{\A}{\mathcal{A}}
	\newcommand{\EE}{\end{equation*}}
\newcommand {\BA}{\begin{align*}}
	\newcommand{\EA}{\end{align*}}
\newcommand{\eqdef}{\raisebox{0.4pt}{\ensuremath{:}}\hspace*{-1mm}=}

\usepackage{authblk}
\title{{\bf {An Optimal Periodic Dividend and Risk Control Problem for an Insurance Company with Fixed Transaction Costs}}}
\author{{\bf Mark Kelbert}\\
{\bf Aleksandr N. Mingachev}\\
{\bf Harold A. Moreno-Franco}}

\date{}
\begin{document}

\begin{center}
	{\LARGE\bf {An Optimal Periodic Dividend and Risk Control Problem for an Insurance Company with Fixed Transaction Costs}}\\
	\vspace{0.4cm}
	{\large \bf Mark Kelbert}\\
	
	\vspace{0.1cm}
	{\large \bf Aleksandr N. Mingachev}\\
	\vspace{0.1cm}	
	{\large \bf Harold A. Moreno-Franco}\\
	\vspace{0.2cm}
	\small{\it National Research University Higher School of Economics}\\
	{\it Department of Statistics and Data Analysis}\\ 
	{\it Laboratory of Stochastic Analysis and its Applications}\\ 
	{\it Moscow, Russian Federation}
\end{center}

\begin{abstract}
	We consider an insurer whose surplus is described by a controlled diffusion approximation of the Cram\'er--Lundberg model. The insurer continuously chooses the proportion of each claim to retain and may pay dividends only at the arrival times of an independent Poisson process. Each positive dividend reduces the surplus by the gross amount, and shareholders receive that amount less a fixed transaction cost. The objective is to maximize expected discounted net dividends up to ruin over all admissible strategies. Using the associated Hamilton--Jacobi--Bellman equation and a verification argument, we construct an optimal joint dividend and reinsurance strategy in each of the cheap, intermediate, and very expensive reinsurance regimes. The optimal dividend policy is characterized by two distinct thresholds.  At a dividend opportunity, no dividend is paid when the surplus is below the upper threshold.  Otherwise, the insurer pays a dividend that reduces the surplus to the lower threshold. The optimal reinsurance policy is characterized by a non-negative retention threshold. When this threshold is positive, the optimal retention lies strictly between zero and one at positive surplus levels below the threshold. Full retention is optimal at and above the threshold. When reinsurance is sufficiently expensive, the threshold is zero and full retention is optimal at every positive surplus level.
	
\end{abstract}

\section{Introduction}

Dividend policy and reinsurance represent two complementary aspects of surplus management. Dividends transfer accumulated surplus to shareholders, whereas reinsurance reduces the insurer's exposure to claim fluctuations in exchange for premium payments. Considering these decisions jointly is essential because, in the diffusion approximation of the Cram\'er--Lundberg model considered here, the choice of retention level affects both the drift and the volatility of the surplus process, while dividend payments reduce the available surplus. The timing and costs of dividend payments introduce further considerations. Dividend decisions may be restricted to specific opportunities rather than being continuously available, and positive dividend payments may entail fixed transaction costs borne by shareholders. This leads to the problem of maximizing expected discounted net dividends until ruin under joint dividend and reinsurance control.

Consequently, the net reward depends not only on the amounts distributed but also on the timing and frequency of dividend payments. When dividend payments can be made at arbitrary times and no fixed transaction costs are imposed, they may be modeled as singular controls, which may include continuous dividend distributions; see, for example, \cite{HT1999,T2000}. However, when each positive dividend payment incurs a fixed cost, splitting a given amount into increasingly frequent small payments increases the total transaction costs and reduces the net reward received by shareholders. This makes impulse control a natural framework for dividend optimization, in which the insurer chooses both the intervention times and the amounts paid.

In this setting, optimal dividend strategies frequently take the form of two-barrier policies: payments are postponed until the surplus reaches an upper threshold, at which point it is reduced to a lower level. Cadenillas et al. \cite{CCTZ2006} constructed an optimal dividend band strategy together with a feedback risk-control policy for a controlled diffusion. Meng and Siu \cite{MS2011} established the optimality of band-type dividend strategies combined with state-dependent proportional reinsurance under additional solvency constraints. Guan and Liang \cite{GL2014} considered an impulse-control diffusion model combining proportional reinsurance, dividend payments, reinvestment, and fixed and proportional transaction costs, deriving explicit characterizations of the value function and optimal strategies. Wei et al. \cite{WYW2010} established verification and viscosity-solution results for a regime-switching Cram\'er--Lundberg model with proportional reinsurance. More recently, Wang et al. \cite{WXY2026} constructed two-barrier dividend policies and feedback reinsurance controls for a Brownian risk model with surplus-dependent regime switching and provided conditions under which these policies are globally optimal.

Although impulse control allows the insurer to choose when to distribute dividends, such flexibility may not always be available in practice. Dividend decisions may instead be restricted to discrete opportunities, reflecting operational or institutional constraints on the timing of distributions. This motivates the study of periodic dividend strategies, in which payment decisions are allowed only at the arrival times of an independent Poisson process. The insurer decides whether and how much to distribute at each opportunity, but cannot choose when these opportunities occur. The presence of fixed transaction costs introduces an additional consideration, since the insurer must determine whether the benefit of making a payment at an available opportunity justifies the associated cost.

In this paper, we study this problem in a diffusion approximation of the Cram\'er--Lundberg model. The insurer continuously controls a proportional retention level, while dividends may only be paid at the arrival times of an independent Poisson process. The fixed transaction cost is deducted from the shareholders' reward whenever a positive gross dividend is paid. We show that the optimal dividend strategy is given by a two-threshold periodic dividend policy. At each dividend opportunity, no payment is made if the surplus is below the upper threshold; otherwise, the surplus is reduced to the lower threshold. The optimal reinsurance policy is characterized by a non-negative retention threshold. When this threshold is positive, the optimal retention lies strictly between zero and one at positive surplus levels below it, while full retention is optimal at and above the threshold. If reinsurance is sufficiently expensive, the retention threshold becomes zero, and full retention is optimal for every positive surplus level.

Periodic dividend strategies have been investigated under different surplus models and payment mechanisms. Albrecher, B\"auerle and Thonhauser \cite{ABT2011} studied dividend payments at random discrete times, while Albrecher, Cheung and Thonhauser \cite{ACT2011} considered randomized dividend and ruin observation in the compound Poisson risk model. Further results for periodic dividend strategies include the works of Avanzi et al. \cite{ACWW2013,ATW2014,ATW2018} and the scale-function approaches of P\'erez and Yamazaki \cite{PK2017} and Noba et al. \cite{NPYY2018}. Fixed transaction costs were subsequently incorporated into periodic dividend problems by Avanzi et al. \cite{ALW2021,ALW2020}, who established the optimality of periodic two-barrier dividend strategies for spectrally one-sided L\'evy surplus models under their respective assumptions. Moreno-Franco and P\'erez \cite{MFP2026} obtained a related optimal periodic two-barrier strategy in a bailout problem with fixed transaction costs and capital injections.

In these periodic fixed-cost models, the underlying surplus dynamics are specified exogenously, and reinsurance is not an additional control variable. A closely related framework is provided by Kelbert and Moreno-Franco \cite{KM2025}, who considered a diffusion approximation with proportional reinsurance, Poisson dividend opportunities, and continuous ruin monitoring. They identified an optimal periodic barrier policy in their admissible class when transaction costs are absent. Thus, while Avanzi et al. established optimal periodic two-barrier strategies with fixed transaction costs but without reinsurance control, Kelbert and Moreno-Franco considered the joint optimization of proportional reinsurance and periodic dividends without fixed transaction costs. The present problem combines these features, requiring the simultaneous determination of the dividend thresholds and the optimal retention policy.

This distinction is particularly relevant across the different reinsurance regimes. Under a fixed retention level, the underlying surplus process in our diffusion approximation is a Brownian motion with drift, and hence a L\'evy process. However, restricting the retention to a constant does not generally yield the optimal reinsurance policy. In the cheap and intermediate regimes, the optimal retention depends on the current surplus level and must be determined jointly with the dividend thresholds. By contrast, when reinsurance is very expensive, full retention is optimal for every positive surplus level, and the problem reduces to the Brownian fixed-cost periodic dividend model studied by Avanzi et al. \cite{ALW2021}.

Our analysis relies on the Hamilton--Jacobi--Bellman (HJB) equation and a verification argument. We construct the candidate value function by solving the differential equations associated with the different retention and dividend regions and imposing the corresponding matching conditions. The relative ordering of the retention threshold and the upper dividend threshold gives rise to different configurations in the cheap and intermediate reinsurance regimes. We establish the global HJB inequalities and verify the optimality of the resulting strategies among all admissible controls.

The rest of the paper is organized as follows. Section~\ref{S2} introduces the controlled diffusion model, the admissible strategies, the objective function, and the associated HJB equation. It also establishes the verification theorem. Section~\ref{ss3} constructs the value function and determines the optimal thresholds and retention strategy. Technical proofs are collected in the appendix.

\section{Formulation of the problem}\label{S2}

As a starting point, consider an insurance company that reduces its exposure to claim risk through a proportional reinsurance contract while paying dividends to its shareholders.  Claim arrivals are governed by a claim-counting Poisson process $N^{(\lambda)}=\{N^{(\lambda)}_{\tmt}:\tmt\geq0\}$, with intensity $\lambda>0$,  and its jump times are denoted by $\{\widetilde{T}_j\}_{j\geq1}$. The corresponding claim sizes $\{Y_j\}_{j\geq1}$ are assumed to be non-negative i.i.d. random variables, independent of $N^{(\lambda)}$, satisfying $a\eqdef\E[Y_1]\in(0,\infty)$, and $\bar{\sigma}^{2}\eqdef\E[Y_1^2]\in(0,\infty)$.

In the preliminary compound Poisson model, proportional reinsurance is specified by an adapted c\`adl\`ag retention process $u^\pi=\{u^\pi_{\tmt}:\tmt\geq0\}$, with $u^\pi_{\tmt}\in[0,1]$. For a claim of size $Y_j$ occurring at time $\widetilde{T}_{j}$, the amount retained by the cedent is $u^\pi_{\widetilde{T}_{j}-}Y_j$, whereas the amount covered by the reinsurer is $\Big[1-u^\pi_{\widetilde{T}_{j}-}\Big]Y_j$.

Under the expected value premium principle, the cedent receives premiums continuously at the constant rate $\lambda a(1+\eta)$. In return for assuming the ceded proportion of the claims, the reinsurer receives premiums from the cedent at the time-dependent rate $\lambda a(1-u^\pi_{\tmt})(1+\mu)$, where $\mu\geq\eta>0$ are the reinsurance and insurance safety loadings, respectively. The case $\mu=\eta$ is referred to as cheap reinsurance, whereas $\mu>\eta$ corresponds to non-cheap reinsurance.

Given a strategy $\pi=(u^\pi,(\xi_i^\pi)_{i\geq1})$, the surplus process of the cedent is therefore given by
\begin{equation}\label{eq0}
	X^{\pi}_{\tmt}=x_{0}+\int_{0}^{\tmt}\{\lambda a[1+\eta]-\lambda a[1-u^{\pi}_{\tms}][1+\mu]\}\der\tms-\sum_{j=1}^{N^{(\lambda)}_{\tmt}}u^{\pi}_{\widetilde{T}_{j}-}Y_{j}-L^{\pi}_{\tmt},\quad \text{for}\ \tmt\geq 0,
\end{equation}
where $X^{\pi}_{0}=x_{0}>0$ is the initial surplus of the insurance firm.  Here $L^\pi$ denotes cumulative gross dividends.

We can rewrite \eqref{eq0} as follows:
\begin{equation*}
	X^{\pi}_{\tmt}=x_{0}+\int_{0}^{\tmt}\lambda a\{\eta-[1-u^{\pi}_{\tms}]\mu\}\der\tms+Z^{\pi}_{\tmt}-L^{\pi}_{\tmt},\quad \text{for}\ \tmt\geq 0,
\end{equation*}
with $Z^{\pi}_{\tmt}\eqdef \int_{0}^{\tmt}\lambda au^{\pi}_{\tms}\der \tms- \sum_{j=1}^{N^{(\lambda)}_{\tmt}}u^{\pi}_{\widetilde{T}_{j}-}Y_{j}$. The process $Z^\pi$ represents the centered fluctuation of the retained aggregate claims. At the level of local moment matching, this term has zero infinitesimal mean and infinitesimal variance $\lambda\bar{\sigma}^2[u^\pi_{t-}]^2\der t$. The standard diffusion approximation therefore motivates replacing $Z^\pi$ by  $\sigma\int_0^\cdot u^\pi_{\tms}\der B_{\tms}$, where $\sigma^{2}\eqdef\lambda\bar{\sigma}^{2}$. Accordingly, with the normalization $\lambda a=1$, we adopt the controlled diffusion model
\begin{align}\label{SDE1}
	\begin{split}
		\der X^\pi_{\tmt}
		&=
		\left\{
		\eta-\mu(1-u^\pi_{\tmt})
		\right\}\der\tmt
		+\sigma u^\pi_{\tmt}\der B_{\tmt}
		-\der L^\pi_{\tmt},
		\qquad \tmt\geq0,\\
		X^\pi_0&=x_0\geq 0.
	\end{split}
\end{align}
This controlled diffusion is the main object of our study. 

Assume that the insurance firm can pay dividends to its shareholders only at the arrival times $\mathcal{T}^{(\gamma)} \eqdef\{T_{i}: i\geq 1 \}$ of a Poisson process $N^{(\gamma)}\eqdef\{N^{(\gamma)}_{\tmt}:\tmt\geq 0\}$ with intensity $\gamma>0$. We assume that $B$ and $N^{(\gamma)}$ are defined on a filtered probability space $(\Omega,\mathcal F,\mathbb H,\Pro)$ satisfying the usual conditions, where $\mathbb H=\{\mathcal H_{\tmt}\}_{\tmt\geq0}$ is the usual augmentation of the filtration generated by $(B,N^{(\gamma)})$. We assume that $B$ and $N^{(\gamma)}$ are independent. 

A control strategy is a pair $\pi=(u^\pi,(\xi_i^\pi)_{i\geq1})$, where $u^\pi=\{u^\pi_t:t\geq0\}$ is $\mathbb H$-progressively measurable with values in $[0,1]$, and, for every Poisson decision time $T_i$,
\begin{equation*}
\xi_i^\pi\text{ is }\mathcal H_{T_i-}\text{-measurable},\qquad \xi_i^\pi\geq0,\qquad
L_t^\pi\eqdef\sum_{T_i\leq t}\xi_i^\pi.
\end{equation*}
Here $\xi_i^\pi$ is the dividend amount deducted from the surplus at $T_i$. Under $\pi$, the process $X^\pi$ evolves according to \eqref{SDE1}.

For a strategy $\pi=(u^\pi,(\xi_i^\pi)_{i\geq1})$, define the ruin time by $\tau^\pi\eqdef\inf\{\tmt>0:X^\pi_{\tmt}<0\}$, with the convention $\inf\varnothing=\infty$.

Let $\mathcal A$ be the collection of strategies $\pi=(u^\pi,(\xi_i^\pi)_{i\geq1})$ satisfying the preceding measurability conditions and
\[
0\leq\xi_i^\pi\leq X_{T_i-}^\pi
\quad\text{on }\{T_i\leq\tau^\pi\},\qquad i\geq1.
\]
Such a strategy is called admissible. At a decision time, the post-decision surplus is $X_{T_i}^\pi=X_{T_i-}^\pi-\xi_i^\pi$.

For each $\pi\in\mathcal A$, its expected NPV is
\begin{equation*}
v^\pi_\alpha(x)\eqdef
\E_x\left[\sum_{T_i\leq\tau^\pi}\expo^{-\delta T_i}
(\xi_i^\pi-\alpha)\uno_{\{\xi_i^\pi>0\}}\right],\qquad x\geq0.
\end{equation*}
Here $\E_{x}$ denotes expectation conditional on the initial surplus $X^{\pi}_{0}=x\geq0$, $\delta>0$ is the discount rate, and $\alpha\geq0$ is the fixed transaction cost incurred whenever a strictly positive dividend is paid. The fixed cost is deducted from the shareholders' reward. The surplus decreases by the gross dividend $\xi_i^\pi$. The case $\alpha=0$ recovers the periodic dividend problem without transaction costs studied by Kelbert and Moreno-Franco \cite{KM2025}. Therefore, throughout the remainder of this paper, we assume that $\alpha>0$.

The corresponding value function is
\begin{equation}\label{MAP_Value}
v_{\alpha}(x) \eqdef \sup_{\pi \in \A} v^{\pi}_{\alpha}(x), \quad x \geq 0.
\end{equation}
We aim to identify an admissible strategy $\pi^*\in\mathcal A$ that attains $v_{\alpha}$ for every initial surplus $x\geq0$.

\begingroup
For a continuous function $w$ on $[0,\infty)$, define the intervention operator by
\begin{equation*}
\mathcal Mw(x)=\max_{0\leq \xi\leq x}\{w(x-\xi)+(\xi-\alpha)\uno_{\{\xi>0\}}\},\qquad x\geq0.
\end{equation*}
The objective inside the maximum is upper semicontinuous on $[0,x]$, since its right limit at $\xi=0$ is $w(x)-\alpha<w(x)$, and it is continuous for $\xi>0$.

\par\endgroup
The dynamic programming principle formally associates the value function $v_{\alpha}$ with the following HJB equation:
\begin{align}\label{eq1}
	&\max_{0\leq u\leq1}\mathcal L^u v(x)+\gamma[\mathcal M v(x)-v(x)]=0,\qquad x>0,
\end{align}
 subject to the boundary condition $v(0)=0$. Here, the operator $\mathcal{L}^{u}$ is given by
 \begin{equation*}
	\mathcal L^{u}v(x)\eqdef \frac12(\sigma u)^2v''(x)+[\eta-(1-u)\mu]v'(x)-\delta v(x).
 \end{equation*}

To solve \eqref{MAP_Value}, we seek a sufficiently smooth candidate solution of \eqref{eq1}, construct the associated retention feedback and periodic two-threshold dividend policy, and then verify that this strategy is admissible and attains the value function $v_\alpha$.

Because ruin is defined by entry into the negative half-line, the first contact with zero need not coincide with strict ruin. The next lemma, whose proof is given in Appendix \ref{proof-probabilistic}, shows that no additional dividend reward can be obtained between these two times, which allows the verification argument to stop the payoff at the first contact with zero.

\begin{lema}[Zero residual reward after first contact with zero]
	\label{zero-residual-reward}
	For any admissible strategy $\pi=(u^\pi,(\xi_i^\pi)_{i\geq1})$, let $\tau_0^\pi=\inf\{t\geq0:X_t^\pi\leq0\}$ and $\tau^\pi=\inf\{t>0:X_t^\pi<0\}$. Then $\tau_0^\pi\leq\tau^\pi$ and, almost surely,
	\begin{equation}\label{zero-state-before-strict-ruin}
		X_t^\pi=0\quad\text{for every }t\in[\tau_0^\pi,\tau^\pi).
	\end{equation}
	Consequently,
	\begin{equation}\label{zero-residual-reward-formula}
		\sum_{\tau_0^\pi<T_i\leq\tau^\pi}\expo^{-\delta T_i}
		(\xi_i^\pi-\alpha)\uno_{\{\xi_i^\pi>0\}}=0
		\quad\text{a.s.},
	\end{equation}
	and hence
	\begin{equation}\label{payoff-stopped-at-zero}
		v_\alpha^\pi(x)=\E_x\!\left[
		\sum_{T_i\leq\tau_0^\pi}\expo^{-\delta T_i}
		(\xi_i^\pi-\alpha)\uno_{\{\xi_i^\pi>0\}}\right].
	\end{equation}
	In particular, $v_\alpha^\pi(0)=0$ for every $\pi\in\mathcal A$ and $v_\alpha(0)=0$.
\end{lema}

For every admissible strategy, integration by parts applied to the discounted surplus stopped at $t\wedge\tau_0^\pi$ gives
\[
\E_x\!\left[\sum_{T_i\leq t\wedge\tau_0^\pi}\expo^{-\delta T_i}\xi_i^\pi\right]
\leq x+\eta\int_0^t\expo^{-\delta s}\,\der s.
\]
Indeed, the stopped surplus is nonnegative, the drift is bounded above by $\eta$, and the Brownian integral has zero expectation because the retention is bounded. Let
\begin{equation}\label{payoff-integrability-bounds.0}
D_{t}^\pi=\sum_{T_i\leq t}\expo^{-\delta T_i}\xi_i^\pi\uno_{\{\xi_i^\pi>0\}}\quad \text{and}\quad  C_t^\pi=\alpha\sum_{T_i\leq t}\expo^{-\delta T_i}\uno_{\{\xi_i^\pi>0\}}. 
\end{equation}
Monotone convergence and Poisson compensation give
\begin{equation}\label{payoff-integrability-bounds}
\E_x[D_{\tau_0^\pi}^\pi]\leq x+\frac\eta\delta,\qquad
\E_x[C_{\tau_0^\pi}^\pi]\leq\frac{\alpha\gamma}{\delta}.
\end{equation}
The strategy without dividend payments gives a zero payoff, and therefore $0\leq v_\alpha(x)\leq x+\eta/\delta$.


\subsection{Choosing an optimal strategy and verification theorem}\label{S2.1}

In the absence of fixed transaction costs, a periodic dividend strategy can be characterized by a single barrier, which determines both when dividends are paid and the surplus retained after payment; see \cite{KM2025}. However, when each positive dividend incurs a fixed cost, it may be preferable to postpone payments until the surplus reaches a sufficiently high level for the benefit of intervention to justify the transaction cost, while retaining a lower surplus level after each payment. This motivates considering a two-barrier dividend strategy, with an upper barrier determining when dividends are paid at a Poisson opportunity and a lower barrier specifying the surplus retained after payment. 

To identify a candidate optimal strategy for \eqref{MAP_Value}, we combine this dividend policy with a state-dependent reinsurance policy characterized by a retention threshold. The class $\mathcal D$ consists of the admissible strategies $\pi^{\br}=(u^\br,(\xi_i^\br)_{i\geq1})\in\mathcal A$ of the following form:

\begin{align*}
	\begin{split}
		&u^{\br}_{\tmt}= \
		\begin{cases}
			u_{\tmt}&\text{if}\ X^{\br}_{\tmt}<x_{\br},\\
			1 &\text{if}\ X^{\br}_{\tmt}\in[x_{\br},\infty),
		\end{cases}		\quad\text{and}\quad
		\xi_i^{\br}=[X^{\br}_{T_i-}-b_1]\uno_{\{X^{\br}_{T_i-}\geq b_2\}},\qquad
		L_t^{\br}=\sum_{T_i\leq t}\xi_i^{\br},
	\end{split}
\end{align*}
where $\br=(x_{\br},b_{1},b_{2})$ satisfies $x_{\br}\geq0$ and $0\leq b_{1}<b_{2}$, and $u=\{u_{\tmt}:\tmt\geq0\}$ is an $\mathbbm{H}$-progressively measurable process taking values in $[0,1]$, with $u_{\tmt}<1$ whenever $0\leq X^{\br}_{\tmt}<x_{\br}$.
Here  $X^{\br}\eqdef X^{\pi^{\br}}$ is the  solution to the SDE  \eqref{SDE1}. The expected NPV associated with $\pi^{\br}$ is
\begin{equation*}
	v^{\br}_{\alpha}(x)=\E_x\left[
	\sum_{T_i\leq\tau^{\br}}\expo^{-\delta T_i}
	(\xi_i^{\br}-\alpha)\uno_{\{\xi_i^{\br}>0\}}\right],\qquad x\geq0.
\end{equation*}
Here $\tau^{\br}=\tau^{\pi^{\br}}$ uses the strict-ruin convention of Section~\ref{S2}.

\begingroup
\setlength{\emergencystretch}{1.5em}
To show that the candidate  strategy $\pi^{\br^{\gamma}}=\big(u^{\br^{\gamma}},(\xi_i^{\br^\gamma})_{i\geq1}\big)$  is optimal, with $\br^{\gamma}=(x_{\br^{\gamma}},b^{\gamma}_{1},b_{2}^{\gamma})$,  we first solve \eqref{eq1}.  Solving this equation will allow us to determine the thresholds $x_{\br^{\gamma}}$, $ b^{\gamma}_{1}$ and $b^{\gamma}_{2}$, and the retention process $u^{\br^{\gamma}}$.
\par
\endgroup

To identify the two maximizers in \eqref{eq1}, write the objective before taking either maximum, for each fixed $x>0$, as
	\begin{align*}
		\Xi^{\alpha}_{x}(u,\xi)\eqdef\mathcal{L}^{u}v(x)+\gamma \{[\xi-\alpha]\uno_{\{\xi>0\}}+v(x-\xi)-v(x)\},\qquad (u,\xi)\in[0,1]\times[0,x].
	\end{align*}	
	Set
	\begin{equation}\label{eq2.1}
		x_{\br^{\gamma}}\eqdef\inf\bigg\{x\in(0,\bar{a}): -\frac{\mu}{\sigma^{2}}\tmf_{1}(x;v)\geq1\bigg\},\quad b^{\gamma}_{1}\eqdef\inf\{x>0: v'(x)<1\},
	\end{equation}
		where $\tmf_{1}(x;v)\eqdef v'(x)/v''(x)$ is defined only when $v''(x)\ne0$ and $\bar{a}\eqdef\inf\{x>0:v''(x)=0\}$. When the set defining $x_{\br^\gamma}$ is nonempty, its monotonicity properties below give $0\leq x_{\br^\gamma}<\bar a$; the boundary value $x_{\br^\gamma}=0$ is allowed and does not represent an interior crossing. Let us first establish the following result.	
	\begin{lema}\label{lmax1}
		Let $v$ be a continuous function on $[0,\infty)$ which belongs to $\hol^{2}((0,\infty))$, and assume that $v'(x)>0$ for $x>0$, and that one of the following conditions holds
		\begin{enumerate}
		\item[(i)] $v''(x)<0$ for $x>0$ (i.e. $\bar{a}=\infty$) and $\lim_{x\rightarrow\infty}v''(x)=0$;
			\item[(ii)] $v''(x)<0$ for $0<x<\bar{a}$, $v''(x)\geq0$ for $x\geq\bar{a}$, $\lim_{x\rightarrow\infty}v''(x)=0$ and $\lim_{x\rightarrow\infty}v'(x)\in(0,1)$.
		\end{enumerate}
		Assume further that $\tmf_1(\cdot;v)$ is decreasing on $(0,\bar a)$, that $x_{\br^\gamma}$ and $b_1^\gamma$ are finite, and that
		\begin{equation*}
		v'(x)\geq1 \quad\text{for }0<x\leq b_1^\gamma,
		\quad\text{and}\quad
		v'(x)<1 \quad\text{for }x>b_1^\gamma.
		\end{equation*}
		Then, for every $x>0$ and every fixed $\xi\in[0,x]$, $\argmax_{0\leq u\leq1}\Xi_x^\alpha(u,\xi) =\{u^*(x)\}$,  where
		\begin{equation}\label{u^*}
		u^*(x)=
		\begin{cases}
			-\dfrac{\mu}{\sigma^2}\tmf_1(x;v)
				&\text{if}\ 0<x<x_{\br^\gamma},\\
			1&\text{if}\ x\geq x_{\br^\gamma}.
		\end{cases}
		\end{equation}
		If $x_{\br^\gamma}>0$, set $u^*(0)=-(\mu/\sigma^2)\lim_{x\downarrow0}\tmf_1(x;v)$; if $x_{\br^\gamma}=0$, set $u^*(0)=1$.  This defines the right-continuous extension used in the controlled equation.
		Moreover, for each $x>0$ and each fixed $u\in[0,1]$, $\xi^{*}(x)\in\argmax_{0\leq\xi\leq x}\Xi_x^\alpha(u,\xi)$, where
		\begin{equation}\label{xi^*}
		\xi^*(x)=
		\begin{cases}
			0
			&\text{if}\ 0\leq x<b^{\gamma}_{2},\\
			x-b^{\gamma}_{1}&\text{if}\ x\geq b^{\gamma}_{2}.
		\end{cases}
	\end{equation}
		Here, $b^{\gamma}_{2}\in(b^{\gamma}_{1},\infty)$ is the unique point where the function 
		\begin{equation}\label{eq2}
		\tmf_{2}(x;v)\eqdef x-b^{\gamma}_{1}-\alpha+v(b^{\gamma}_{1})-v(x)
		\end{equation}
		is equal to zero on $(b_1^\gamma,\infty)$.
\end{lema}

\begin{proof}
	Differentiating $\Xi^{\alpha}_{x}$ with respect to $u$ gives
	\begin{align}\label{eq3}
		\begin{split}
		\frac{\partial}{\partial u}\Xi^{\alpha}_{x}(u,\xi)&=\sigma^{2}uv''(x)+\mu v'(x),\qquad x>0,\\
		&=\sigma^{2}v''(x)\bigg[u+\frac{\mu}{\sigma^{2}}\tmf_{1}(x;v)\bigg],\qquad v''(x)\ne0.
		\end{split}
	\end{align}
	If $x\geq\bar a$, then $v''(x)\geq0$ and $v'(x)>0$, so the first equality in \eqref{eq3} gives $\partial\Xi_x^\alpha(u,\xi)/\partial u>0$ for $u\in[0,1]$. Hence the maximum is attained at $u^*(x)=1$. This includes points and non-trivial intervals on which $v''=0$. On $(0,\bar a)$, the function $x\mapsto\tmf_1(x;v)$ is negative, decreasing, and continuous. The second equality in \eqref{eq3} therefore shows that $\bar u=-(\mu/\sigma^2)\tmf_1(x;v)\in(0,1)$ is the unique maximizer if and only if $x\in(0,x_{\br^\gamma})$. If $x\in[x_{\br^\gamma},\bar a)$, then $-(\mu/\sigma^2)\tmf_1(x;v)\geq1$, so $\partial\Xi_x^\alpha(u,\xi)/\partial u\geq0$ on $[0,1]$, with strict inequality for $u<1$. Thus $u^*(x)=1$ also on this interval. When $x_{\br^\gamma}=0$, it follows that $u^*(x)=1$ throughout $(0,\bar a)$.

	The limit defining $u^*(0)$ exists when $x_{\br^\gamma}>0$ because $\tmf_1$ is negative and decreasing; the definition of the threshold places the resulting value in $[0,1)$.  The assumed local Lipschitz condition in Theorem \ref{ver0}, verified for the regional candidates, makes this extension an admissible feedback at the boundary.

	To analyze the maximization of $\xi\mapsto\Xi^\alpha_x(u,\xi)$, fix $x>0$ and define
	\begin{align*}
	f_{x}(\xi)\eqdef
	\begin{cases}
		0&\text{if}\ \xi=0,\\
		[\xi -\alpha]\uno_{\{\xi>0\}}+ v(x-\xi) - v(x)&\text{if}\  \xi\in(0,x].
	\end{cases}
	\end{align*}
	Observe that  $f_{x}(0+)=-\alpha$ and  $	f'_{x}(\xi)=1-v'(x-\xi)$  for $\xi\in(0,x)$. 
	
	If $x\in(0,b_1^\gamma]$, then, by \eqref{eq2.1}, for every $\xi\in(0,x]$,
	\[
	f_x(\xi)
	=-\alpha+\int_{x-\xi}^{x}[1-v'(s)]\der s<0.
	\]
	Since $f_x(0)=0$, the unique maximum over $[0,x]$ is attained at $\bar{\xi}=0$.
	
	Now suppose that  $x> b^{\gamma}_{1}$. Then $f_x$ is increasing on $(0,x-b_1^\gamma)$ and non-increasing on $(x-b_1^\gamma,x]$. Consequently, $\max_{\xi\in(0,x]}f_x(\xi)=f_x(x-b_1^\gamma)=\tmf_2(x;v)$, where $\tmf_2$ is defined in \eqref{eq2}. Moreover, $\tmf'_2(x;v)=1-v'(x)>0$ for $x>b_1^\gamma$, and $\lim_{x\downarrow b_1^\gamma}\tmf_2(x;v)=-\alpha$. In case (i), $v'$ is decreasing. Hence, for any fixed $x_0>b_1^\gamma$,
\[
v'(x)\leq v'(x_0)<1,\qquad x\geq x_0,
\]
which implies that $\tmf_2(x;v)\to\infty$ as $x\to\infty$. In case (ii), the same conclusion follows from $\lim_{x\to\infty}v'(x)\in(0,1)$. Therefore, there exists a unique $b_2^\gamma\in(b_1^\gamma,\infty)$ such that $\tmf_2(b_2^\gamma;v)=0$. It follows that the function $\xi^*$ defined in the statement satisfies $\xi^*(x)\in\argmax_{\xi\in[0,x]}f_x(\xi)$. Finally, since $\Xi_x^\alpha(u,\xi)=\mathcal L^uv(x)+\gamma f_x(\xi)$ and $\mathcal L^uv(x)$ does not depend on $\xi$, the mappings $\xi\mapsto f_x(\xi)$ and $\xi\mapsto\Xi_x^\alpha(u,\xi)$ have the same maximizers. Therefore, $\xi^*(x)\in \argmax_{\xi\in[0,x]}\Xi_x^\alpha(u,\xi).$

At $x=0$ the intervention operator has the sole feasible action $\xi=0$, which gives $\xi^*(0)=0$.
\end{proof}

\begin{rem}\label{candidate-linear-growth}
	Under the hypotheses of Lemma \ref{lmax1}, the function $v$ has at most linear growth. Indeed, fix $\varepsilon>0$. By continuity, $v$ is bounded on $[0,\varepsilon]$. In case (i) of Lemma \ref{lmax1}, $v'$ is decreasing on $[\varepsilon,\infty)$ and hence bounded there by $v'(\varepsilon)$. In case (ii), continuity of $v'$ on $[\varepsilon,\infty)$ and the existence of a finite limit at infinity imply that $v'$ is bounded on this interval. Thus $v$ has at most linear growth. Moreover, $v'(x)>0$ for $x>0$ implies that $v$ is strictly increasing. If, in addition, $v(0)=0$, then $v$ is nonnegative on $[0,\infty)$. Alternative (ii) includes a strictly concave branch followed by a linear branch. On the linear branch the map $u\mapsto\Xi^{\alpha}_{x}(u,\xi)$ is strictly increasing in $u$ because $v'>0$ and $v''=0$, while the assumption $\lim_{x\to\infty}v'(x)\in(0,1)$ ensures the eventual strict increase and divergence of $\tmf_2$. Thus the same selectors remain valid in this degenerate case.
\end{rem}

	\begin{rem}\label{sol1}
	If $v$ solves the HJB equation \eqref{eq1}, satisfies $v(0)=0$, and fulfills the hypotheses of Lemma \ref{lmax1}, it follows directly from this lemma that $v$ is also a solution to the following nonlinear differential system
	\begin{align}\label{eq4.1}
		-\frac{\mu^{2}[ v'(x)]^{2}}{2\sigma^{2} v''(x)} +[\eta-\mu]v'(x)-\delta v(x)+\gamma\tmf_{2}(x;v)\uno_{\{x>b_{2}\}}&=0 \quad\text{for}\ x\in(0,x_{\br}),\\
		\frac{1}{2}\sigma^{2} v''(x) +\eta v'(x) -\delta v(x)+\gamma\tmf_{2}(x;v)\uno_{\{x>b_{2}\}}&=0 \quad\text{for}\ x\in(x_{\br},\infty),\label{eq4.2}\\
		\text{subject to} \ v(0)&=0,\label{eq4.3}
	\end{align}
	when $b_{1}=b^{\gamma}_{1}$, $b_{2}=b^{\gamma}_{2}$, and $x_{\br}=x_{\br^{\gamma}}$. The quantities $x_{\br^{\gamma}}$ and $b^{\gamma}_{1}$ defined in \eqref{eq2.1}, together with $b^{\gamma}_{2}$ from Lemma \ref{lmax1}, determine the candidate strategy $\pi^{\br^{\gamma}}$. Indeed, Lemma \ref{lmax1} identifies $u^*$ and $\xi^*$ as global maximizers of the continuous and periodic control variables. Substitution of these selectors gives \eqref{eq4.1} and \eqref{eq4.2} on the corresponding open regions. At $b_2^\gamma$, the intervention gain is zero by \eqref{eq2}. If $x_{\br^\gamma}>0$, continuity and the definition in \eqref{eq2.1} give $-(\mu/\sigma^2)\tmf_1(x_{\br^\gamma};v)=1$, so  the interior and full-retention expressions coincide  at $x_{\br^\gamma}$; if $x_{\br^\gamma}=0$, there is no positive interface, and \eqref{eq4.2} applies on $(0,\infty)$. Since $v\in\hol^2((0,\infty))$, the equality extends across every positive interface. For the reverse implication, the selector identities evaluate the HJB maximum at every positive $x$, and the regional equations and interface equalities show that this maximum is zero. Hence the HJB equation \eqref{eq1} and \eqref{eq4.1}--\eqref{eq4.3} are equivalent under the stated hypotheses. It remains to construct a sufficiently regular solution of \eqref{eq4.1}--\eqref{eq4.3}, verify the hypotheses of Lemma \ref{lmax1}, and prove the local Lipschitz regularity of the resulting reinsurance feedback.   The construction below then establishes admissibility of the candidate, and the verification theorem proves its optimality.
\end{rem}

The derivative $v'(x)$ represents the marginal value of an additional unit of surplus. If $v'(x)>1$, retaining one additional unit of surplus produces more value than paying that unit as a dividend at an available opportunity. It is therefore preferable to retain the surplus. Conversely, if $v'(x)<1$, the marginal value of retaining an additional unit is smaller than its dividend value at an available opportunity. Consequently, when $x>b_1^\gamma$ and a positive payment is made, it is optimal to reduce the surplus to the level $b_1^\gamma$. When $b_1^\gamma>0$, this level is characterized by $v'(b_1^\gamma)=1$; the case $b_1^\gamma=0$ corresponds to a boundary solution.

Because dividend payments incur the fixed transaction cost $\alpha$, the condition $v'(x)<1$ does not by itself imply that a dividend should be paid. The upper threshold $b_2^\gamma$ determines when the benefit of intervening compensates for the fixed cost. At this threshold,
\begin{equation}\label{cond1}
v(b_2^\gamma) =b_2^\gamma-b_1^\gamma-\alpha+v(b_1^\gamma).
\end{equation}
Since $v'(x)>0$ for $x>0$, continuity and strict increase on $(b_1^\gamma,b_2^\gamma)$ give $v(b_2^\gamma)-v(b_1^\gamma)>0$. The value-matching identity \eqref{cond1} therefore implies $b_2^\gamma-b_1^\gamma>\alpha$, so the gross dividend under the selected payment rule exceeds the fixed transaction cost and produces a strictly positive net dividend payment.  Thus, at $b_2^\gamma$ the insurer is indifferent between retaining the surplus and paying the dividend amount $b_2^\gamma-b_1^\gamma$; after this payment the surplus is $b_1^\gamma$, while the shareholder receives the net dividend payment $b_2^\gamma-b_1^\gamma-\alpha$. This is a value-matching condition. Analogous conditions arise in periodic dividend problems for spectrally negative L\'evy processes; see \cite{ALW2021}.

Regarding the reinsurance decision, the threshold $x_{\br^\gamma}$ indicates the surplus level at which it becomes optimal to take the maximum risk exposure. For $0<x<x_{\br^\gamma}$, the optimal retention level is interior and given by $u^*(x)$ , as in \eqref{u^*}, so the insurer cedes part of the claim risk to the reinsurer. For $x\geq x_{\br^\gamma}$, full retention maximizes the continuous-control term and $u^*(x)=1$. In this region, the insurer retains the entire claim risk and purchases no reinsurance.

\subsubsection{Verification theorem}

Consider a solution $v$ of the nonlinear differential system \eqref{eq4.1}--\eqref{eq4.3} satisfying the hypotheses of Lemma \ref{lmax1}. Assume further that the feedback map $u^*:[0,\infty)\to[0,1]$ defined in \eqref{u^*} is locally Lipschitz. Since ruin is defined by the first passage of the surplus below zero, we extend the feedback map to the whole real line to apply standard existence and uniqueness results for the controlled SDE. This extension does not affect the surplus dynamics before ruin. Set
\begin{equation}\label{feedback-extension}
	\widetilde u^*(x)=u^*(x\vee0),\qquad x\in\mathbb R.
\end{equation}
This extension is locally Lipschitz, takes values in $[0,1]$, and coincides with $u^*$ on $[0,\infty)$. Hence the extended drift and diffusion coefficients are bounded and locally Lipschitz. Consider the controlled surplus process $X^{\br^\gamma}$ defined as the solution of the controlled SDE \eqref{SDE1} under the following candidate controls:
\begin{align}\label{opt1}
	\begin{split}
		&u^{\br^{\gamma}}_{\tmt}\eqdef\widetilde u^*(X^{\br^{\gamma}}_{\tmt}),\\
		&\xi_i^{\br^\gamma}=[X_{T_i-}^{\br^\gamma}-b_1^\gamma]\uno_{\{X_{T_i-}^{\br^\gamma}\geq b_2^\gamma\}},\qquad
		L_t^{\br^\gamma}=\sum_{T_i\leq t}\xi_i^{\br^\gamma}.
	\end{split}
\end{align}

Standard SDE theory, combined with a recursive construction between consecutive Poisson decision times (see Applebaum \cite[Sections 6.2 and 6.5]{A2009}), yields a unique global strong solution to \eqref{SDE1} under the controls specified in \eqref{opt1}.

The extension $\widetilde u^*$ agrees with $u^*$ for nonnegative surplus levels and takes the constant value $u^*(0)$ for negative surplus levels. Thus, it does not modify the controlled surplus before ruin, and defines the dynamics at negative states after a continuous crossing. The choice of the feedback after ruin does not affect the objective, whose payoff is stopped at $\tau^{\br^\gamma}$. Separately, Lemma \ref{zero-residual-reward} shows that no additional dividend reward is obtained between the first contact with zero and strict ruin.

The candidate controls are admissible. Indeed, $u^{\br^\gamma}$ is progressively measurable and takes values in $[0,1]$, while $\xi_i^{\br^\gamma}$ is $\mathcal H_{T_i-}$-measurable. Since $0\leq b_1^\gamma<b_2^\gamma$, the dividend rule in \eqref{opt1} satisfies $0\leq\xi_i^{\br^\gamma}\leq X_{T_i-}^{\br^\gamma}$ on $\{T_i\leq\tau^{\br^\gamma}\}$. Furthermore, $L^{\br^\gamma}$ is adapted, non-decreasing, and finite on compact intervals. Consequently, the periodic two-threshold dividend policy $\pi^{\br^\gamma}=(u^{\br^\gamma},(\xi_i^{\br^\gamma})_{i\geq1})$ belongs to $\mathcal A$. The theorem below identifies the value attained by this admissible candidate.

In Section \ref{ss3}, the model-specific step is to construct a regional solution in each parameter regime and verify the hypotheses of this theorem.

\begin{rem}[Predictable aggregation at decision times]
	\label{predictable-aggregation} For the verification argument, we need to represent the dividend amounts specified at the Poisson decision times by a single predictable process, so that they can be integrated against the compensated Poisson process.  Dellacherie and Meyer \cite[p.~425]{DM1978} recall the result from \emph{Probabilit\'es et Potentiels}, Chapter IV, No.~67: for any stopping time $T$ and any $\mathcal H_{T-}$-measurable random variable $Y$, there exists an $\mathbb H$-predictable process $H$ such that $H_T=Y$ on $\{T<\infty\}$. Applying this result to each pair $(T_i,\xi_i)$, where $\xi_i$ is $\mathcal H_{T_i-}$-measurable, we obtain predictable processes $H^i$ satisfying $H^i_{T_i}=\xi_i$ almost surely. Since $N^{(\gamma)}_{t-}$ is predictable, the process
	\begin{equation*}
		\widehat\xi_t
		=\sum_{i\geq1}H^i_t
		\uno_{\{N^{(\gamma)}_{t-}=i-1\}}
	\end{equation*}
	is predictable and satisfies $\widehat\xi_{T_i}=\xi_i$ simultaneously for all $i\geq1$, almost surely.
\end{rem}

\begin{teor}[Verification theorem]\label{ver0}
	Let $v$ be a solution of the nonlinear differential system \eqref{eq4.1}--\eqref{eq4.3}, with $b_1=b_1^\gamma$, $b_2=b_2^\gamma$, and $x_{\br}=x_{\br^\gamma}$, and suppose that $v$ satisfies the hypotheses of Lemma \ref{lmax1}. Assume that the feedback map $u^*$ in \eqref{u^*} is locally Lipschitz on $[0,\infty)$. Then
	\[
	v(x)=v_\alpha^{\pi^{\br^\gamma}}(x)=v_\alpha(x),
	\qquad x\geq0.
	\]
	Consequently, $\pi^{\br^\gamma}$ is optimal.
\end{teor}

\begin{proof}
	
	By Remark \ref{candidate-linear-growth}, $v$ is nonnegative and has at most linear growth. By Lemma \ref{lmax1} and Remark \ref{sol1}, it solves the HJB equation \eqref{eq1} on $(0,\infty)$. Fix $\pi=(u^\pi,(\xi_i^\pi)_{i\geq1})\in\mathcal A$ and put $\tau_0^\pi=\inf\{t\geq0:X_t^\pi\leq0\}$. By Remark \ref{predictable-aggregation}, choose a predictable $\widehat\xi^\pi$ with $\widehat\xi^\pi_{T_i}=\xi_i^\pi$. Define the predictable process $\widetilde\xi_s^\pi=(\widehat\xi_s^\pi\vee0)\wedge(X_{s-}^\pi)^+$. By admissibility, $\widetilde\xi_{T_i}^\pi=\xi_i^\pi$ at every decision time up to $\tau_0^\pi$.
	Let $\widetilde N_s^{(\gamma)}$ be the compensated process $N_s^{(\gamma)}-\gamma s$. Set
	\begin{equation*}
		K_s^\pi=(\widetilde\xi_s^\pi-\alpha)
		\uno_{\{\widetilde\xi_s^\pi>0\}}
		+v(X_{s-}^\pi-\widetilde\xi_s^\pi)-v(X_{s-}^\pi).
	\end{equation*}
	Evaluate the right-hand side only for $s\leq\tau_0^\pi$, and set $K_s^\pi=0$ afterward.
	
	For $x>0$, take $n$ sufficiently large that $x\in(1/n,n)$ and put
	\begin{align}\label{verification-localization}
		\kappa_n&=\inf\{s\geq0:X_s^\pi\notin(1/n,n)\},\notag\\
		\rho_{n,t}&=t\wedge\kappa_n,\notag\\
		M_t^{B,n}&=\sigma\int_0^{t\wedge\kappa_n}\expo^{-\delta s}u_s^\pi v'(X_{s-}^\pi)\,\der B_s,\notag\\
		M_t^{N,n}&=\int_0^{t\wedge\kappa_n}\expo^{-\delta s}K_s^\pi\,\der\widetilde N_s^{(\gamma)}.
	\end{align}
	Set
	\[
	V_{n,1}=\sup_{0\leq y\leq n}|v(y)|,\qquad V_{n,2}=\sup_{1/n\leq y\leq n}|v'(y)|.
	\]
	On the localized interval, $|u_s^\pi v'(X_{s-}^\pi)|\leq V_{n,2}$ and $0\leq\widetilde\xi_s^\pi\leq X_{s-}^\pi\leq n$. Thus $|K_s^\pi|\leq n+\alpha+2V_{n,1}$. These bounds also apply to the predictable integrands at a jump time that causes exit, since they use the pre-jump state. Hence, for every finite $t$,
	\[
	\E_x[\langle M^{B,n}\rangle_t]\leq\sigma^2V_{n,2}^2t,\qquad
	\E_x[\langle M^{N,n}\rangle_t]\leq\gamma(n+\alpha+2V_{n,1})^2t.
	\]
	Consequently both integrals in \eqref{verification-localization} are well defined and are square-integrable martingales on every finite horizon.
	
	Applying integration by parts with the discount factor and It\^o's formula on $(0,\rho_{n,t}]$ (see \cite[Chapter~II, Theorem~32]{Pro}), with exact increments at dividend times including $\rho_{n,t}$, and then adding the net dividend rewards and compensating the Poisson integral, gives
	\begin{align}\label{verification-ito}
		&\expo^{-\delta\rho_{n,t}}v(X_{\rho_{n,t}}^\pi)
		+D_{\rho_{n,t}}^\pi-C_{\rho_{n,t}}^\pi-v(x)\notag\\
		&\quad=\int_0^{\rho_{n,t}}\expo^{-\delta s}
		\big[\mathcal L^{u_s^\pi}v(X_{s-}^\pi)+\gamma K_s^\pi\big]\,\der s
		+M_t^{B,n}+M_t^{N,n}.
	\end{align}
	Here $D^{\pi}$ and $C^{\pi}$ are given in \eqref{payoff-integrability-bounds.0}. By construction, the dividend amount entering $K_s^\pi$ belongs to $[0,X_{s-}^\pi]$ on the stopped interval. Therefore the HJB equation \eqref{eq1}, via the equivalence in Remark \ref{sol1}, implies that $\mathcal L^{u_s^\pi}v(X_{s-}^\pi)+\gamma K_s^\pi\leq0$ for $\der s\otimes\der\Pro_x$-almost every $(s,\omega)$ before $\tau_0^\pi$. Since both stopped martingales have mean zero, taking expectations gives
	\begin{equation*}
		v(x)\geq\E_x\!\left[D_{\rho_{n,t}}^\pi-C_{\rho_{n,t}}^\pi
		+\expo^{-\delta\rho_{n,t}}v(X_{\rho_{n,t}}^\pi)\right].
	\end{equation*}
	
	The intervals $(1/n,n)$ increase to $(0,\infty)$. On every compact interval strictly before $\tau_0^\pi$, the state and its left limits are bounded above and bounded away from zero. Indeed, there are finitely many dividend times, the path is continuous between them, and all its jumps are downward. The bounded drift and volatility and the fact that dividends decrease the state exclude an upper explosion. Hence $\kappa_n\uparrow\tau_0^\pi$ almost surely, including when $\tau_0^\pi=\infty$, and $\rho_{n,t}\uparrow t\wedge\tau_0^\pi$.

	If $\tau_0^\pi<\infty$ and $X_{\tau_0^\pi-}^\pi=0$, the state approaches zero continuously from the left at $\tau_0^\pi$; a dividend at that time is zero by admissibility. Exits through the lower boundary before $\tau_0^\pi$ have post-exit values in $[0,1/n]$, so $X_{\kappa_n}^\pi\to0$ and $v(X_{\kappa_n}^\pi)\to v(0)=0$. If instead $\tau_0^\pi=T_i$ and $X_{T_i-}^\pi>0$, admissibility and $X_{T_i}^\pi=0$ imply $\xi_i^\pi=X_{T_i-}^\pi$. The path and its left limits are bounded away from zero and bounded above before $T_i$, so $\kappa_n=T_i$ for all sufficiently large $n$. The terminal dividend and its cost are therefore included. These observations also cover a zero dividend at a decision time with zero pre-jump state.

	For fixed $t$, the positive part of the stopped state is bounded by the positive part of the diffusion without dividends. More precisely, with $C_1=\sup_{0\leq u\leq1}|\eta-\mu(1-u)|$, the state equation \eqref{SDE1} and $L^\pi\geq0$ give
	\[
	\sup_{s\leq t}(X_{s\wedge\tau_0^\pi}^\pi)^+\leq x+C_1t+\sigma\sup_{s\leq t}\left|\int_0^{s\wedge\tau_0^\pi}u_r^\pi\,\der B_r\right|,
	\]
	Taking expectations and applying the Burkholder--Davis--Gundy inequality gives, for every admissible $\pi$,
\begin{equation}\label{verification-bdg}
\E_x\!\left[\sup_{s\leq t}(X_{s\wedge\tau_0^\pi}^\pi)^+\right]
\leq x+C_1t+\bar C\sigma\sqrt t,
\end{equation}
where $\bar C$ is a universal constant. Linear growth of $v$ then permits dominated convergence for the terminal term as $n\to\infty$. The variables $D_{\rho_{n,t}}^\pi$ and $C_{\rho_{n,t}}^\pi$ increase to their versions stopped at $t\wedge\tau_0^\pi$, including any positive terminal dividend. By \eqref{payoff-integrability-bounds}, the terminal dividend and cost sums are integrable. Discarding the nonnegative terminal term, letting first $n\to\infty$ and then $t\to\infty$, and applying monotone convergence separately to dividends and costs gives
	\begin{equation}\label{verification-super-conclusion}
		v(x)\geq\E_x[D_{\tau_0^\pi}^\pi-C_{\tau_0^\pi}^\pi].
	\end{equation}
	Lemma \ref{zero-residual-reward} gives $\tau_0^\pi\leq\tau^\pi$ and shows that no reward is earned on $(\tau_0^\pi,\tau^\pi]$.  Thus the right-hand side of \eqref{verification-super-conclusion} is $v_\alpha^\pi(x)$. Since $\pi$ was arbitrary, $v\geq v_\alpha$. The case $x=0$ follows from $v(0)=0$ and the identity $v_\alpha^\pi(0)=0$ in the same lemma.
	
	Now take $\pi=\pi^{\br^\gamma}$ and use the predictable aggregator $\widehat\xi_s^{\br^\gamma}=\xi^*(X_{s-}^{\br^\gamma})$, where $\xi^{*}$ is as in \eqref{xi^*}. Before $\tau_0^{\br^\gamma}$, it belongs to $[0,X_{s-}^{\br^\gamma}]$, so $\widetilde\xi_s^{\br^\gamma}=\widehat\xi_s^{\br^\gamma}$, and it agrees with $\xi_i^{\br^\gamma}$ at $T_i$. Since $X^{\br^\gamma}$ is c\`adl\`ag and its jumps occur only at the locally finite Poisson decision times, $X_s^{\br^\gamma}=X_{s-}^{\br^\gamma}$ for $\der s\otimes\der\Pro_x$-almost every $(s,\omega)$. Before $\tau_0^{\br^\gamma}$, $\widetilde u^*=u^*$, and hence $u_s^{\br^\gamma}=u^*(X_{s-}^{\br^\gamma})$ for $\der s\otimes\der\Pro_x$-almost every $(s,\omega)$. The HJB equality \eqref{eq1}, evaluated at the pre-jump state with these maximizing selectors, makes the drift in \eqref{verification-ito} vanish for $\der s\otimes\der\Pro_x$-almost every $(s,\omega)$ before $\tau_0^{\br^\gamma}$. Passing first $n\to\infty$ gives
	\begin{equation}\label{verification-candidate-identity}
		v(x)=\E_x\!\left[D_{t\wedge\tau_0^{\br^\gamma}}^{\br^\gamma}-C_{t\wedge\tau_0^{\br^\gamma}}^{\br^\gamma}
		+\expo^{-\delta t}v(X_{t\wedge\tau_0^{\br^\gamma}}^{\br^\gamma})\right].
	\end{equation}
	Next, apply \eqref{verification-bdg} to $\pi^{\br^\gamma}$ and use $0\leq v(y)\leq C_v(1+y)$. For some constant $C$ independent of $x$ and $t$,
	\begin{equation*}
		0\leq\E_x[\expo^{-\delta t}v(X_{t\wedge\tau_0^{\br^\gamma}}^{\br^\gamma})]
		\leq C \expo^{-\delta t}(1+x+t+\sqrt t)\longrightarrow0.
	\end{equation*}
	 Finally, by \eqref{payoff-integrability-bounds}, the dividend and cost sums converge separately in $L^1$ as $t\to\infty$. Letting $t\to\infty$ in \eqref{verification-candidate-identity}, and using Lemma \ref{zero-residual-reward} for $(\tau_0^{\br^\gamma},\tau^{\br^\gamma}]$, gives $v=v_\alpha^{\pi^{\br^\gamma}}\leq v_\alpha$. Together with $v\geq v_\alpha$, this proves $v=v_\alpha^{\pi^{\br^\gamma}}=v_\alpha$.
\end{proof}

\section{Constructing a solution to the HJB equation and describing the optimal dividend and reinsurance strategy}\label{ss3}

This section constructs solutions of the nonlinear differential system \eqref{eq4.1}--\eqref{eq4.3} in the parameter regimes below.  In each regime, we solve the regional equations with $v(0)=0$ as in \eqref{eq4.3}, and use the interface conditions to determine the coefficients or thresholds. At $b_2$, continuity and smooth fit concern the adjacent branches of $v$, while \eqref{cond1} expresses indifference between paying a dividend and waiting. Once the branches form a $C^2$ candidate on $(0,\infty)$, we check the global HJB selectors and the local Lipschitz regularity of $u^*$ required by Theorem \ref{ver0}.  As noted in Remark \ref{sol1}, the construction determines the retention threshold $x_{\br^\gamma}$ and the dividend thresholds $b_1^\gamma$ and $b_2^\gamma$.

We treat non-cheap ($\mu>\eta$) and cheap ($\mu=\eta$) reinsurance separately. The technical proofs for the very-expensive, intermediate, and cheap regimes are presented in Subsections \ref{proof1}, \ref{proof-intermediate-technical}, and \ref{proof-cheap-technical} of the appendix, respectively.

We begin with a representation shared by the three reinsurance regimes. For a candidate with retention threshold $x_{\br}$ and dividend thresholds $b_1<b_2$, the final branch starts at $\bar{x}_{0}=\max\{b_2,x_{\br}\}$. On this branch full retention and dividend intervention are both active. Set
\begin{equation}\label{discount-and-tail-slope}
\beta_\gamma=\delta+\gamma,\qquad q_\gamma=\frac{\gamma}{\beta_\gamma}.
\end{equation}
Let $\theta_-<0<\theta_+$ and $\lambda_\gamma<0<\varphi_\gamma$ be the roots of the respective characteristic equations
\begin{equation}\label{f1}
\frac{\sigma^2}{2}r^2+\eta r-\delta=0,\qquad \frac{\sigma^2}{2}r^2+\eta r-\beta_\gamma=0.
\end{equation}
Writing $g(x)=x-b_1-\alpha+v(b_1)$ for the net dividend plus the value after intervention, the full-retention equation \eqref{eq4.2} on the final branch becomes
\begin{equation}\label{saturated-intervention-ode}
\frac{\sigma^2}{2}v''(x)+\eta v'(x)-\beta_\gamma v(x)+\gamma g(x)=0,\qquad x>\bar{x}_{0}.
\end{equation}
A particular solution is $q_\gamma[g(x)+\eta/\beta_\gamma]$.  The linear growth bound excludes the positive exponential mode. Thus the final branch has the form
\begin{equation}\label{max1}
v(x)=c\expo^{\lambda_\gamma(x-\bar{x}_{0})}+q_\gamma\left[g(x)+\frac{\eta}{\beta_\gamma}\right],\qquad x\geq \bar{x}_{0},
\end{equation}
where the constant $c$ is determined by matching with the preceding branch. Writing $d_0=v'(\bar{x}_{0}+)=q_\gamma+\lambda_\gamma c$, differentiation gives
\begin{equation}\label{full-retention-tail-derivatives}
v'(x)=q_\gamma+(d_0-q_\gamma)\expo^{\lambda_\gamma(x-\bar{x}_{0})},\qquad
v''(x)=\lambda_\gamma(d_0-q_\gamma)\expo^{\lambda_\gamma(x-\bar{x}_{0})}.
\end{equation}
When the final branch is strictly concave, $d_0>q_\gamma$ and \eqref{full-retention-tail-derivatives} yields
\begin{equation}\label{full-retention-tail-ratio}
\frac{\der}{\der x}\!\left(\frac{v'(x)}{v''(x)}\right)
=-\frac{q_\gamma}{(d_0-q_\gamma)\expo^{\lambda_\gamma(x-\bar{x}_{0})}}<0.
\end{equation}
For $H(x)=\mu v'(x)+\sigma^2v''(x)$, these derivatives also give
\begin{equation}\label{regI-H-tail}
H(x)=\expo^{\lambda_\gamma(x-\bar{x}_{0})}H(\bar{x}_{0})
+\bigl[1-\expo^{\lambda_\gamma(x-\bar{x}_{0})}\bigr]\mu q_\gamma,
\qquad x\geq\bar{x}_{0}.
\end{equation}
In particular, $H(\bar{x}_{0})\geq0$ implies $H(x)\geq0$ on this branch.
The preceding branches, the matching conditions, and the verification of the selectors depend on the reinsurance regime.

\subsection{Non-cheap reinsurance}

For $\mu\geq2\eta$, full retention reduces the candidate construction to a Brownian dividend problem. When $\eta<\mu<2\eta$, the construction starts with an interior retention branch and must determine which control switches first.

\subsubsection{The very-expensive case}

We first consider the very-expensive reinsurance regime $\mu\geq2\eta$. To motivate the full-retention configuration $x_{\br}=0$, observe that the homogeneous full-retention equation \eqref{eq4.2}, together with $v(0)=0$, gives $\sigma^2v''(0+)=-2\eta v'(0+)$. Consequently, the derivative of the continuous Hamiltonian $\Xi^{\alpha}_{x}$ with respect to $u$, evaluated at $u=1$ and $x=0+$, is $(\mu-2\eta)v'(0+)\geq0$. This suggests that full retention is optimal from the boundary, although its global optimality must still be established. 

{
Under full retention, the uncontrolled surplus is a Brownian motion with drift $\eta$ and volatility $\sigma$. We first solve the system \eqref{eq4.2}--\eqref{eq4.3} in terms of the characteristic roots in \eqref{f1} for a given pair of thresholds, and then determine $b_1^\gamma$ and $b_2^\gamma$ using the coefficients from \eqref{very-expensive-derivative-match} and the dividend conditions \eqref{eq2.1} and \eqref{cond1}. Since the L\'evy density of the surplus is identically zero and hence completely monotone, the dividend band and its value under full retention can also be obtained from the fluctuation-theoretic construction of Avanzi et al.~\cite[Lemmas~7.1--7.3 and Section~9]{ALW2021}. Our aim is to identify the parameter regions in $(\alpha,\gamma)$ for which $b_1^\gamma=0$ or $b_1^\gamma>0$, and to verify that full retention maximizes the joint Hamiltonian.

With $x_{\br}=0$, full retention is active throughout, and the final branch \eqref{max1} starts at $\bar{x}_{0}=b_2$. On $(0,b_2)$, \eqref{eq4.2} reduces to the homogeneous full-retention equation without dividend intervention. Using the roots $\theta_-$ and $\theta_+$ in \eqref{f1}, its solution satisfying the boundary condition at zero is proportional to
\begin{equation}\label{f2}
h_1(b)\eqdef\expo^{\theta_+b}-\expo^{\theta_-b},\qquad b\geq0.
\end{equation}

For a given prospective upper dividend threshold $b>0$, write the lower branch as $C h_1$ and denote the exponential coefficient in \eqref{max1} by $c$. At a fixed $b$, smooth fit through second order gives the two equations for $C$ and $c$
\begin{equation}\label{very-expensive-derivative-match}
C h_1'(b)=\lambda_\gamma c+q_\gamma,\qquad C h_1''(b)=\lambda_\gamma^2c.
\end{equation}
Solving \eqref{very-expensive-derivative-match} gives the coefficients
\par}
{
\begin{equation}\label{f4.1}
	\begin{split}
		c_{1,1}(b, \gamma)&=\frac{-q_\gamma\lambda_{\gamma}}{h''_{1}(b)-\lambda_{\gamma} h'_{1}(b)},\\
	c_{1,2}(b, \gamma)&=\frac{c_{1,1}(b, \gamma) h_1'(b) - q_\gamma}{\lambda_{\gamma}},
	\end{split}\qquad b>0
\end{equation}
\par}
For fixed prospective thresholds $0\leq b_1<b_2$, substitute the coefficients in \eqref{f4.1} into the two regional solutions. Continuity of the value at $b_2$ is then equivalent to the periodic value-matching condition \eqref{cond1}, which becomes the following identity; see the proof of Proposition \ref{pr1}:
\begin{equation}\label{f4.2}
	0\leq b_{1}<b_{2} \quad\text{and}\quad c_{1,1}(b_{2}, \gamma)\bigg[ h_{1}(b_{2})-h_{1}(b_{1})\bigg] = b_{2} - b_{1} - \alpha.
\end{equation}

\begin{prop}\label{pr1}
	Let $x_{\br}=0$, hence $\br=(0,b_1,b_2)$, and suppose that $b_1,b_2$ satisfy \eqref{f4.2}.  Then the function $v_{\gamma,\br}\in \hol([0,\infty))\cap \hol^2((0,\infty))$, defined by
	\begin{equation}\label{eq3.1.0}
		v_{\gamma,\br}(x)=
		\begin{cases}
			c_{1,1}(b_2,\gamma)h_1(x),
			&0\leq x<b_2,\\[1mm]
			c_{1,2}(b_2,\gamma)
			\expo^{\lambda_\gamma(x-b_2)}
			+\dfrac{\gamma}{\gamma+\delta}
			\left[
			x-b_1-\alpha+v_{\gamma,\br}(b_1)
			+\dfrac{\eta}{\gamma+\delta}
			\right],
			&x\geq b_2,
		\end{cases}
	\end{equation}
	is a solution of the regional differential equation \eqref{eq4.2}, subject to the boundary condition \eqref{eq4.3}.
\end{prop}
To determine the optimal dividend thresholds $b_1^\gamma$ and $b_2^\gamma$, we use Proposition \ref{pr1} to seek a pair $(b_1,b_2)$ for which the associated function $v_{\gamma,\br}$ in \eqref{eq3.1.0} satisfies the hypotheses of Theorem \ref{ver0}.

Set $\Delta_\theta\eqdef\theta_+-\theta_-=h_1'(0)$ and define $\mathscr G_0(b)\eqdef b-\frac{h_1(b)}{\Delta_\theta}$ for $b>0$.  Let $b_{2,\alpha_{0}}>0$ be the unique positive solution of $h_1'(b_{2,\alpha_{0}})=\Delta_\theta$, and define
\begin{equation}\label{alpha1}
\alpha_0\eqdef \mathscr G_0(b_{2,\alpha_{0}})
	=b_{2,\alpha_{0}}-\frac{h_1(b_{2,\alpha_{0}})}{\Delta_\theta}.
\end{equation}

At the transition between the boundary case $b_1^\gamma=0$ and the interior case $b_1^\gamma>0$, the marginal condition is $v'(0+)=c_{1,1}(b_2,\gamma)\Delta_\theta=1$. Combining this condition with \eqref{f4.2} at $b_1=0$ gives $\mathscr G_0(b_2)=\alpha$ and $c_{1,1}(b_2,\gamma)=1/\Delta_\theta$. The function $\mathscr G_0$ attains its positive maximum $\alpha_0$ at $b_{2,\alpha_{0}}$. Step~2 of the proof of Proposition~\ref{T1} in Subsection~\ref{proof1} shows that a finite critical Poisson rate $\gamma_\alpha>0$ can occur only when $0<\alpha<\alpha_0$, and that the decreasing branch of $\mathscr G_0$ yields no such rate.

For $0<\alpha<\alpha_0$, there exists a unique $b_{2,\alpha}\in(0,b_{2,\alpha_{0}})$ satisfying $\mathscr G_0(b_{2,\alpha})=\alpha$.  For each $0<\alpha<\alpha_0$, Step~2 of the proof of Proposition~\ref{T1} establishes the existence of a unique critical Poisson rate $\gamma_\alpha>0$ satisfying
\begin{equation}\label{gamma0}
c_{1,1}(b_{2,\alpha},\gamma_\alpha)=\frac1{\Delta_\theta}.
\end{equation}

\begin{prop}\label{T1}
	Assume that $\mu\geq2\eta$ and let $\alpha_0$ be defined by \eqref{alpha1}. When $0<\alpha<\alpha_0$, let $b_{2,\alpha}$ and $\gamma_\alpha$ be defined as above.
	
	\begin{enumerate}
	\item[(i)] Suppose that $0<\alpha<\alpha_0$.
		
		If $\gamma>\gamma_\alpha$, there exists a pair
		$0<b_1^\gamma<b_2^\gamma$ satisfying
		\begin{align*}
			c_{1,1}(b_2^\gamma,\gamma)h_1'(b_1^\gamma)&=1,\\
			c_{1,1}(b_2^\gamma,\gamma)
			\bigl[h_1(b_2^\gamma)-h_1(b_1^\gamma)\bigr]
			&=b_2^\gamma-b_1^\gamma-\alpha.
		\end{align*}
		
		If $0<\gamma\leq\gamma_\alpha$, then $b_1^\gamma=0$, and
		$b_2^\gamma$ is the unique solution of
		\begin{equation}\label{eq2-b1zero}
		c_{1,1}(b_2^\gamma,\gamma)h_1(b_2^\gamma) =b_2^\gamma-\alpha.
		\end{equation}
		In particular, $b_2^{\gamma_\alpha}=b_{2,\alpha}$.
		
		\item[(ii)] Suppose that $\alpha\geq\alpha_0$. Then, for every
		$\gamma>0$, $b_1^\gamma=0$, and $b_2^\gamma$ is the unique solution of \eqref{eq2-b1zero}.
	\end{enumerate}
For each selected pair, $v=v_{\gamma,\br^\gamma}$ in \eqref{eq3.1.0} belongs to $\hol([0,\infty))\cap \hol^2((0,\infty))$, is strictly increasing, has at most linear growth, and satisfies
	\[
	v'(x)>0\quad(x>0),\qquad
	\lim_{x\to\infty}v'(x)=\frac{\gamma}{\gamma+\delta}.
	\]
		Moreover, $b_1^\gamma=\inf\{x>0:v'(x)<1\}$, and $b_2^\gamma$ is the unique zero on $(b_1^\gamma,\infty)$ in \eqref{eq2}. Furthermore, $v$ is strictly concave on $(0,\infty)$ if $c_{1,2}(b_2^\gamma,\gamma)<0$; strictly concave on $(0,b_2^\gamma)$ and linear on $[b_2^\gamma,\infty)$ if $c_{1,2}(b_2^\gamma,\gamma)=0$; and strictly concave on $(0,\bar a)$ and strictly convex on $(\bar a,\infty)$ for a unique $\bar a\in(0,b_2^\gamma)$ if $c_{1,2}(b_2^\gamma,\gamma)>0$.  The strategy $\pi^*=(u^*,(\xi_i^*)_{i\geq1})$, with $u^*\equiv1$ and $\xi_i^*=(X_{T_i-}^*-b_1^\gamma)
			\uno_{\{X_{T_i-}^*\geq b_2^\gamma\}}$ is admissible and optimal among all admissible strategies. In particular, $v_{\gamma,\br^\gamma}(x)=v_\alpha^{\pi^*}(x)=v_\alpha(x),$ for $x\geq0$.
\end{prop}

\subsubsection{The intermediate non-cheap case: $\eta<\mu<2\eta$}

In the intermediate reinsurance regime $\eta<\mu<2\eta$, the candidate value function need not be globally concave, since the presence of a fixed dividend transaction cost may lead to a change in the sign of its second derivative. We therefore construct a strictly increasing solution by solving the HJB equation on the regions determined by the retention and dividend controls. On regions where the optimal retention is interior, the solution satisfies $v'>0$ and $v''<0$, allowing us to use the inverse transformation of $-\ln v'$, as in H\o jgaard and Taksar \cite{HT1999}, Taksar \cite{T2000}, and Kelbert and Moreno-Franco \cite{KM2025}.

We seek a candidate with a positive retention threshold $x_{\br}$, with $0<u^*(x)<1$ for $0<x<x_{\br}$ and $u^*(x)=1$ for $x\geq x_{\br}$. Hence the candidate satisfies the nonlinear equation \eqref{eq4.1} below $x_{\br}$. Since there is no intervention below $b_2$, the common starting point for both configurations is the nonlinear equation without intervention on $(0,\min\{b_2,x_{\br}\})$.

We first construct an auxiliary function $F$ from the solution of the equation without intervention. We continue this solution beyond the point at which its retention control reaches one and use the resulting function to determine the dividend thresholds in both configurations.

Put
\begin{equation}\label{int-constants}
	A=\frac{\mu^2}{2\sigma^2},\quad
	d=\mu-\eta,\quad
	Q_0=\frac dA,\quad
	\kappa=1+\frac\delta A,\quad
	Q^*=\frac{\sigma^2}{\mu}.
\end{equation}

Setting the intervention term in \eqref{eq4.1} to zero gives
\begin{equation}\label{int-hjb-N}
	-A\frac{(v')^2}{v''}-d v'-\delta v=0.
\end{equation}
For each $s>0$, consider a solution $v(\cdot;s)$ of \eqref{int-hjb-N} satisfying the initial conditions $v(0;s)=0$ and $v'(0+;s)=s$. The parameter $s$ represents the initial slope, which will be determined later by the matching conditions. Since $v'(\cdot;s)>0$ and $v''(\cdot;s)<0$ on the interior-retention region, we introduce the inverse transformation
\[
v'(x;s)=\expo^{-z},\qquad
x=\chi(z),\qquad Q(z)=\chi'(z).
\]
We have $v''=-\expo^{-z}/Q$. In \eqref{int-hjb-N} this gives $\delta v(\chi(z);s)=\expo^{-z}(AQ-d)$. Differentiating in $z$ and using $(v\circ\chi)'=\expo^{-z}Q$ gives
\begin{equation}\label{int-vpp}
	v''(x;s)=-\frac{\expo^{-z}}{Q(z)},\qquad
	AQ'-(A+\delta)Q+d=0.
\end{equation}

The initial condition $v'(0+;s)=s$ corresponds to $z_0=-\ln s$. Moreover, evaluating \eqref{int-hjb-N} at zero gives $Q(z_0)=Q_0$. Setting $t=z-z_0$, $Q_N(t)=Q(z_0+t)$ and $\chi_N(t)=\chi(z_0+t)$, and solving the resulting initial-value problem \eqref{int-vpp}, we obtain
\begin{align}\label{int-QN}
	Q_N(t)
	&=\frac{Q_0}{\kappa}
	[1+(\kappa-1)\expo^{\kappa t}],\\
	\chi_N(t)
	&=\frac{Q_0}{\kappa}t+
	\frac{Q_0(\kappa-1)}{\kappa^2}
	(\expo^{\kappa t}-1).\notag
\end{align}

In particular, $\chi_N(0)=0$ and $\chi_N'(t)=Q_N(t)>0$ for $t\geq0$. Since $z=z_0+t$, we have $v'(\chi_N(t);s)=\expo^{-(z_0+t)}=s\expo^{-t}$. By the chain rule, $\frac{d}{dt}v(\chi_N(t);s) =s\expo^{-t}Q_N(t).$ Integrating from $0$ to $t$ and using $v(\chi_N(0);s)=v(0;s)=0$, we obtain
\[v(\chi_N(t);s)=s\int_0^t\expo^{-r}Q_N(r)\,\der r=\frac{sQ_0}{\kappa}[\expo^{(\kappa-1)t}-\expo^{-t}].
\]
Thus $v(\cdot;s)=sF$, where $F$ is independent of the initial slope $s$ and is characterized, on the interior-retention region, by
\begin{equation}\label{int-F}
	F'(\chi_N(t))=\expo^{-t},\quad
	F(\chi_N(t))=
	\frac{Q_0}{\kappa}
	[\expo^{(\kappa-1)t}-\expo^{-t}],\quad
	F''(\chi_N(t))=
	-\frac{\expo^{-t}}{Q_N(t)}.
\end{equation}
Consequently, $F(0)=0$, $F'(0)=1$, and $F''<0$ throughout this region. In particular,
\begin{equation}\label{int-zero}
	v''(0+;s)=-\frac A d v'(0+;s),\qquad
	u^*(0+)=\frac{2(\mu-\eta)}{\mu}\in(0,1).
\end{equation}

The interior retention control reaches its upper bound when $Q_N=Q^*$. Since $0<Q_0<Q^*$ for $\eta<\mu<2\eta$, and $Q_N$ is strictly increasing from $Q_0$ to infinity, this equation has exactly one solution $t_*>0$. The corresponding saturation threshold is
\begin{equation}\label{int-xb0}
	t_*=\frac1\kappa
	\ln\frac{\kappa Q^*/Q_0-1}{\kappa-1},
	\qquad
	x_{t_{*}}=\chi_N(t_*).
\end{equation}
Since $Q_N$ and $\chi_N$ do not depend on $s$, neither does $x_{t_{*}}$.

We extend $F$ beyond $x_{t_{*}}$ by solving \eqref{eq4.2} without dividend intervention,
\begin{equation}\label{full-retention-no-intervention}
\frac12\sigma^2F''+\eta F'-\delta F=0,
\end{equation}
with $F$ and $F'$ matched at $x_{t_{*}}$. At saturation the interior retention reaches one, so the two regional equations agree there and determine the same $F''$. We use this continuation as a reference profile for locating the dividend thresholds. Put
\[
D_\delta=\sqrt{\eta^2+2\delta\sigma^2},
\quad
r_\pm=\frac{-\eta\pm D_\delta}{\sigma^2},
\quad
w_b=\expo^{-t_*}.
\]
Then, writing $h=x-x_{t_{*}}$, we obtain
\begin{align}\label{int-F-saturated}
	F'(x)&=C_+\expo^{r_+h}
	+C_-\expo^{r_-h},
	\qquad
	C_\pm=w_b\frac{D_\delta\mp d}{2D_\delta}>0,\\
	F(x)&=F(x_{t_{*}})
	+\frac{C_+}{r_+}(\expo^{r_+h}-1)
	+\frac{C_-}{r_-}(\expo^{r_-h}-1).\notag
\end{align}

At $x_{t_{*}}$, we have $F''(x_{t_{*}})=-w_b/Q^*<0$, whereas
\[
F'''(x)=r_+^2C_+\expo^{r_+h}
+r_-^2C_-\expo^{r_-h}>0,
\qquad x>x_{t_{*}}.
\]
Moreover, $F''(x)$ eventually becomes positive. Hence $F''$ vanishes exactly once, and $F'$ decreases to a unique positive minimum before increasing to infinity. The minimum is attained at
\begin{equation}\label{int-xd}
	x_d=x_{t_{*}}
	+\frac1{r_+-r_-}
	\ln\frac{-r_-C_-}{r_+C_+},
	\qquad
	m_F=F'(x_d)>0,\qquad
	s_{\max}=\frac1{m_F}.
\end{equation}
Thus $x_d>x_{t_{*}}$.

For a trial slope $s$, we use the reference profile $sF$ to determine the dividend thresholds $b_1(s)$ and $b_2(s)$. Paying down from $b_2$ to $b_1$ gives the shareholders $b_2-b_1-\alpha$. Thus \eqref{cond1} becomes 
	\begin{equation}\label{condF}
	sF(b_2)=b_2-b_1-\alpha+sF(b_1),
	\end{equation}
	or equivalently $\alpha=\int_{b_1}^{b_2}[1-sF'(x)]\,\der x$. If $s\geq s_{\max}$, the integrand is nonpositive everywhere and the equation has no solution for $\alpha>0$. Lemma \ref{int-capacity-lemma} gives the maximum attainable integral for each $s\in(0,s_{\max})$ and identifies the slopes for which the trial pair exists.

The pair serves both configurations. If $b_2(s)\geq x_{t_{*}}$, retention reaches one at $x_{\br}=x_{t_{*}}$ and the equation becomes linear there (configuration A, including equality). If $b_2(s)<x_{t_{*}}$, intervention starts at $b_2(s)$ while retention is still interior. The continuation then solves the nonlinear equation \eqref{eq4.1} with intervention until retention reaches one (configuration B). In each configuration the remaining matching conditions select $s$ and hence the thresholds $b_i^\gamma$.

\begin{lema}[Value-matching capacity]\label{int-capacity-lemma}
For $0<s\leq1$ set $b_1(s)=0$.  For $1<s<s_{\max}$ let $b_1(s)\in(0,x_d)$ be the first solution of $sF'=1$.  For every $0<s<s_{\max}$ let $x_+(s)>x_d$ be the solution on the increasing side.  Then
\[
sF'(x)<1,\qquad b_1(s)<x<x_+(s).
\]
Define
\begin{equation}\label{int-area}
\mathscr C(s)=\int_{b_1(s)}^{x_+(s)}[1-sF'(x)]\,\der x, \qquad s\in(0,s_{\max}).
\end{equation}
The function $\mathscr C$ is continuous and strictly decreasing, with
\[
\mathscr C(0+)=\infty,\qquad
\mathscr C(s_{\max}-)=0,
\]
and there is a unique $s_\alpha\in(0,s_{\max})$ such that $\mathscr C(s_\alpha)=\alpha$.  For $0<s<s_\alpha$ there is a unique first value-matching point $b_2(s)\in(b_1(s),x_+(s))$ given by
\begin{equation}\label{int-value-matching}
\alpha=\int_{b_1(s)}^{b_2(s)}[1-sF'(x)]\,\der x.
\end{equation}
It is continuous and strictly increasing, and satisfies
\begin{equation}\label{int-b2-derivative}
b_2'(s)=\frac{F(b_2(s))-F(b_1(s))}{1-sF'(b_2(s))}>0.
\end{equation}
Moreover,
\[
b_2(0+)=\alpha,\qquad b_2(s_\alpha-)=x_+(s_\alpha).
\]
\end{lema}

The proof is given in Appendix \ref{proof-intermediate-technical}.

{\bf Configuration A ($b_2\geq x_{\br}$).} Here $x_{\br}=x_{t_{*}}$, so the final branch is \eqref{max1} with $\bar{x}_{0}=b_2$ and $g(x)=g(x;s)=x-b_1(s)-\alpha+sF(b_1(s))$. By \eqref{condF}, we have $g(b_2;s)=sF(b_2)$. Continuity of the two branches at $b_2$ then gives $c=c_A(s)=\delta sF(b_2)/\beta_\gamma-\eta\gamma/\beta_\gamma^2$. First-derivative matching then requires $sF'(b_2)=q_\gamma+\lambda_\gamma c_A(s)$.

After continuity has fixed $c_A(s)$, define the difference between the two one-sided slopes at $b_2$, i.e., $R_A(s)=v'(b_2-)-v'(b_2+)$, by
\begin{equation}\label{int-RA}
R_A(s)=sF'(b_2)-q_\gamma-
\lambda_\gamma\left[\frac{\delta sF(b_2)}{\beta_\gamma}-
\frac{\eta\gamma}{\beta_\gamma^2}\right].
\end{equation}
We impose $R_A(s)=0$ to match the first derivatives at $b_2$. At the dividend threshold \eqref{cond1} gives zero intervention gain, i.e., $g(b_2;s)-v(b_2)=0$. The regional equations then give the same second derivative, including when $b_2=x_{\br}$. The parameter domain for configuration A is
\begin{equation}\label{int-DA}
\mathcal D_A=\{s\in(0,s_\alpha):b_2(s)\geq x_{t_{*}}\}.
\end{equation}

\begin{prop}[Candidate solution in configuration A]\label{int-A-candidate}
Assume $0<\eta<\mu<2\eta$. Let $s\in\mathcal D_A$ satisfy $R_A(s)=0$ and set $b_i=b_i(s)$ and $\br_s=(x_{t_{*}},b_1,b_2)$. Then
\begin{equation}\label{int-A-candidate-value}
v_{\gamma,\br_s}(x)=
\begin{cases}
sF(x),&0\leq x\leq b_2,\\[1mm]
c_A(s)\expo^{\lambda_\gamma(x-b_2)}+q_\gamma\left[x-b_1-\alpha+sF(b_1)+\dfrac\eta{\beta_\gamma}\right],&x>b_2,
\end{cases}
\end{equation}
where $c_A(s)=\delta sF(b_2)/\beta_\gamma-\eta\gamma/\beta_\gamma^2$. This function belongs to $\hol([0,\infty))\cap\hol^2((0,\infty))$ and satisfies the corresponding regional differential system. 
\end{prop}
The interface conditions are verified in Appendix \ref{proof-intermediate-technical}.
\begin{lema}[Configuration A]\label{int-A-lemma}
For $\mathcal D_A$ as in \eqref{int-DA}, if $\alpha\geq x_{t_{*}}$, then $\mathcal D_A=(0,s_\alpha)$. If $0<\alpha<x_{t_{*}}$, there is a unique $s_c\in(0,s_\alpha)$ with $b_2(s_c)=x_{t_{*}}$, and $\mathcal D_A=[s_c,s_\alpha)$.  The residual $R_A$ is continuous on the corresponding interval and
\begin{equation}\label{int-RA-upper-sign}
\lim_{s\uparrow s_\alpha}R_A(s)>0.
\end{equation}
If $\mathcal D_A$ begins at zero, then
\begin{equation}\label{int-RA-zero-sign}
\lim_{s\downarrow0}R_A(s)
=-\frac\gamma{\beta_\gamma}+\frac{\lambda_\gamma\eta\gamma}{\beta_\gamma^2}<0.
\end{equation}
\end{lema}

The proof is given in Appendix \ref{proof-intermediate-technical}.

We now determine the parameter ranges that distinguish configurations A and B. To this end, we study their common boundary, where the retention and dividend thresholds coincide. The resulting critical values will be used to state the optimality results for both configurations.

{
	This calculation applies when the full-retention intervention branch starts at $x_{\br}$, as in configuration B and at the common boundary $b_2=x_{\br}$. Writing $p=v'(x_{\br})$ for the common slope,  the interior retention rule in \eqref{u^*} gives, at the saturation limit, $v''(x_{\br}-)=-(\mu/\sigma^2)p$, while \eqref{full-retention-tail-derivatives} gives $v''(x_{\br}+)=\lambda_\gamma(p-q_\gamma)$. Since $\lambda_\gamma$ is the negative root of \eqref{f1}, we have $-\lambda_\gamma>2\eta/\sigma^2>\mu/\sigma^2$. Equating these second derivatives gives the required slope
	\begin{equation}\label{matched-saturation-slope}
		p_\gamma=\frac{\lambda_\gamma q_\gamma}{\lambda_\gamma+\mu/\sigma^2}>0.
	\end{equation}
	In configuration B, we select $s$ by requiring the slope at the first point of full retention to equal $p_\gamma$.
	\par}
At the A/B boundary $b_2=x_{t_{*}}$, evaluating \eqref{int-hjb-N} for $F$ at saturation \eqref{int-xb0} gives
\begin{equation}\label{int-boundary-identity}
\delta F(x_{t_{*}})=(\eta-\mu/2)F'(x_{t_{*}}).
\end{equation}
Writing $p_c=s_cF'(x_{t_{*}})$, we substitute \eqref{int-boundary-identity} into \eqref{int-RA} to obtain
\[
R_A(s_c)=\left[1-\frac{\lambda_\gamma(\eta-\mu/2)}{\beta_\gamma}\right]p_c
-\frac\gamma{\beta_\gamma}\left[1-\frac{\lambda_\gamma\eta}{\beta_\gamma}\right],
\]
Using the second characteristic equation in \eqref{f1} at $r=\lambda_\gamma$ and the definition of $p_\gamma$ in \eqref{matched-saturation-slope} gives
\begin{equation}\label{intermediate-boundary-coefficient}
\frac\gamma{\beta_\gamma}\left[1-\frac{\lambda_\gamma\eta}{\beta_\gamma}\right]
=\left[1-\frac{\lambda_\gamma(\eta-\mu/2)}{\beta_\gamma}\right]
p_\gamma.
\end{equation}
Substituting \eqref{intermediate-boundary-coefficient} into the expression for $R_A(s_c)$ gives
\begin{equation}\label{int-residual-match}
R_A(s_c)=C_\gamma[p_c-p_\gamma],\qquad
C_\gamma=1-\frac{\lambda_\gamma(\eta-\mu/2)}{\beta_\gamma}>0,
\end{equation}
At the common boundary of configurations A and B, where $b_2=x_{\br}=x_{t_{*}}$, the condition $R_A(s_c)=0$ is therefore equivalent to $p_c=p_\gamma$.

By \eqref{matched-saturation-slope},
\[
p_\gamma<1
\quad\Longleftrightarrow\quad
-\delta\lambda_\gamma>\beta_\gamma\frac\mu{\sigma^2}.
\]
Equality can hold only when $-\lambda_\gamma=\beta_\gamma\mu/(\delta\sigma^2)$.  Substitution in \eqref{f1} and division by $\beta_\gamma>0$ give $\frac{\beta_\gamma}\delta=\frac{2\eta}{\mu}
+\frac{2\sigma^2\delta}{\mu^2}$. 
The left-minus-right side of $-\delta\lambda_\gamma>\beta_\gamma\mu/\sigma^2$ is continuous, positive at $\gamma=0$, negative for sufficiently large $\gamma$, and this equality uniquely determines $\gamma=\gamma^\dagger$.  Therefore
\begin{equation*}
p_\gamma<1\quad\Longleftrightarrow\quad\gamma<\gamma^\dagger,
\end{equation*}
where
\begin{equation}\label{int-gamma-dagger}
\gamma^\dagger=
\frac{\delta[\mu(2\eta-\mu)+2\sigma^2\delta]}{\mu^2}>0.
\end{equation}
For $\gamma<\gamma^\dagger$, define
\begin{equation}\label{int-s0}
s_0=\frac{p_\gamma}{F'(x_{t_{*}})},\qquad
J(s)=\int_{b_1(s)}^{x_{t_{*}}}[1-sF'(x)]\,\der x.
\end{equation}
Because $s_0F'(x_{t_{*}})=p_\gamma<1$ and $F'(x_d)<F'(x_{t_{*}})$, one has $0<s_0<s_{\max}$ and $b_1(s_0)<x_{t_{*}}<x_+(s_0)$.  For $s$ with $b_1(s)<x_{t_{*}}$, endpoint cancellation gives
\begin{equation*}
J'(s)=-[F(x_{t_{*}})-F(b_1(s))]<0.
\end{equation*}
Accordingly the critical cost is
\begin{equation}\label{int-alpha-c}
\alpha_c(\gamma)=J(s_0)>0.
\end{equation}

Because $F'>0$ and $b_1(s_0)<x_{t_{*}}$, $\alpha_c(\gamma)<x_{t_{*}}$.


\begin{prop}[Optimal strategy in configuration A]\label{int-A-optimal}
Assume $0<\eta<\mu<2\eta$. If $\gamma\geq\gamma^\dagger$, or if $0<\gamma<\gamma^\dagger$ and $\alpha\geq\alpha_c(\gamma)$, there is $s_A\in\mathcal D_A$ with $R_A(s_A)=0$. Put $b_i^\gamma=b_i(s_A)$ and $\br^\gamma=(x_{t_{*}},b_1^\gamma,b_2^\gamma)$. Then $v_\alpha(x)=v_{\gamma,\br^\gamma}(x)$ for $x\geq0$, with the latter function given by \eqref{int-A-candidate-value}. It belongs to $\hol([0,\infty))\cap\hol^2((0,\infty))$, is nonnegative, strictly increasing, and has at most linear growth. Furthermore $v_\alpha'(0+)=s_A$, $v_\alpha'(x)>0$ for $x>0$, and $v_\alpha'(x)\to\gamma/(\delta+\gamma)$ as $x\to\infty$.

If $b_2^\gamma<x_d$, the function is strictly concave on $(0,\infty)$. If $b_2^\gamma\geq x_d$, it is strictly concave on $(0,x_d)$ and convex on $[x_d,\infty)$, with a linear branch when $b_2^\gamma=x_d$ and strict convexity when $b_2^\gamma>x_d$.

The optimal retention and dividend selectors are
\[
u^*(x)=\begin{cases}\mu Q_N(t(x))/\sigma^2,&0\leq x<x_{t_{*}},\\1,&x\geq x_{t_{*}},\end{cases}
\qquad \xi^*(x)=(x-b_1^\gamma)\uno_{\{x\geq b_2^\gamma\}},
\]
where $t(x)$ is the unique solution of $x=\chi_N(t)$ on $[0,t_*]$. Globally, $b_1^\gamma$ maximizes $v_\alpha(x)-x$ on $[0,\infty)$, and $b_2^\gamma>b_1^\gamma$ is the unique zero of $x-b_1^\gamma-\alpha+v_\alpha(b_1^\gamma)-v_\alpha(x)$ on $(b_1^\gamma,\infty)$. The resulting strategy $\pi^*$ is admissible and optimal: $v_\alpha=v_\alpha^{\pi^*}$. When $0<\gamma<\gamma^\dagger$ and $\alpha=\alpha_c(\gamma)$, the boundary root $s_A=s_c$ gives $b_2^\gamma=x_{t_{*}}$.
\end{prop}
The existence and verification arguments are given in Appendix \ref{proof-intermediate-technical}.

{\bf Configuration B ($b_2<x_{\br}$).} Fix $s\in(0,s_\alpha)$ with $b_2(s)<x_{t_{*}}$, and set $b_i=b_i(s)$ as in Lemma \ref{int-capacity-lemma}. The branch up to $b_2$ is $v=sF$.

On $(b_2,x_{\br})$, paying down to $b_1$ gives the gain $g(x;s)-v(x)$, where $g(x;s)=x-b_1-\alpha+sF(b_1)$. By \eqref{condF}, $g(b_2;s)=sF(b_2)$. With $A$ and $d$ from \eqref{int-constants}, \eqref{eq4.1} becomes
\[
-A\frac{(v')^2}{v''}-d v'-\beta_\gamma v+\gamma g(x;s)=0,
\qquad b_2<x<x_{\br}.
\]
Continue the logarithmic-slope coordinate $z=-\ln v'(x)$ from \eqref{int-vpp}, and write $x=\chi_I(z)$ and $Q_I(z)=\chi_I'(z)$. Substituting $v'=\expo^{-z}$ and $v''=-\expo^{-z}/Q_I(z)$ gives
\[
\beta_\gamma v(\chi_I(z))
=\expo^{-z}[AQ_I(z)-d]+\gamma g(\chi_I(z);s).
\]
Since $b_1$ and $s$ are fixed, $\partial_x g(x;s)=1$. Differentiating the displayed identity in $z$ and using $\frac{\der}{\der z}v(\chi_I(z))=\expo^{-z}Q_I(z)$ gives
\[
AQ_I'(z)=(A+\beta_\gamma-\gamma\expo^z)Q_I(z)-d.
\]
At $b_2$, we set $\chi_I(z_2)=b_2$ and match $v'$ by taking $z_2=-\ln[sF'(b_2)]$. Matching $v''$ through \eqref{int-vpp} fixes the initial value of $Q_I$. With $z_0=-\ln s$, $\kappa_\gamma=1+\beta_\gamma/A$ and $\rho=\gamma/A$, the initial-value problem is
\begin{equation}\label{int-QI}
Q_I'=(\kappa_\gamma-\rho \expo^z)Q_I-Q_0,\qquad
Q_I(z_2)=Q_N(z_2-z_0).
\end{equation}
The initial value in \eqref{int-QI} is the value of the no-intervention solution \eqref{int-QN} at $b_2$. Using the integrating factor $H_{z_2}(z)=\exp[-\kappa_\gamma(z-z_2)+\rho(\expo^z-\expo^{z_2})]$ gives
\begin{equation}\label{int-QI-integral}
Q_I(z)=\frac{Q_I(z_2)-Q_0\int_{z_2}^zH_{z_2}(r)\,\der r}
{H_{z_2}(z)}.
\end{equation}
To locate the first point of full retention, i.e., the first $z\geq z_2$ such that $Q_I(z)=Q^*$, define
\begin{align*}
\Delta(z;s)&=Q_I(z_2)-Q_0\int_{z_2}^zH_{z_2}(r)\,\der r
-Q^*H_{z_2}(z),\\
z_*&=\ln\frac{A+\beta_\gamma-d/Q^*}{\gamma}.
\end{align*}
By \eqref{int-QI-integral}, $\Delta(z;s)=H_{z_2}(z)[Q_I(z)-Q^*]$. Since $H_{z_2}(z)>0$, the first zero of $\Delta(\cdot;s)$ gives the first point of full retention. Since
\begin{equation}\label{int-Delta-derivative}
\Delta'(z;s)=H_{z_2}(z)
[(\kappa_\gamma-\rho \expo^z)Q^*-Q_0],
\end{equation}
if $z_2<z_*$, $\Delta(\cdot;s)$ is strictly increasing on $[z_2,z_*]$ and strictly decreasing on $(z_*,\infty)$. If $z_2\geq z_*$, it is strictly decreasing on $(z_2,\infty)$.

For $b_2(s)<x_{t_{*}}$ put
\begin{equation}\label{int-Phi}
\Phi_B(s)=\Delta(z_*;s),\qquad
\mathcal E_B=\{s\in(0,s_\alpha):b_2(s)<x_{t_{*}},\ z_2(s)<z_*,\
\Phi_B(s)\geq0\}.
\end{equation}

For $s\in\mathcal E_B$ let $z_b(s)$ be the first solution of $\Delta(z;s)=0$ on $[z_2,z_*]$. Lemma \ref{int-B-lemma} below establishes that $Q_I>0$ up to this first saturation. The interior branch has slope $\expo^{-z_b(s)}$ there. Matching the first and second derivatives of the final full-retention intervention branch requires the slope $p_\gamma$ in \eqref{matched-saturation-slope}. Define $R_B(s)$ as the difference between the slope at the first point of full retention and the required slope $p_\gamma$
\begin{equation}\label{int-RB}
R_B(s)=\expo^{-z_b(s)}-p_\gamma.
\end{equation}
For a given $s$, the first contact $Q_I(z_b(s))=Q^*$ locates the retention threshold. The equation $R_B(s)=0$ selects the initial slope $s$ for which the candidate matches the first two derivatives of the final branch. The dividend thresholds of the resulting candidate are $b_1(s)$ and $b_2(s)$.

To recover the interior branch from \eqref{int-QI}, put $x=\chi_I(z)=b_2+\int_{z_2}^{z}Q_I(r)\,\der r$ and define $v(x)$ by the displayed identity for $\beta_\gamma v(\chi_I(z))$ above. By \eqref{int-QI}, the derivative in $z$ of its right-hand side is $\beta_\gamma\expo^{-z}Q_I(z)$. Thus $v'(x)=\expo^{-z}$ and $v''(x)=-\expo^{-z}/Q_I(z)$. At $z=z_2$, the no-intervention equation \eqref{int-hjb-N} gives $\expo^{-z_2}[AQ_I(z_2)-d]=\delta sF(b_2)$. Together with $g(b_2;s)=sF(b_2)$ this gives $v(b_2+)=sF(b_2)$, completing the match at $b_2$.

\begin{prop}[Candidate solution in configuration B]\label{int-B-candidate}
Assume $0<\eta<\mu<2\eta$. Let $s\in\mathcal E_B$ satisfy $R_B(s)=0$, set $b_i=b_i(s)$, and put
\[
x_{\br_s}=b_2+\int_{z_2}^{z_b}Q_I(r)\,\der r,\qquad \br_s=(x_{\br_s},b_1,b_2).
\]
For $b_2\leq x\leq x_{\br_s}$, let $z(x;s)$ be the unique solution of $x=b_2+\int_{z_2}^{z(x;s)}Q_I(r)\,\der r$. Then
\begin{equation}\label{int-B-candidate-value}
v_{\gamma,\br_s}(x)=\begin{cases}
sF(x),&0\leq x\leq b_2,\\[1mm]
\dfrac{\expo^{-z(x;s)}[AQ_I(z(x;s))-d]+\gamma[x-b_1-\alpha+sF(b_1)]}{\beta_\gamma},&b_2<x<x_{\br_s},\\[3mm]
c_B(s)\expo^{\lambda_\gamma(x-x_{\br_s})}+q_\gamma\left[x-b_1-\alpha+sF(b_1)+\dfrac\eta{\beta_\gamma}\right],&x\geq x_{\br_s},
\end{cases}
\end{equation}
where $c_B(s)=-\mu\expo^{-z_b}/(\sigma^2\lambda_\gamma^2)$. The function belongs to $\hol([0,\infty))\cap\hol^2((0,\infty))$ and satisfies the regional differential system.
\end{prop}
Positivity of $Q_I$ gives existence and uniqueness of $z(x;s)$. At saturation $Q_I(z_b)=Q^*$; matching second derivatives yields $c_B$, and matching first derivatives gives $R_B(s)=0$, or $\expo^{-z_b}=p_\gamma$. Value matching at $x_{\br}$ then follows from \eqref{intermediate-tail-value-identity}, proved in Appendix \ref{proof-intermediate-technical}, where all interfaces are checked. At the common boundary $\alpha=\alpha_c(\gamma)$, configuration A uses the coincident thresholds $b_2=x_{\br}=x_{t_{*}}$.

\begin{lema}[Configuration B]\label{int-B-lemma}
For $s\in\mathcal E_B$, let $z_b(s)$ be the first solution of $\Delta(z;s)=0$ in $[z_2,z_*]$.  Then $Q_I$ remains in $(0,Q^*)$ on $(z_2,z_b)$, and \eqref{int-RB} is well defined.  On every connected component of $\mathcal E_B$  the first-contact map and  $R_B$ are continuous.  If a component has a lower endpoint $s_h$ in the interior of $\{b_2<x_{t_{*}}\}$ with $s_h>0$, then
\begin{equation*}
\Phi_B(s_h)=0,\qquad z_b(s_h)=z_*,\qquad
R_B(s_h)=\expo^{-z_*}-p_\gamma<0.
\end{equation*}
\end{lema}

The proof is given in Appendix \ref{proof-intermediate-technical}.

\begin{prop}[Optimal strategy in configuration B]\label{int-B-optimal}
Assume $0<\eta<\mu<2\eta$, $0<\gamma<\gamma^\dagger$, and $0<\alpha<\alpha_c(\gamma)$. There exists $s_B\in\mathcal E_B$ satisfying $R_B(s_B)=0$. Put $b_i^\gamma=b_i(s_B)$ and
\[
x_{\br^\gamma}=b_2^\gamma+\int_{z_2(s_B)}^{z_b(s_B)}Q_I(r)\,\der r,\qquad
\br^\gamma=(x_{\br^\gamma},b_1^\gamma,b_2^\gamma).
\]
Then $b_2^\gamma<x_{\br^\gamma}$ and $v_\alpha(x)=v_{\gamma,\br^\gamma}(x)$ for $x\geq0$, where the latter is given by \eqref{int-B-candidate-value}. The function belongs to $\hol([0,\infty))\cap\hol^2((0,\infty))$, is nonnegative, strictly increasing and strictly concave on $(0,\infty)$, and has at most linear growth. Moreover $v_\alpha'(0+)=s_B$, $v_\alpha'(x)>0$ for $x>0$, and $v_\alpha'(x)\to\gamma/(\delta+\gamma)$ as $x\to\infty$.

The optimal selectors are
\[
u^*(x)=\begin{cases}
\mu Q_N(t(x))/\sigma^2,&0\leq x<b_2^\gamma,\\
\mu Q_I(z(x;s_B))/\sigma^2,&b_2^\gamma\leq x<x_{\br^\gamma},\\
1,&x\geq x_{\br^\gamma},
\end{cases}
\qquad \xi^*(x)=(x-b_1^\gamma)\uno_{\{x\geq b_2^\gamma\}},
\]
where $x=\chi_N(t(x))$. Globally, $b_1^\gamma$ maximizes $v_\alpha(x)-x$ on $[0,\infty)$, and $b_2^\gamma>b_1^\gamma$ is the unique zero of $x-b_1^\gamma-\alpha+v_\alpha(b_1^\gamma)-v_\alpha(x)$ on $(b_1^\gamma,\infty)$. The resulting strategy $\pi^*$ is admissible and optimal, and $v_\alpha=v_\alpha^{\pi^*}$.
\end{prop}
The proof, including existence, the global selectors and the application of Theorem \ref{ver0}, is given in Appendix \ref{proof-intermediate-technical}.

\subsection{Cheap reinsurance}

For $\mu=\eta$, both configurations start from the same power branch. We first construct that branch, determine where its retention reaches one in the absence of intervention and establish the boundary at which retention and intervention switch at the same point. We then determine the dividend thresholds in each configuration.

\begin{rem}[Singular cheap endpoint]\label{cheap-singular-endpoint}
At $\mu=\eta$, \eqref{int-constants} gives $d=Q_0=0$ and the finite-slope solution \eqref{int-QN} degenerates. The initial branch is $v(x)=Cx^p$, with $C>0$, $0<p<1$ and $v'(0+)=+\infty$. Verification uses Theorem \ref{ver0}.
\end{rem}

Use $A$ and $Q^*$ from \eqref{int-constants}. With $\eta=\mu$, the coefficient $d$ in \eqref{int-hjb-N} vanishes. Substituting $v(x)=Cx^p$ into that equation determines $p$, and the retention condition $u^*(x^\star)=1$ determines $x^\star$.
\begin{equation}\label{cheap-constants}
p=\frac{\delta}{A+\delta}\in(0,1),\qquad x^\star=(1-p)Q^*.
\end{equation}
For $v(x)=Cx^p$ one has
\begin{equation}\label{cheap-power-control}
v'=Cpx^{p-1},\qquad v''=Cp(p-1)x^{p-2},\qquad
-\frac{\mu v'}{\sigma^2v''}=\frac{x}{x^\star}.
\end{equation}
Thus the continuous selector is $x/x^\star$ before saturation and is equal to one at $x^\star$.

We construct an auxiliary no-intervention profile $H_0$ by continuing $x^p$ beyond $x^\star$ with full retention. Matching the value and slope at $x^\star$ using the roots $\theta_-<0<\theta_+$ of \eqref{f1} evaluated at $\eta=\mu$ gives
\begin{align}\label{cheap-H0}
h_3(h)&=a_+\expo^{\theta_+h}+a_-\expo^{\theta_-h},\\
a_+&=\frac{p(x^\star)^{p-1}-\theta_-(x^\star)^p}
{\theta_+-\theta_-},\qquad
a_-=\frac{\theta_+(x^\star)^p-p(x^\star)^{p-1}}
{\theta_+-\theta_-},\notag\\
H_0(x)&=\begin{cases}x^p,&0\leq x\leq x^\star,\\
h_3(x-x^\star),&x\geq x^\star.
\end{cases}\notag
\end{align}
At $x^\star$, the retention ratio in \eqref{cheap-power-control} is one. Equations \eqref{int-hjb-N} and \eqref{full-retention-no-intervention}, with $\eta=\mu$, therefore give the same second derivative, and $H_0\in\hol^2((0,\infty))$.

The point $x^\star$ is the first point of full retention along this no-intervention profile. If $x^\star<b_2$, full retention is reached at $x_{\br}=x^\star$ before intervention is active (configuration C). If $b_2<x^\star$, intervention begins while retention is interior (configuration D); only the power branch is used up to $b_2$, and the continuation with intervention reaches full retention at $x_{\br}>x^\star$, as shown below. The common boundary $b_2=x^\star=x_{\br}$ is treated in Proposition \ref{cheap-boundary}.

{
Use the same characteristic root $\lambda_\gamma$ from \eqref{f1} with $\eta=\mu$. At saturation in configuration D, first- and second-derivative matching give the slope $p_\gamma$ in \eqref{matched-saturation-slope}, evaluated at $\eta=\mu$. The reciprocal used to classify the cheap configurations is
\begin{equation}\label{cheap-a-gamma}
a_\gamma=\frac1{p_\gamma}
=\frac{\beta_\gamma}{\gamma}\left(1+\frac{\mu}{\sigma^2\lambda_\gamma}\right).
\end{equation}
\par}
To record the precise monotonicity needed below, put $R_\gamma=\sqrt{\mu^2+2\sigma^2\beta_\gamma}$ and $c=\mu^2+2\sigma^2\delta$.  Then
\[
a_\gamma=\frac{R_\gamma(R_\gamma-\mu)}{R_\gamma^2-c},\qquad
\operatorname{sgn}\frac{\der a_\gamma}{\der R_\gamma}
=\operatorname{sgn}\{\mu(R_\gamma^2+c)-2cR_\gamma\}.
\]
Consequently $a_\gamma$ is continuous, tends to infinity as $\gamma\downarrow0$, and is strictly decreasing as long as $a_\gamma\geq1$; it stays below one after crossing that level and tends to one from below as $\gamma\to\infty$.  This is the monotonicity relevant to every level larger than one.

\subsubsection{The power-threshold parametrization}

When $b_2\leq x^\star$, both dividend thresholds lie on the power branch. The ratio $\omega=b_2/b_1$ parametrizes the pair in configuration D and at the common boundary. In configuration C, where $b_2>x^\star$, we instead determine the thresholds using the continued profile $H_0$. The boundary equation $B_\alpha(\omega)=x^\star$ determines $\omega_*$ and is used below to identify the critical intensity. For $\omega>1$ define
\begin{equation}\label{cheap-D-B}
D(\omega)=(\omega-1)-\frac{\omega^p-1}{p},\qquad
b_1(\omega)=\frac\alpha{D(\omega)},\qquad
b_2(\omega)=B_\alpha(\omega)=\frac{\alpha\omega}{D(\omega)}.
\end{equation}
On the power branch, $v'(b_1)=1$ gives $C=b_1^{1-p}/p$. Substituting $b_2=\omega b_1$ and this coefficient into \eqref{cond1} gives $\alpha=b_1D(\omega)$, which yields \eqref{cheap-D-B}. Moreover,
\begin{equation*}
D(\omega)-\omega D'(\omega)
=\frac{1-p}{p}(1-\omega^p)<0,\qquad
B_\alpha'(\omega)=\alpha\frac{D-\omega D'}{D^2}<0.
\end{equation*}
Since $B_\alpha(1+)=\infty$ and $B_\alpha(\infty)=\alpha$, for $0<\alpha<x^\star$ there is a unique $\omega_*>1$ such that
\begin{equation}\label{ch2: gamma_cond_1}
B_\alpha(\omega_*)=x^\star.
\end{equation}
At the common boundary, the slope from the power branch is $\omega_*^{p-1}$, and the final branch requires slope $a_\gamma^{-1}$ by \eqref{cheap-a-gamma}. Equating the slopes gives the critical intensity
\begin{equation}\label{ch2: gamma_cond_2}
a_{\bar\gamma_1}=\omega_*^{1-p};
\end{equation}
Since $\omega_*^{1-p}>1$, the monotonicity of $a_\gamma$ gives a unique solution for $0<\alpha<x^\star$. In this cost range, the constructions below give C for $\gamma>\bar\gamma_1$ and D for $\gamma<\bar\gamma_1$. If $\alpha\geq x^\star$, C is the relevant construction for every $\gamma>0$.

{\bf Configuration C ($x_{\br}=x^\star\leq b_2$).}

Fix a trial pair $(b_1,b_2)$. Before $b_2$, take $v=CH_0$. Above $b_2$, use \eqref{max1} with $\eta=\mu$, $\bar{x}_{0}=b_2$ and $g(x)=x-b_1-\alpha+CH_0(b_1)$. Write $c_2$ for the tail coefficient. Matching the slope and the value at $b_2$ gives
\[
CH_0'(b_2)=\lambda_\gamma c_2+q_\gamma,\qquad c_2=\frac{CH_0'(b_2)-q_\gamma}{\lambda_\gamma},
\]
\[
CH_0(b_2)=c_2+q_\gamma\left[b_2-b_1-\alpha+CH_0(b_1)+\frac\mu{\beta_\gamma}\right].
\]
Substituting for $c_2$ into the continuity equation gives $C(b_1,b_2)$ below. We select the dividend thresholds by maximizing this coefficient over the trial domain
\begin{equation}\label{cheap-s-domain}
\mathcal C_\alpha=\{(b_1,b_2):b_1\geq0,\quad
b_2\geq\max\{b_1+\alpha,x^\star\}\},
\end{equation}
put
\begin{equation}\label{cheap-C-S}
C(b_1,b_2)=
\frac{q_\gamma[1-\lambda_\gamma
(b_2-b_1-\alpha+\mu/\beta_\gamma)]}
{H_0'(b_2)-\lambda_\gamma H_0(b_2)
+q_\gamma\lambda_\gamma H_0(b_1)}.
\end{equation}

\begin{lema}[Existence in configuration C]\label{cheap-S-existence}
If $\alpha\geq x^\star$ and $\gamma>0$, or if $0<\alpha<x^\star$ and $\gamma>\bar\gamma_1$, there is at least one $(b_1,b_2)\in\mathcal C_\alpha$, with $b_1>0$ and $b_2>x^\star$, and in fact $b_2>b_1+\alpha$, at which $C$ has an interior maximum.  Every such point satisfies
\begin{align}\label{cheap-S-barrier-system}
C H_0'(b_1)&=1,\\
C[H_0''(b_2)-\lambda_\gamma H_0'(b_2)]
+q_\gamma\lambda_\gamma&=0,\notag\\
C[H_0(b_2)-H_0(b_1)]&=b_2-b_1-\alpha,\notag
\end{align}
where $c_2=[CH_0'(b_2)-q_\gamma]/\lambda_\gamma$.
\end{lema}

The proof is given in Appendix \ref{proof-cheap-technical}.

For any pair from Lemma \ref{cheap-S-existence}, define
\begin{equation}\label{cheap-S-value}
v_C(x)=\begin{cases}
C H_0(x),&0\leq x<b_2,\\
c_2\expo^{\lambda_\gamma(x-b_2)}+q_\gamma
[x-b_1-\alpha+C H_0(b_1)+\mu/\beta_\gamma],&x\geq b_2.
\end{cases}
\end{equation}
For the maximizing pair, the first equation in \eqref{cheap-S-barrier-system} gives $v_C'(b_1)=1$, the second matches $v_C''$ at $b_2$, and the third gives dividend indifference \eqref{cond1}. The coefficient $c_2$ matches $v_C'$ at $b_2$, and \eqref{cheap-C-S} matches the value there. Thus $v_C\in\hol([0,\infty))\cap\hol^2((0,\infty))$.

{\bf Configuration D ($b_2<x^\star<x_{\br}$).} Assume $0<\alpha<x^\star$ and $0<\gamma<\bar\gamma_1$, so $a_\gamma>\omega_*^{1-p}$. For each trial $\omega$, \eqref{cheap-D-B} fixes $b_1$ and $b_2$, and $v'(b_1)=1$ fixes the coefficient $C$ of the power branch.
For a trial parameter $\omega\in(\omega_*,a_\gamma^{1/(1-p)})$, set
\begin{equation}\label{cheap-I-barriers}
b_1=\frac\alpha{D(\omega)},\quad b_2=B_\alpha(\omega),\quad
C=\frac{b_1^{1-p}}p,\quad z_2=(1-p)\ln\omega,\quad
Q_2=\frac{b_2}{1-p}.
\end{equation}
For the trial power branch $v(x)=Cx^p$, the inequality $\omega>\omega_*$ gives $b_2<x^\star$. Because $\omega>1$ and $0<p<1$, $v'(b_2)=\expo^{-z_2}=\omega^{p-1}<1$.  This is the endpoint inequality used below to identify the global periodic selector.

On $(b_2,x_{\br})$, paying down to the fixed level $b_1$ gives the intervention gain $g(x)-v(x)$ with $g(x)=x-b_1-\alpha+Cb_1^p$. Thus \eqref{eq4.1} takes the form used in B with $d=0$, i.e., $\beta_\gamma v(\chi_I(z))=A\expo^{-z}Q_I(z)+\gamma g(\chi_I(z))$. Since $g'=1$, differentiation gives \eqref{int-QI} with $Q_0=0$. At $b_2$ we match the value and slope of the power branch and set $Q_I(z_2)=Q_2=-v'(b_2-)/v''(b_2-)$ to match its second derivative. With $\kappa_\gamma$ and $\rho$ as in B, this gives
\begin{align}\label{cheap-QI}
Q_I(z)&=Q_2\exp\{\kappa_\gamma(z-z_2)
-\rho(\expo^z-\expo^{z_2})\},\\
\chi_I(z)&=b_2+\int_{z_2}^zQ_I(r)\,\der r,\qquad
v_I(\chi_I(z))=Cb_2^p+\int_{z_2}^z\expo^{-r}Q_I(r)\,\der r.
\notag
\end{align}
The integral representation gives $v_I'=\expo^{-z}$ and $v_I''=-\expo^{-z}/Q_I$, so the three initial conditions match $v$, $v'$ and $v''$ at $b_2$. To check the undifferentiated equation, write $y=\expo^{-z}$. By \eqref{int-QI} with $Q_0=0$,
\[
\frac{\der}{\der x}\{AyQ_I-\beta_\gamma v_I+\gamma g(x)\}
=Ay\frac{Q_I'-Q_I}{Q_I}-\beta_\gamma y+\gamma=0.
\]
At $b_2$, \eqref{int-hjb-N} gives $AyQ_I=\delta Cb_2^p$, and \eqref{cond1} gives $g(b_2)=Cb_2^p$. The bracket is therefore zero at $b_2$ and throughout the interior-intervention branch.

Matching the first and second derivatives at $x_{\br}$ with the final full-retention branch gives $y_b=p_\gamma=a_\gamma^{-1}$ by \eqref{matched-saturation-slope} with $\eta=\mu$, hence $z_b=\ln a_\gamma$. The saturation condition to impose on a trial parameter is $Q_I(\ln a_\gamma)=Q^*=\sigma^2/\mu$. Using $Q^*=x^\star/(1-p)$, $Q_2=B_\alpha(\omega)/(1-p)$, and \eqref{cheap-QI}, this condition is equivalent to
\[
\ln\frac{x^\star}{B_\alpha(\omega)}=\kappa_\gamma[\ln a_\gamma-(1-p)\ln\omega]-\rho[a_\gamma-\omega^{1-p}].
\]
Rearranging gives the equation for the trial parameter $\omega$, i.e., $\mathcal R_D(\omega)=0$, where
\begin{align}\label{cheap-I-residual}
&\mathcal R_D(\omega)=
\rho(\omega^{1-p}-a_\gamma)
-\kappa_\gamma\ln\frac{\omega^{1-p}}{a_\gamma}
+\ln\frac{B_\alpha(\omega)}{x^\star}.
\end{align}

At the upper endpoint $\mathcal R_D=\ln[B_\alpha(\omega)/x^\star]<0$. At $\omega=\omega_*$ it is positive: with $f(y)=\rho y-\kappa_\gamma\ln y$, $\mathcal R_D(\omega_*)=f(\omega_*^{1-p})-f(a_\gamma)>0$,  because $f'<0$ on this interval; indeed $a_\gamma<\kappa_\gamma/\rho$ follows directly from \eqref{cheap-a-gamma}.  The residual extends continuously to both endpoints. Hence continuity gives at least one zero $\omega$ of \eqref{cheap-I-residual}.  Fix any such zero. Since $z_2<\ln a_\gamma<\ln(\kappa_\gamma/\rho)$, $Q_I$ is positive and strictly increasing up to this first hitting. Set
\begin{equation*}
x_{\br}=\chi_I(\ln a_\gamma),\qquad y_b=a_\gamma^{-1},\qquad
c_3=\frac{y_b-q_\gamma}{\lambda_\gamma},
\end{equation*}
The feedback equals $b_2/x^\star$ at $b_2$ and grows on the interior-intervention branch with spatial derivative strictly smaller than $1/x^\star$.  Therefore it remains below $x/x^\star$ until its first hitting of one, which proves $x_{\br}>x^\star$; the calculation is given in the proof of Lemma \ref{cheap-matching-selectors}.
Using \eqref{max1} with $\eta=\mu$, $\bar{x}_{0}=x_{\br}$ and $g(x)=x-b_1-\alpha+Cb_1^p$, the final full-retention intervention branch is
\begin{equation}\label{cheap-I-tail}
v_T(x)=c_3\expo^{\lambda_\gamma(x-x_{\br})}+q_\gamma
[x-b_1-\alpha+Cb_1^p+\mu/\beta_\gamma],\qquad x\geq x_{\br}.
\end{equation}

\begin{lema}[Matching and selectors in the cheap regime]
\label{cheap-matching-selectors}
Every candidate $v_C$ above, and the candidate formed from $Cx^p$, $v_I$, and $v_T$ in configuration D, belongs to $\hol([0,\infty))\cap \hol^2((0,\infty))$.  Its feedback is locally Lipschitz, $v'\geq1$ on $(0,b_1]$, and $v'<1$ on $(b_1,\infty)$. It attains both the continuous and periodic HJB maxima; in particular,
\[
\xi^*(x)=(x-b_1)\uno_{\{x\geq b_2\}}
\]
is a global selector of $\mathcal Mv$. The candidate has linear growth with
\begin{equation}\label{cheap-asymptotic-slope}
\lim_{x\to\infty}v'(x)=q_\gamma.
\end{equation}
Every selected candidate is strictly increasing, with $v'(x)>0$ for $x>0$ and $v'(0+)=+\infty$.  In configuration C, it is strictly concave when $b_2<x_m$, where $x_m>x^\star$ is the unique zero of $H_0''$; strictly concave on $(0,b_2)$ and linear thereafter when $b_2=x_m$; and strictly concave on $(0,x_m)$ and strictly convex thereafter when $b_2>x_m$.  In configuration D it is strictly concave on $(0,\infty)$.
\end{lema}

The proof is given in Appendix \ref{proof-cheap-technical}.

\begin{prop}[Optimality away from the cheap boundary]\label{cheap-away}
If $\eta=\mu$ and either $\alpha\geq x^\star$, or $0<\alpha<x^\star$ and $\gamma>\bar\gamma_1$, configuration C supplies at least one candidate with $x_{\br}=x^\star<b_2$.  If $0<\alpha<x^\star$ and $0<\gamma<\bar\gamma_1$, configuration D supplies at least one candidate with $b_2<x^\star<x_{\br}$.  In every case the associated strategy is admissible and
\[
v(x)=v_\alpha^{\pi^*}(x)=v_\alpha(x),\qquad x\geq0.
\]
The value function has the regularity, strict monotonicity, derivative limits, and curvature classification stated in Lemma \ref{cheap-matching-selectors}.
\end{prop}

\begin{proof}
Existence follows from Lemma \ref{cheap-S-existence} in configuration C and from the opposite endpoint signs of \eqref{cheap-I-residual} in configuration D.  Lemma \ref{cheap-matching-selectors} verifies the regularity, growth, and both selector hypotheses.  The feedback is bounded and locally Lipschitz, so the candidate SDE is strongly well posed; the periodic two-threshold payments are admissible.  The bounded-coefficient estimate in Theorem \ref{ver0} gives the required terminal limit.  Its verification part therefore yields the claim.
\end{proof}

\begin{prop}[Cheap boundary]\label{cheap-boundary}
Assume $\eta=\mu$, $0<\alpha<x^\star$, and $\gamma=\bar\gamma_1$. Put
\[
b_1^\star=\frac{x^\star}{\omega_*},\quad b_2^\star=x^\star,
\quad C_\star=\frac{(b_1^\star)^{1-p}}p,
\]
$\bar q=\bar\gamma_1/(\delta+\bar\gamma_1)$, $\bar\lambda=\lambda_{\bar\gamma_1}$, $y_\star=\omega_*^{p-1}=1/a_{\bar\gamma_1}$, and $c_\star=(y_\star-\bar q)/\bar\lambda$.  Then
\begin{equation}\label{cheap-boundary-value}
v(x)=\begin{cases}
C_\star x^p,&0\leq x<x^\star,\\[1mm]
c_\star \expo^{\bar\lambda(x-x^\star)}+
\bar q[x-b_1^\star-\alpha+v(b_1^\star)
+\mu/(\delta+\bar\gamma_1)],&x\geq x^\star
\end{cases}
\end{equation}
is a verified candidate with
\[
b_2=x_{\br}=x^\star,\qquad u^*(x)=\min\{1,x/x^\star\},\qquad
\xi_i^*=(X_{T_i-}^*-b_1^\star)
\uno_{\{X_{T_i-}^*\geq x^\star\}}.
\]
The function belongs to $\hol([0,\infty))\cap\hol^2((0,\infty))$ and the displayed strategy is admissible. Consequently $v=v_\alpha^{\pi^*}=v_\alpha$. Moreover, $v'(0+)=+\infty$, $v'(x)>0$ for $x>0$, $\lim_{x\to\infty}v'(x)=\bar q$, and $v$ is strictly concave on $(0,\infty)$.
\end{prop}

The proof is given in Appendix \ref{proof-cheap-technical}.



\section*{Funding}
This research   was supported by project HSE-BR-2025-39, implemented as part of the Basic
Research Program at HSE University.

\section*{Declaration of competing interest}

The authors declare that they have no known competing financial interests or personal relationships that could have appeared to influence the work reported in this paper.

\appendix

\section{Proofs of some technical results}

The appendix contains the proof of Lemma \ref{zero-residual-reward}, followed by the technical arguments for the very-expensive, intermediate, and cheap reinsurance regimes.

\subsection{Probabilistic proofs for Section \ref{S2}}\label{proof-probabilistic}

\begin{proof}[Proof of Lemma \ref{zero-residual-reward}]
	The inequality $\tau_0^\pi\leq\tau^\pi$ follows directly from the definitions. The controlled surplus is càdlàg, is continuous between intervention times, and has only the downward jumps $\Delta X_{T_i}^\pi=-\xi_i^\pi$. An admissible intervention cannot create strict ruin because $X_{T_i}^\pi=X_{T_i-}^\pi-\xi_i^\pi\geq0$ whenever $T_i\leq\tau^\pi$. Consequently, $X_{t\wedge\tau^\pi}^\pi\geq0$; if ruin occurs through a continuous crossing, continuity gives $X_{\tau^\pi}^\pi=0$, while an intervention cannot produce a negative post-jump state. Thus, on $\{\tau^\pi<\infty\}$, one has $X_{\tau^\pi}^\pi=0$.

	The original drift $\eta-\mu+\mu u_t^\pi$ need not be non-positive. We use a finite-horizon change of measure to remove the control-dependent term $\mu u_t^\pi$ and leave the non-positive drift $\eta-\mu$. Fix $T<\infty$. Since $B$ is an $\mathbb H$-Brownian motion and $\E\left[\exp\left(\frac12\int_0^T\frac{\mu^2}{\sigma^2}\,ds\right)\right] = \exp\left(\frac{\mu^2T}{2\sigma^2}\right)<\infty$, 
	Novikov's condition holds on $[0,T]$; hence, by Girsanov's theorem (see, e.g., \cite[Chapter 3, Section 5]{KS1991}), the exponential below is a strictly positive martingale of mean one and defines a probability measure $\mathbb Q^T$ on $\mathcal H_T$ equivalent to $\Pro$:
	\[
	\frac{\der\mathbb Q^T}{\der\Pro}\bigg|_{\mathcal H_T}
	=\exp\!\left\{-\frac{\mu}{\sigma}B_T-\frac12\frac{\mu^2}{\sigma^2}T\right\}.
	\]
	Girsanov's theorem gives the $\mathbb Q^T$-Brownian motion $B_t^T=B_t+(\mu/\sigma)t$, $0\leq t\leq T$. Therefore, up to $\tau^\pi\wedge T$, \eqref{SDE1} can be rewritten under the probability measure $\mathbb Q^T$ as
	\begin{equation*}
		\der X_t^\pi=(\eta-\mu)\,\der t+\sigma u_t^\pi\,\der B_t^T-\der L_t^\pi.
	\end{equation*}

	Let $Y_t=X_{t\wedge\tau^\pi}^\pi$ for $0\leq t\leq T$. The preceding path argument and the equivalence of $\mathbb Q^T$ and $\Pro$ imply that $Y_t\geq0$ for all $t\in[0,T]$, $\mathbb Q^T$-a.s. Since $u^\pi$ is bounded, the stochastic integral $M_t=\sigma\int_0^{t\wedge\tau^\pi}u_s^\pi\,\der B_s^T$, $0\leq t\leq T$, is a continuous square-integrable martingale under $\mathbb Q^T$. Moreover, since $\mu\geq\eta$ and $L^\pi$ is non-decreasing, the process $A_t=(\mu-\eta)(t\wedge\tau^\pi)+L_{t\wedge\tau^\pi}^\pi$ is non-decreasing. The identity $Y_t=x+M_t-A_t\geq0$ gives $0\leq A_t\leq x+M_t$. Hence $A_t$ and $Y_t$ are integrable under $\mathbb Q^T$. Conditional expectation of this identity at two deterministic times, using the martingale property of $M$ and the monotonicity of $A$, shows that $Y$ is a supermartingale.

	Put $\widehat{\tau}_0^\pi=\tau_0^\pi\wedge T$, and, for each deterministic rational $q\in[0,T]$, $R_q=(\tau_0^\pi\vee q)\wedge\tau^\pi\wedge T$. Both $\widehat{\tau}_0^\pi$ and $R_q$ are bounded stopping times. Since $\tau_0^\pi\leq\tau^\pi$, one has $\widehat{\tau}_0^\pi\leq R_q$: on $\{\tau_0^\pi\leq T\}$ every term in the minimum defining $R_q$ is at least $\tau_0^\pi=\widehat{\tau}_0^\pi$, while on $\{\tau_0^\pi>T\}$ both stopping times equal $T$. Optional sampling for the non-negative supermartingale $Y$ yields $0\leq\E_{\mathbb Q^T}[Y_{R_q}\mid\mathcal H_{\widehat{\tau}_0^\pi}]\leq Y_{\widehat{\tau}_0^\pi}$.

	The event $\{\tau_0^\pi\leq T\}$ belongs to $\mathcal H_{\widehat{\tau}_0^\pi}$, and on this event $Y_{\widehat{\tau}_0^\pi}=X_{\tau_0^\pi}^\pi=0$. The conditional inequality and non-negativity therefore imply $Y_{R_q}=0$, $\mathbb Q^T$-a.s., on $\{\tau_0^\pi\leq T\}$. Taking the intersection over the countable set of rational $q$ gives a single event of $\mathbb Q^T$-probability one on which these equalities hold simultaneously. If $\tau_0^\pi\leq t<\tau^\pi\wedge T$, choose rationals $q_n\downarrow t$ with $q_n<\tau^\pi\wedge T$; then $R_{q_n}=q_n$, and right-continuity gives $X_t^\pi=0$. Equivalence of $\mathbb Q^T$ and $\Pro$ transfers this finite-horizon conclusion to the original measure. Letting $T$ range through the positive integers then establishes \eqref{zero-state-before-strict-ruin} for every $t\in[\tau_0^\pi,\tau^\pi)$.

	If $\tau_0^\pi<\tau^\pi$, the preceding argument shows that the surplus remains at zero throughout $[\tau_0^\pi,\tau^\pi)$. If $\tau_0^\pi<T_i<\tau^\pi$, \eqref{zero-state-before-strict-ruin} gives $X_{T_i-}^\pi=0$. If $\tau_0^\pi<T_i=\tau^\pi$, the same equality follows by taking the left limit as $t\uparrow\tau^\pi$. In either case, admissibility forces $0\leq\xi_i^\pi\leq X_{T_i-}^\pi=0$, so $\xi_i^\pi=0$. Thus the rewards accumulated up to $\tau_0^\pi$ and $\tau^\pi$ agree almost surely, proving \eqref{zero-residual-reward-formula} and \eqref{payoff-stopped-at-zero}. Starting from $x=0$ gives $\tau_0^\pi=0$, and the same argument yields $v_\alpha^\pi(0)=0$ for every $\pi\in\mathcal A$; taking the supremum gives $v_\alpha(0)=0$.
\end{proof}

\subsection{Proofs of Propositions \ref{pr1} and \ref{T1}}\label{proof1}

\begin{proof}[Proof of Proposition \ref{pr1}]
	Recall the homogeneous profile $h_1$ in \eqref{f2}, the trial coefficients in \eqref{f4.1}, and the dividend matching condition \eqref{f4.2}.

	Since $v_{\gamma,\br}(0)=0$ and $x_{\br}=0$, the solution of \eqref{eq4.2} on $(0,b_2)$ has the form $v_{\gamma,\br}(x)=k_1h_1(x)$.  On $(b_2,\infty)$, use \eqref{max1} with $\bar{x}_{0}=b_2$ and exponential coefficient $c_3$.

	The first- and second-derivative matching equations \eqref{very-expensive-derivative-match}, evaluated at $b=b_2$, identify the coefficients as $k_1=c_{1,1}(b_2,\gamma)$ and $c_3=c_{1,2}(b_2,\gamma)$.
	
	It remains to verify continuity at $b_2$. Using \eqref{eq4.2} without intervention on the lower branch, \eqref{saturated-intervention-ode} on the upper branch, and the derivative-matching conditions \eqref{very-expensive-derivative-match}, we obtain
	\begin{align*}
		(\delta+\gamma)
		\bigl[
		v_{\gamma,\br}(b_2+)-v_{\gamma,\br}(b_2-)
		\bigr]
		=
		\gamma\Bigl[
		b_2-b_1-\alpha
		-c_{1,1}(b_2,\gamma)
		\bigl(h_1(b_2)-h_1(b_1)\bigr)
		\Bigr].
	\end{align*}
	The right-hand side is zero by \eqref{f4.2}. Therefore, $v_{\gamma,\br}$, $v_{\gamma,\br}'$, and $v_{\gamma,\br}''$ are continuous at $b_2$. Since the lower branch satisfies $v_{\gamma,\br}(0)=0$, the piecewise function belongs to $\hol([0,\infty))\cap\hol^2((0,\infty))$ and solves \eqref{eq4.2}--\eqref{eq4.3}.
\end{proof}

\begin{proof}[Proof of Proposition \ref{T1}]
Use $\beta_\gamma$ and $q_\gamma$ from \eqref{discount-and-tail-slope}, $h_1$ from \eqref{f2}, and the roots of \eqref{f1}. The thresholds $\alpha_0$ and, when $0<\alpha<\alpha_0$, $\gamma_\alpha$ are defined in \eqref{alpha1} and \eqref{gamma0}, respectively. We use $\Delta_\theta$ from the definition preceding \eqref{alpha1}.

Put
\[
s_\gamma=\sqrt{\eta^2+2\sigma^2\beta_\gamma},\qquad
\lambda_\gamma=-\frac{\eta+s_\gamma}{\sigma^2}.
\]
For \(b\geq0\), define $D_\gamma(b)=h_1''(b)-\lambda_\gamma h_1'(b)$.  The no-intervention equation \eqref{full-retention-no-intervention} for $h_1$ and the second characteristic equation in \eqref{f1} give
\begin{equation}\label{regI-D-identities}
D_\gamma(b)=\frac{s_\gamma-\eta}{\sigma^2}h_1'(b)
+\frac{2\delta}{\sigma^2}h_1(b)>0.
\end{equation}
In particular, $c_{1,1}(b,\gamma)>0$ by \eqref{f4.1}.

\medskip
{
\noindent\emph{Step 1: the Brownian specialization of the dividend band.}
By \eqref{f1}, $\varphi_\gamma=(s_\gamma-\eta)/\sigma^2$. Write $K=2/(\sigma^2\Delta_\theta)$. In the notation of Avanzi et al.~\cite[Sections 3 and 7]{ALW2021}, the Brownian scale function is $W_\delta=Kh_1$ on $[0,\infty)$. Their tilted scale function satisfies
\[
Z'_{\gamma,\delta}(b)
=\gamma K\left(\frac{\theta_+\expo^{\theta_+b}}{\varphi_\gamma-\theta_+}
-\frac{\theta_-\expo^{\theta_-b}}{\varphi_\gamma-\theta_-}\right)
=\frac{\sigma^2K}{2}D_\gamma(b).
\]
The first equality follows by differentiating the integral representation of $Z_{\gamma,\delta}$ for the Brownian scale function. The second uses $(\varphi_\gamma-\theta_+)(\varphi_\gamma-\theta_-)=2\gamma/\sigma^2$ and $\varphi_\gamma+\lambda_\gamma=\theta_++\theta_-$. Also $\sigma^2\varphi_\gamma(-\lambda_\gamma)=2\beta_\gamma$. Thus, under $(b_l,b_u,\kappa)=(b_1,b_2,\alpha)$, their equation (37) is $(\sigma^2K/2)\Phi_\gamma(b_1,b_2)=0$, where
\begin{equation}\label{regI-Phi}
\Phi_\gamma(b_1,b_2)=
(b_2-b_1-\alpha)D_\gamma(b_2)
+\lambda_\gamma\frac{\gamma}{\beta_\gamma}
[h_1(b_2)-h_1(b_1)].
\end{equation}
Since $D_\gamma>0$, this equation is equivalent to \eqref{f4.2}.} Their Lemma 7.2 gives a unique root $b_2^s(b_1)>b_1+\alpha$, and the proof of that lemma gives $\partial_{b_2}\Phi_\gamma(b_1,b_2^s(b_1))>0$.

At a matched pair, formula (35) of \cite{ALW2021} gives the lower branch $\gamma W_\delta(x)/[\varphi_\gamma Z'_{\gamma,\delta}(b_2)]$. The identities above reduce this coefficient to $c_{1,1}(b_2,\gamma)$ when the branch is written as a multiple of $h_1$. On the upper branch the Brownian value solves \eqref{saturated-intervention-ode}, by conditioning on the next decision time or exit from the branch. The bound $0\leq v(x)\leq x+\eta/\delta$ from Section~\ref{S2} excludes its growing exponential mode. First-derivative matching then gives $c_{1,2}$ in \eqref{f4.1}. This identifies the Brownian value with \eqref{eq3.1.0}.

The implicit function theorem applied to \eqref{regI-Phi}, together with the positivity of $\partial_{b_2}\Phi_\gamma$ at the root established above, gives a continuously differentiable root map $b_2^s$, including a right derivative at zero. We use this map to select the lower threshold.

Write $b_2=b_2^s(b_1)$ and define
\[
\mathcal N_\gamma(b_1)=D_\gamma(b_2)+\lambda_\gamma q_\gamma h_1'(b_1),\qquad
(b_2^s)'(b_1)=\frac{\mathcal N_\gamma(b_1)}{\partial_{b_2}\Phi_\gamma(b_1,b_2)}.
\]
At a zero of $\mathcal N_\gamma$, $c_{1,1}(b_2,\gamma)h_1'(b_1)=1$ and value matching \eqref{f4.2} yields
\[
\frac{h_1(b_2)-h_1(b_1)}{h_1'(b_1)}=b_2-b_1-\alpha.
\]
Since $h_1''' >0$, if $h_1''(b_1)\geq0$ the left side is strictly greater than $b_2-b_1$, a contradiction. Hence $h_1''(b_1)<0$. At such a zero $(b_2^s)'=0$, and $\mathcal N_\gamma'=\lambda_\gamma q_\gamma h_1''(b_1)>0$. Every zero is therefore a strict upward crossing, and there is at most one. If $\mathcal N_\gamma(0)<0$ and there were no zero, $b_2^s$ would be decreasing, contradicting $b_2^s(b_1)>b_1+\alpha\to\infty$. If $\mathcal N_\gamma(0)\geq0$, no positive zero exists; in the equality case the derivative at zero is positive. We select
\[
b_1^\gamma=\begin{cases}0,&\mathcal N_\gamma(0)\geq0,\\
\text{the unique zero of }\mathcal N_\gamma,&\mathcal N_\gamma(0)<0,\end{cases}\qquad b_2^\gamma=b_2^s(b_1^\gamma).
\]
Consequently $v'(0+)\leq1$ in the boundary case and $v'(b_1^\gamma)=1$, $h_1''(b_1^\gamma)<0$ in the interior case. The uniqueness here concerns only this scalar selection, not the optimal strategy.

\medskip
\noindent\emph{Step 2: the thresholds \(\alpha_0\) and \(\gamma_\alpha\).}
The function \(h_1''\) is strictly increasing, because \(h_1'''=\theta_+^3\expo^{\theta_+b}-\theta_-^3\expo^{\theta_-b}>0\). Therefore \(h_1'\), initially decreasing, has one minimum and then increases to infinity.  Since \(h_1'(0)=\Delta_\theta\), there is a unique \(b_{2,\alpha_{0}}>0\) satisfying \(h_1'(b_{2,\alpha_{0}})=\Delta_\theta\).  For the function $\mathscr G_0$ defined before Proposition~\ref{T1}, the identity $\mathscr G_0'=1-h_1'/\Delta_\theta$ gives strict increase on $(0,b_{2,\alpha_{0}})$ and strict decrease thereafter. Its maximum is $\alpha_0=\mathscr G_0(b_{2,\alpha_{0}})>0$.

For the boundary case \(b_1=0\), set $Z(b,\gamma)=D_\gamma(b)
+\lambda_\gamma\frac{\gamma}{\beta_\gamma}\Delta_\theta $. Equations \eqref{regI-D-identities} and \eqref{regI-Phi} imply
\begin{equation}\label{regI-Z-factor}
Z(b,\gamma)=D_\gamma(b)
[1-\Delta_\theta c_{1,1}(b,\gamma)]
\end{equation}
and
\begin{equation}\label{regI-ZQ}
Z(b,\gamma)=0,\quad\Phi_\gamma(0,b)=0
\quad\Longleftrightarrow\quad
c_{1,1}(b,\gamma)=\frac1{\Delta_\theta},\quad \mathscr G_0(b)=\alpha.
\end{equation}
For fixed \(b>0\), put \(k_\gamma=-\lambda_\gamma\) and let \(k_\delta=-\theta_-\).  Substitution in \eqref{regI-D-identities} shows that \(c_{1,1}(b,0+)=0\), \(c_{1,1}(b,\infty)=1/h_1'(b)\), and that the level equation \(c_{1,1}=1/\Delta_\theta\) is equivalent to
\begin{equation}\label{regI-level-equation}
\left(\frac{\sigma^2}{2}k_\gamma-\eta\right)
\{k_\gamma[\Delta_\theta-h_1'(b)]-h_1''(b)\}
=\delta\Delta_\theta,\qquad k_\gamma>k_\delta.
\end{equation}
If \(E_b(k)\) denotes the left side minus \(\delta\Delta_\theta\), then
\[
E_b'(k)=\sigma^2[\Delta_\theta-h_1'(b)]k
-\frac{\sigma^2}{2}h_1''(b)
-\eta[\Delta_\theta-h_1'(b)],\qquad
E_b''(k)=\sigma^2[\Delta_\theta-h_1'(b)].
\]
Moreover \(E_b(k_\delta)<0\).  When \(b<b_{2,\alpha_{0}}\), the function is convex and tends to infinity, so it has exactly one zero to the right of \(k_\delta\).  When \(b\geq b_{2,\alpha_{0}}\), one has \(h_1'(b)\geq\Delta_\theta\), \(h_1''(b)>0\), and hence \(E_b'(k_\delta)=(\Delta_\theta-h_1'(b))(\sigma^2k_\delta-\eta)-\tfrac12\sigma^2 h_1''(b)<0\) and \(E_b''\leq0\); it remains negative.  Thus \eqref{regI-level-equation} has exactly one root when \(h_1'(b)<\Delta_\theta\), and no root when \(h_1'(b)\geq\Delta_\theta\).  At the root the level is crossed from below to above.  Thus a unique positive solution exists precisely for \(0<b<b_{2,\alpha_{0}}\).  

If $0<\alpha<\alpha_0$, the strict increase of $\mathscr G_0$ up to $b_{2,\alpha_{0}}$ gives the unique root $b_{2,\alpha}$ on this branch. Thus \eqref{regI-ZQ} has exactly one solution, with $b=b_{2,\alpha}$ and critical rate given by \eqref{gamma0}.
For the boundary case \(b_1=0\), write $b(\gamma)=b_2^s(0;\gamma)$, 
where the second argument records the intensity for the matched upper threshold of Step~1. Combining \eqref{f4.2} at $b_1=0$ and $b_2=b(\gamma)$ with \eqref{regI-Z-factor} yields
{\begin{equation}\label{regI-Z-sign-reduction}
\operatorname{sgn}[1-\Delta_\theta c_{1,1}(b(\gamma),\gamma)]
=\operatorname{sgn}Z(b(\gamma),\gamma)
=\operatorname{sgn}[\alpha-\mathscr G_0(b(\gamma))].
\end{equation}}

\begingroup
At $\gamma=\gamma_\alpha$, the level equation \eqref{regI-level-equation} has a simple upward crossing, so $\partial_\gamma c_{1,1}(b_{2,\alpha},\gamma_\alpha)>0$. To differentiate $b(\gamma)$, use $\Phi_\gamma(0,b)=D_\gamma(b)[b-\alpha-c_{1,1}(b,\gamma)h_1(b)]$. At the root the bracket vanishes, so the positivity of $\partial_b\Phi_\gamma(0,b)$ at the matched root in Step~1 gives
\[
b'(\gamma_\alpha)=
\frac{D_{\gamma_\alpha}(b_{2,\alpha})h_1(b_{2,\alpha})
\,\partial_\gamma c_{1,1}(b_{2,\alpha},\gamma_\alpha)}
{\left.\partial_b\Phi_{\gamma_\alpha}(0,b)\right|_{b=b_{2,\alpha}}}
>0.
\]
The differentiation includes the dependence of $c_{1,1}$ on $b$ through $\partial_b\Phi_{\gamma_\alpha}$.
\par\endgroup

\begingroup
Since $\mathscr G_0'(b_{2,\alpha})>0$, the derivative of the sign-determining function at its zero is
\[
\frac{\der}{\der\gamma}[\alpha-\mathscr G_0(b(\gamma))]
\bigg|_{\gamma=\gamma_\alpha}=-\mathscr G_0'(b_{2,\alpha})b'(\gamma_\alpha)<0.
\]
\par\endgroup

The zero is unique by \eqref{regI-ZQ}, and the function $\alpha-\mathscr G_0(b(\gamma))$ is continuous for $\gamma>0$. Moreover $b(\gamma)\to\alpha$ as $\gamma\downarrow0$: at $\gamma=0$, $\Phi_0(0,b)=(b-\alpha)D_0(b)$ has a simple zero at $\alpha$, and the nearby root is the unique admissible root for positive $\gamma$. Thus $\alpha-\mathscr G_0(b(\gamma))\to h_1(\alpha)/\Delta_\theta>0$. Together with this limit, \eqref{regI-Z-sign-reduction} therefore shows that the sign is positive below $\gamma_\alpha$, zero at $\gamma_\alpha$, and negative above it.  If \(\alpha\geq\alpha_0\), \eqref{regI-ZQ} has no finite solution and the same map, positive near zero, remains positive for every \(\gamma>0\).  Applying the selection rule from Step~1 gives parts (i) and (ii) of Proposition~\ref{T1}, including the equality cases.

\medskip
{
\noindent\emph{Step 3: regularity and the periodic selector.}\par}
The matching in Proposition~\ref{pr1} and \eqref{f4.1} give $v''(b_2^\gamma)=\lambda_\gamma[v'(b_2^\gamma)-q_\gamma]$. Suppose $v'(b_2^\gamma)\geq1$. Since $\lambda_\gamma<0$ and $q_\gamma<1$, $v''(b_2^\gamma)<0$. On the lower branch $v=c_{1,1}h_1$ with $c_{1,1}>0$, and $h_1''$ is strictly increasing; thus $v'$ is strictly decreasing on $[0,b_2^\gamma]$. This contradicts $v'(b_1^\gamma)=1$ for $b_1^\gamma>0$, and $v'(0+)\leq1$ for $b_1^\gamma=0$. Hence $v'(b_2^\gamma)<1$.

For $b_1^\gamma>0$, Step~1 gives $h_1''(b_1^\gamma)<0$ and $v'(b_1^\gamma)=1$, so $v'>1$ on $(0,b_1^\gamma)$. The strict convexity of $v'$ on the lower branch, together with $v'(b_2^\gamma)<1$, gives $v'<1$ on $(b_1^\gamma,b_2^\gamma]$. When $b_1^\gamma=0$, the same convexity and $v'(0+)\leq1$ give $v'<1$ on $(0,b_2^\gamma]$, including the case of equality at zero. Apply \eqref{full-retention-tail-derivatives} with $\bar{x}_{0}=b_2^\gamma$ and $c=c_{1,2}$ on the final branch.
{
Thus the tail slope stays between $v'(b_2^\gamma)>0$ and $q_\gamma\in(0,1)$. The lower branch has positive slope by \eqref{regI-D-identities} and $h_1'>0$. It follows that $b_1^\gamma$ is the first crossing below one in \eqref{eq2.1}.  The function defined in \eqref{eq2} is strictly increasing for $x>b_1^\gamma$ and vanishes at $b_2^\gamma$ by \eqref{f4.2}. The periodic selector then follows from Lemma~\ref{lmax1} once its continuous-control hypotheses are checked below.

Since $h_1''(0)<0$ and $h_1'''>0$, the sign of $h_1''(b_2^\gamma)$ and second-derivative matching give the three curvature cases in Proposition~\ref{T1}. For $y=A\expo^{rx}+B\expo^{sx}$ with $r>0>s$ and $A>0>B$,
\begin{equation}\label{two-mode-ratio-identity}
y'y'''-(y'')^2=ABrs(r-s)^2\expo^{(r+s)x}>0.
\end{equation}
This gives $(v'/v'')'<0$ on the concave part of the lower branch. On a concave tail, \eqref{full-retention-tail-ratio} gives the same conclusion.  The quotient matches wherever $v''\ne0$, and \eqref{full-retention-tail-derivatives} gives the limits of $v'$ and $v''$ required in Lemma~\ref{lmax1}.
\par}

\medskip
{
\noindent\emph{Step 4: optimality of full retention.}
The quantity $H(x)=\mu v'(x)+\sigma^2v''(x)$ is the derivative of the retention Hamiltonian at $u=1$. On the no-intervention branch, \eqref{eq4.2} gives the identity below. Its right-hand side is nonnegative because $\mu\geq2\eta$, $v'>0$ and $v\geq0$
\begin{equation*}
H(x)=(\mu-2\eta)v'(x)+2\delta v(x)\geq0,\qquad 0<x\leq b_2^\gamma.
\end{equation*}
By the $C^2$ match, $H(b_2^\gamma)\geq0$; the common identity \eqref{regI-H-tail} then gives $H(x)\geq0$ on the final branch.
If $v''<0$, the Hamiltonian is concave in $u$, and its derivative at one is nonnegative. If $v''\geq0$, its derivative in $u$ is positive since $v'>0$. These two cases give $u^*\equiv1$ on the positive state space, including when $\mu=2\eta$. On the concave region the unconstrained maximizer is at least one, so \eqref{eq2.1} gives $x_{\br^\gamma}=0$.
\par}

\medskip
{
\noindent\emph{Step 5: joint verification.}
Proposition~\ref{pr1} gives the regional system, Step~3 and Step~4 verify Lemma~\ref{lmax1}, and $u^*\equiv1$ is globally Lipschitz. Theorem~\ref{ver0} now gives $v_{\gamma,\br^\gamma}=v_\alpha^{\pi^*}=v_\alpha$ over the joint admissible class.
\par}
\end{proof}

\subsection{Intermediate-regime technical proofs}\label{proof-intermediate-technical}

\begin{proof}[Proof of Lemma \ref{int-capacity-lemma}]
The normalized no-intervention profile $F$ is given by \eqref{int-F} and its full-retention continuation \eqref{int-F-saturated}. The point $x_d$ minimizes $F'$ by \eqref{int-xd}.

By the monotonicity of $F'$ on either side of $x_d$, there are two crossings of $sF'=1$ when $1<s<s_{\max}$, i.e., $sF'(b_1(s))=sF'(x_+(s))=1$. For $0<s\leq1$ we set $b_1=0$.  Differentiating \eqref{int-area}, the endpoint terms vanish because $1-sF'=0$ at every moving endpoint; for $s<1$ the lower endpoint is fixed.  Hence, with one-sided derivatives at $s=1$,
\begin{equation*}
\mathscr C'(s)=-[F(x_+(s))-F(b_1(s))]<0.
\end{equation*}
As $s\uparrow s_{\max}$ the two endpoints coalesce at $x_d$, so the integral tends to zero.  As $s\downarrow0$, the saturated expression \eqref{int-F-saturated} gives $x_+(s)=r_+^{-1}\ln(1/s)+O(1)$ and $sF(x_+(s))=r_+^{-1}+o(1)$; therefore \eqref{int-area} tends to infinity.  This proves the assertion about $s_\alpha$.

For fixed $s<s_\alpha$, the integral in \eqref{int-value-matching} is strictly increasing from zero to $\mathscr C(s)$ as its upper endpoint runs from $b_1(s)$ to $x_+(s)$.  This proves existence and uniqueness of the first root.  The implicit-function theorem, together with the same endpoint cancellation, gives \eqref{int-b2-derivative}; it also gives continuity across $s=1$ by taking one-sided limits.  The endpoint limits follow directly from \eqref{int-value-matching} and the strict monotonicity just proved.

For the lower limit, fix $\varepsilon>0$. At $\alpha+\varepsilon$ the matching integral tends to $\alpha+\varepsilon$, so eventually $\alpha<b_2(s)<\alpha+\varepsilon$. For the upper limit, $b_2(s)\leq x_+(s)$ implies its limit is finite. Continuity of the integral gives the capacity at $s_\alpha$, which is attained at the sole endpoint $x_+(s_\alpha)$ on its increasing segment.
\end{proof}

\begin{proof}[Proof of Lemma \ref{int-A-lemma}]
Here $b_2(s)$ solves \eqref{int-value-matching}, $x_{t_{*}}$ is the no-intervention saturation level in \eqref{int-xb0}, and the residual $R_A$ and its domain are given by \eqref{int-RA} and \eqref{int-DA}.

The description of $\mathcal D_A$ follows from the strict increase of $b_2$, its endpoint limits, and $x_+(s_\alpha)>x_d>x_{t_{*}}$. Continuity follows from Lemma \ref{int-capacity-lemma}.  At the upper endpoint, put $x_+=x_+(s_\alpha)$.  Then $s_\alpha F'(x_+)=1$ and $F''(x_+)>0$.  The saturated ODE gives
\[
\delta s_\alpha F(x_+)
=\frac{\sigma^2}{2}s_\alpha F''(x_+)+\eta>\eta.
\]
Substitution in \eqref{int-RA} yields
\[
\lim_{s\uparrow s_\alpha}R_A(s)
>\frac\delta{\beta_\gamma}-
\frac{\lambda_\gamma\eta\delta}{\beta_\gamma^2}>0.
\]
If the lower endpoint is zero, $b_2(s)\to\alpha$ and the terms $sF'(b_2)$ and $sF(b_2)$ vanish, proving \eqref{int-RA-zero-sign}.
\end{proof}

\begin{proof}[Proof of Lemma \ref{int-B-lemma}]
Recall the interior flow \eqref{int-QI}, its saturation level $Q^*$ in \eqref{int-constants}, and the admissible shooting domain $\mathcal E_B$ in \eqref{int-Phi}.

At $z_2$, $Q_I(z_2)=Q_N(z_2-z_0)<Q^*$, so $\Delta(z_2;s)<0$.  By \eqref{int-Delta-derivative}, a first point of full retention exists exactly when $\Delta$ increases from $z_2$ to a nonnegative maximum, i.e., $z_2<z_*$ and $\Phi_B(s)=\Delta(z_*;s)\geq0$.  If $\Phi_B>0$, the first zero lies strictly before $z_*$ and is simple; the implicit-function theorem gives continuous dependence.  If $\Phi_B(s)=0$, the first zero is at the maximum, i.e., $\Delta(z_*;s)=\Delta'(z_*;s)=0$. The first zeros converge to this unique maximizer.  A trajectory that reached zero before $z_b$ could not return to positive values, because $Q_I'=-Q_0<0$ at every zero.  This proves the asserted positivity.

At a lower endpoint $s_h$ of $\mathcal E_B$ in the interior of $\{s:b_2(s)<x_{t_*}\}$, with $s_h>0$, one must have $\Phi_B(s_h)=0$: the alternative $z_2=z_*$ would give $\Phi_B=Q_I(z_2)-Q^*<0$.  Finally set
\[
m=\frac\mu{\sigma^2},\qquad h=\eta-\frac\mu2>0,
\qquad y_*=\expo^{-z_*}=\frac\gamma{\beta_\gamma+mh}.
\]
Substituting the definition of $p_\gamma$ gives
\[
p_\gamma-y_*
=\frac{\gamma m(\beta_\gamma-\lambda_\gamma h)}
{\beta_\gamma(-\lambda_\gamma-m)(\beta_\gamma+mh)}>0.
\]
Thus the orientation forced by $R_B=\expo^{-z_b}-p_\gamma$ is $R_B(s_h)=y_*-p_\gamma<0$.
\end{proof}

\begin{proof}[Existence in Proposition \ref{int-A-optimal}]
The critical intensity $\gamma^\dagger$ and cost $\alpha_c(\gamma)$ are given by \eqref{int-gamma-dagger} and \eqref{int-alpha-c}. At the common threshold the sign of $R_A$ is determined by \eqref{int-residual-match}.

First suppose $\gamma\geq\gamma^\dagger$, so $p_\gamma\geq1$. If $\alpha\geq x_{t_{*}}$, $\mathcal D_A=(0,s_\alpha)$ and \eqref{int-RA-zero-sign} and \eqref{int-RA-upper-sign} give opposite endpoint signs for the continuous residual $R_A$.  If $0<\alpha<x_{t_{*}}$, then $\mathcal D_A=[s_c,s_\alpha)$.  Since $b_2(s_c)=x_{t_{*}}$ lies strictly between $b_1(s_c)$ and $x_+(s_c)$, $p_c=s_cF'(x_{t_{*}})<1\leq p_\gamma$.  Equations \eqref{int-residual-match} and \eqref{int-RA-upper-sign} again give opposite signs on this connected interval.  The intermediate value theorem therefore yields a root of $R_A$ in both cases.

Now suppose $\gamma<\gamma^\dagger$.  Since $J$ is strictly decreasing, if $\alpha>\alpha_c(\gamma)$ and $\alpha<x_{t_{*}}$, the boundary point defined by $J(s_c)=\alpha$ satisfies $s_c<s_0$.  Thus $p_c=s_cF'(x_{t_{*}})<p_\gamma$, and \eqref{int-residual-match} gives $R_A(s_c)<0$.  Together with \eqref{int-RA-upper-sign}, continuity of $R_A$ on the connected set $[s_c,s_\alpha)$ gives an A-root.  For $\alpha\geq x_{t_{*}}$ the same conclusion follows instead from \eqref{int-RA-zero-sign}.  If $\alpha=\alpha_c(\gamma)$, then $s_c=s_0$ and \eqref{int-residual-match} gives the common root $R_A(s_c)=0$, with $b_2=x_{\br}=x_{t_{*}}$.
\end{proof}

\begin{proof}[Existence in Proposition \ref{int-B-optimal}]
Use the boundary parameter $s_c$ from Lemma~\ref{int-A-lemma}, the comparison parameter $s_0$ from \eqref{int-s0}, and the slope difference at the first point of full retention, i.e., $R_B(s)=\expo^{-z_b(s)}-p_\gamma$ in \eqref{int-RB}.

Assume $0<\gamma<\gamma^\dagger$ and $0<\alpha<\alpha_c(\gamma)$. Then $0<\alpha<x_{t_{*}}$, and the unique boundary parameter satisfies $s_c>s_0$. Put $p_c=s_cF'(x_{t_{*}})$; then $p_c>p_\gamma>\expo^{-z_*}$ and $z_2(s_c)<z_*$.

Extend the expression for $\Delta(z;s)$ continuously to $s=s_c$, using $Q_I(z_2)=Q_N(z_2-z_0)=Q^*$ there, and write $\overline{\Phi}_B(s_c)=\Delta(z_*;s_c)$ for the extended value. Since $\Delta(z_2(s_c);s_c)=0$ and $\Delta'(z;s_c)>0$ for $z_2(s_c)<z<z_*$, one has $\overline{\Phi}_B(s_c)>0$. Continuity therefore gives an interval immediately to the left of $s_c$ contained in $\mathcal E_B$.

For each fixed $z\in(z_2(s_c),z_*)$, continuity gives $\Delta(z;s)>0$ for $s<s_c$ sufficiently close to $s_c$, while $\Delta(z_2(s);s)<0$. Thus the first zero satisfies $z_2(s)<z_b(s)<z$. Letting $z\downarrow z_2(s_c)$ gives $z_b(s)\to z_2(s_c)$ and hence
\begin{equation}\label{int-RB-boundary-sign}
\lim_{s\uparrow s_c}R_B(s)
=s_cF'(x_{t_{*}})-p_\gamma>0.
\end{equation}

Let $\mathcal D_B$ be the connected component of $\mathcal E_B$ containing the interval immediately to the left of $s_c$, and put $s_h=\inf\mathcal D_B$. Since $z_2(s)\to\infty$ as $s\downarrow0$, one has $s_h>0$; also $s_h<s_c$ and $b_2(s_h)<x_{t_{*}}$. Continuity from the component gives $z_2(s_h)\leq z_*$ and $\Phi_B(s_h)\geq0$. Equality $z_2(s_h)=z_*$ would imply $\Phi_B(s_h)=Q_I(z_2(s_h))-Q^*<0$, a contradiction. Hence $s_h\in\mathcal E_B$. If $\Phi_B(s_h)>0$, continuity would extend the component to the left, so $\Phi_B(s_h)=0$ and $\mathcal D_B=[s_h,s_c)$.

Lemma \ref{int-B-lemma} gives $R_B(s_h)<0$ and continuity of $R_B$ on this component. The positive limit in \eqref{int-RB-boundary-sign} and the intermediate value theorem give $s_B\in\mathcal D_B$ with $R_B(s_B)=0$. The first-contact construction gives $0<Q_I<Q^*$ before $z_b(s_B)$, so this root lies in the domain required to construct the candidate.
\end{proof}

\begin{lema}[Matching, feedback and global selectors in the intermediate
regime]\label{intermediate-matching-selectors} Assume $0<\eta<\mu<2\eta$ and fix a shooting solution of $R_A(s)=0$ in configuration A or $R_B(s)=0$ in configuration B, with residuals and domains given by \eqref{int-RA}--\eqref{int-DA} and \eqref{int-Phi}--\eqref{int-RB}, respectively, including the common boundary in configuration A.  Its associated candidate satisfies
\[
v\in \hol([0,\infty))\cap \hol^2((0,\infty)),\qquad
0\leq v(x)\leq C(1+x).
\]
It is strictly increasing and satisfies
\[
v'(x)>0\quad(x>0),\qquad
v'(0+)=s\in(0,\infty),\qquad
\lim_{x\to\infty}v'(x)=\frac{\gamma}{\delta+\gamma}.
\]
In configuration A, $v$ is strictly concave when $b_2<x_d$; strictly concave on $(0,b_2)$ and linear thereafter when $b_2=x_d$; and strictly concave on $(0,x_d)$ and strictly convex thereafter when $b_2>x_d$.  In configuration B and on the common boundary, $v$ is strictly concave on $(0,\infty)$.
The feedback
\begin{equation}\label{intermediate-feedback}
u^*(x)=
\begin{cases}
\mu Q(z(x))/\sigma^2,&0\leq x<x_{\br},\\
1,&x\geq x_{\br},
\end{cases}
\end{equation}
is $[0,1]$-valued and locally Lipschitz, and it is a global continuous selector in the HJB equation.  Moreover,
\begin{equation}\label{intermediate-derivative-pattern}
\begin{cases}
v'(x)\geq1,&0<x\leq b_1,\\
v'(x)<1,&x>b_1,
\end{cases}
\quad\text{if }b_1>0,
\qquad
v'(0+)=s\leq1,\quad v'(x)<1\ (x>0),
\quad\text{if }b_1=0.
\end{equation}
Consequently $b_1$ is a global maximizer of $v(x)-x$, and
\begin{equation}\label{intermediate-intervention-selector}
\xi^*(x)=(x-b_1)\uno_{\{x\geq b_2\}}
\end{equation}
is a global selector of $\mathcal Mv$.  The resulting strategy is admissible and satisfies the hypotheses of Theorem \ref{ver0}.
\end{lema}

In \eqref{intermediate-feedback}, $z(x)=-\ln v'(x)$ for $x>0$ in an interior region, with $z(0)=z_0=-\ln s$. The function $Q$ is $Q_N(z-z_0)$ before intervention and $Q_I(z)$ when intervention is active.

\begingroup
\begin{lema}[Sign after saturation]\label{saturated-no-intervention-sign}
In the existing intermediate and cheap regimes, $\eta\leq\mu<2\eta$. Let $a>0$, and let a full-retention no-intervention branch satisfy \eqref{full-retention-no-intervention} to the right of $a$, with finite right derivatives and $v'(a)>0$, $\mu v'(a)+\sigma^2v''(a+)=0$. Then $H=\mu v'+\sigma^2v''$ satisfies $H(a)=0$ and $H(x)>0$ for $x>a$ on that branch.
\end{lema}
\begin{proof}
The constant-coefficient equation makes the right branch smooth. Differentiating it on the right and using the saturation relation yields
\[
H'(a+)=v'(a)\left(2\delta+\frac{\mu(2\eta-\mu)}{\sigma^2}\right)>0.
\]
The operator in \eqref{full-retention-no-intervention} also annihilates $H$. Its characteristic roots satisfy $r_-<0<r_+$; the right initial values therefore give $H(a+h)=H'(a+)(\expo^{r_+h}-\expo^{r_-h})/(r_+-r_-)>0$ for $h>0$.
\end{proof}
\par\endgroup

\begingroup
\begin{lema}[Matching at saturation]\label{common-saturation-matching}
Let $m=\mu/\sigma^2$, $\beta_\gamma=\delta+\gamma$, $q_\gamma=\gamma/\beta_\gamma$, and let $\lambda_\gamma<0$ satisfy the second characteristic equation in \eqref{f1}. Suppose $\lambda_\gamma+m\ne0$, and let $g(x)=x-b_1-\alpha+v(b_1)$. At $a>0$ suppose the left branch has finite one-sided value and derivatives, with $v'(a-)=p_\gamma>0$, $v''(a-)=-mp_\gamma$, and satisfies the undifferentiated active-intervention equation at $a$ in the limiting sense:
\[
\beta_\gamma v(a-)=(\eta-\mu/2)p_\gamma+\gamma g(a).
\]
Then the branch \eqref{max1} starting at $a$ with $c=-mp_\gamma/\lambda_\gamma^2$ matches its value and first two derivatives. This also applies when $a=b_2$ and the left branch instead satisfies the no-intervention equation at $a$, provided $v(a-)=g(a)$ and its limiting retention is one.
\end{lema}
\begin{proof}
Equation \eqref{matched-saturation-slope} gives $p_\gamma=q_\gamma-mp_\gamma/\lambda_\gamma$. Hence the first two derivatives of \eqref{max1} at $a$ are $p_\gamma$ and $-mp_\gamma$. The characteristic equation and \eqref{matched-saturation-slope} also give
\begin{equation}\label{intermediate-tail-value-identity}
-\frac{mp_\gamma}{\lambda_\gamma^2}+\frac{\gamma\eta}{\beta_\gamma^2}=\frac{(\eta-\mu/2)p_\gamma}{\beta_\gamma}.
\end{equation}
Indeed, multiplying the left-hand side minus the right-hand side by $\beta_\gamma$ and using $q_\gamma=p_\gamma(1+m/\lambda_\gamma)$ gives $mp_\gamma[-\beta_\gamma/\lambda_\gamma^2+\eta/\lambda_\gamma+\sigma^2/2]=0$ by the second characteristic equation in \eqref{f1}. Therefore the right-hand value equals the stated left-hand value. This calculation does not divide by $\eta-\mu$ and remains valid for $\eta=\mu$. At a coincident threshold, the no-intervention equation at the limiting full-retention control is $\delta v(a-)=(\eta-\mu/2)p_\gamma$; adding $\gamma v(a-)=\gamma g(a)$ gives the required active equation.
\end{proof}
\par\endgroup

\begin{proof}[Proof of Lemma \ref{intermediate-matching-selectors}]

Write $m=\mu/\sigma^2$ and use the intervention payoff $g$ in \eqref{saturated-intervention-ode}.  Since $Q=\chi'$ and $v'=\expo^{-z}$,
\begin{equation}\label{intermediate-vpp-correct}
v''(x)=-\frac{\expo^{-z}}{Q(z)},\qquad
-\frac{\mu v'(x)}{\sigma^2v''(x)}=mQ(z).
\end{equation}
The admissibility conditions in the shooting proposition give $Q>0$ and $Q<Q^*=1/m$ before saturation is first reached.  By \eqref{int-value-matching}, the candidate satisfies dividend indifference \eqref{cond1}, i.e., $v(b_2)=g(b_2)$.

\medskip
\noindent\emph{Matching at $b_2$.}
In configuration B, the construction preceding Proposition \ref{int-B-candidate} matches $v$, $v'$ and $v''$ at $b_2$. Both one-sided derivatives of $Q$ are finite there: $Q_N'$ is explicit in \eqref{int-QN}, while $Q_I'(z_2)$ is obtained by evaluating \eqref{int-QI} at $z_2$.

In configuration A, $x_{\br}=x_{t_{*}}\leq b_2$.  When $x_{\br}<b_2$, the two branches adjacent to $b_2$ use $u=1$.  The left branch satisfies \eqref{full-retention-no-intervention}, while the source $\gamma[g(b_2)-v(b_2)]$ in the right-hand equation \eqref{saturated-intervention-ode} vanishes by \eqref{cond1}.  The coefficient $c_A(s)$ in \eqref{int-A-candidate-value} matches the value at $b_2$, and $R_A(s)=0$ in \eqref{int-RA} matches the first derivative.  Evaluating the two saturated equations at $b_2$ therefore gives
\[
\frac{\sigma^2}{2}v''(b_2\pm)+\eta v'(b_2)-\delta v(b_2)=0,
\]
so $v''(b_2-)=v''(b_2+)$.  If $b_2=x_{\br}$, the interior selector reaches one at the interface. The left-hand equation \eqref{int-hjb-N} therefore has the limiting form \eqref{full-retention-no-intervention} there. The right-hand intervention gain is zero and $R_A(s)=0$ still matches first derivatives, so the same identity gives second-derivative matching at the common threshold.

\medskip
\noindent\emph{Matching at $x_{\br}$.}
In configuration A the interior branch reaches $Q^*$ at $x_{t_{*}}$. The saturated continuation \eqref{int-F-saturated} is initialized with the same value and first derivative.  At $h=0$, its coefficients satisfy
\[
C_++C_-=w_b,
\qquad r_+C_++r_-C_-=-\frac{\mu}{\sigma^2}w_b.
\]
Thus its second derivative agrees with the interior value $-w_b/Q^*=-mw_b$.  Multiplication by $s$ proves equality of $v$, $v'$, and $v''$ at $x_{\br}=x_{t_{*}}$.

In configuration B put $y_b=\expo^{-z_b}$.  The first-hitting construction gives $Q_I(z_b)=Q^*$, so the left derivatives are
\[
v'(x_{\br}-)=y_b,\qquad v''(x_{\br}-)=-my_b.
\]
The final branch is \eqref{max1} with $\bar{x}_{0}=\max\{b_2,x_{\br}\}$.
For configuration B, $\bar{x}_{0}=x_{\br}$ and $c=c_B(s)=-my_b/\lambda_\gamma^2$. The root condition $R_B(s)=0$ gives $y_b=p_\gamma$. The undifferentiated active equation \eqref{eq4.1} holds up to the contact, so Lemma \ref{common-saturation-matching} gives all three matches. At $b_2=x_{\br}$, the no-intervention equation and indifference \eqref{cond1} verify its boundary hypotheses, and \eqref{int-residual-match} gives $y_b=p_\gamma$; configuration A also supplies the direct match above. Since $v(0)=0$ and $v'(0+)=s<\infty$, all these matching identities prove $v\in \hol([0,\infty))\cap \hol^2((0,\infty))$.

\medskip
\noindent\emph{Feedback and the continuous selector.}
On every interior branch, \eqref{intermediate-vpp-correct} and $0<Q<Q^*$ give $v''<0$ and
\[
0<u^*(x)=mQ(z(x))<1.
\]
The quadratic part of the Hamiltonian,
\[
h_x(u)=\mu v'(x)u+\frac{\sigma^2}{2}v''(x)u^2,
\]
is then strictly concave, and its unconstrained maximizer is exactly $u^*(x)=mQ(z(x))$.  At saturation $Q=Q^*$, so $u^*(x_{\br}-)=1=u^*(x_{\br}+)$.

We also record the monotonicity needed in Lemma \ref{lmax1}.  On the no-intervention interior branch, \eqref{int-QN} gives $Q_N'>0$.  In configuration B, the first contact satisfies $Q_I(z_b)=Q^*$ and $z_b\leq z_*$.  Hence \eqref{int-QI} and the definition of $z_*$ give
\begin{equation*}
Q_I'(z_b)=[(\kappa_\gamma-\rho\expo^{z_b})Q^*-Q_0]\geq0,
\end{equation*}
with equality only in the tangential case $z_b=z_*$.  Write $P_I=Q_I'$.  Differentiating \eqref{int-QI} yields
\begin{equation}\label{int-QI-second-derivative}
P_I'(z)=-\rho\expo^zQ_I(z)+(\kappa_\gamma-\rho\expo^z)P_I(z).
\end{equation}
At every zero $z_c$ of $P_I$ before contact, $Q_I(z_c)>0$ and therefore $P_I'(z_c)=-\rho\expo^{z_c}Q_I(z_c)<0$.  Every zero of $P_I$ is thus a strict crossing from positive to negative, so two such zeros are impossible.  If $P_I(z_b)>0$, there is no earlier zero.  If $P_I(z_b)=0$, \eqref{int-QI-second-derivative} gives $P_I>0$ immediately to its left, and an earlier zero is again impossible.  Consequently
\begin{equation*}
Q_I'(z)>0\quad(z_2\leq z<z_b),\qquad Q_I'(z_b)\geq0.
\end{equation*}
Since $dx/dz=Q_I>0$ and $v'/v''=-Q_I$, $\frac{\der}{\der x}\left(\frac{v'}{v''}\right)
=-\frac{Q_I'}{Q_I}<0$ on the interior-intervention region.  At $b_2$, $Q_N(z_2-z_0)=Q_I(z_2)$, so this quotient is continuous and its strict decrease is compatible with the preceding branch.  At $x_{\br}$, $Q_I(z_b)=Q^*$; the tail coefficient $c=-my_b/\lambda_\gamma^2<0$ gives the same quotient at the interface, and \eqref{full-retention-tail-ratio} gives its strict decrease on the tail.  Thus configuration B is strictly concave and satisfies the quotient hypothesis on its whole positive domain.  When $b_2=x_{\br}$, the $Q_I$ interval has zero length and the same conclusion follows from $Q_N'>0$ and the concave final tail.

In configuration A, \eqref{int-F-saturated} solves \eqref{full-retention-no-intervention}, and the $C^2$ match at $a=x_{t_*}$ gives $v'(a)=sw_b>0$ and $v''(a+)=-mw_b s$. Lemma \ref{saturated-no-intervention-sign} therefore gives $H(x)>0$ on the nonempty saturated no-intervention branch; if $b_2=a$ that branch is empty and $H(a)=0$. If $v''<0$, this says that the vertex of $h_x$ lies at or to the right of $1$; if $v''\geq0$, then $h_x$ is convex and $h_x(1)>h_x(0)=0$ because $v'>0$. Thus $u=1$ maximizes throughout this branch.

On the final branch, apply \eqref{full-retention-tail-derivatives} with $\bar{x}_{0}=\max\{b_2,x_{\br}\}$ and $d_0=q_\gamma+\lambda_\gamma c$.
In configuration A, the interior branch is strictly concave up to $x_{t_{*}}$.  On the saturated no-intervention branch, $F''$ is strictly increasing through its unique zero $x_d$.  The $C^2$ matching at $b_2$ identifies the sign of the tail coefficient $c$ with that of $F''(b_2)$.  Hence $b_2<x_d$, $b_2=x_d$, and $b_2>x_d$ yield, respectively, a globally strictly concave candidate, a strictly concave candidate followed by a linear tail, and a candidate that is strictly concave up to $x_d$ and strictly convex afterward.  On every concave saturated part, identity \eqref{two-mode-ratio-identity}, applied to the two exponential modes in \eqref{int-F-saturated}, gives $(v'/v'')'<0$; the corresponding conclusion on a concave tail follows from \eqref{full-retention-tail-ratio}.  Together with $Q_N'>0$ and $v'/v''=-Q_N$ on the interior branch, this proves the quotient condition across the $C^2$ interfaces.
In configuration A, continuity gives $v'(b_2)>0$.  If $c\geq0$, then $v''\geq0$, $v'>0$, and the convex endpoint argument again selects $u=1$.  If $c<0$, the $C^2$ match with the preceding saturated branch gives $H(b_2)\geq0$. By \eqref{regI-H-tail}, $H\geq0$ on the final branch, so $u=1$ also maximizes in this case. In B, the tail is strictly concave and the match gives $H(x_{\br})=0$; \eqref{regI-H-tail} gives $H>0$ thereafter, so $u=1$ maximizes on the tail. At $x_{\br}$ both retention rules coincide.

For local Lipschitz regularity, on an interior branch $\frac{\der u^*}{\der x}
=m\frac{Q'(z)}{Q(z)}$.  The ODE right-hand sides for $Q_N$ and $Q_I$ are continuously differentiable and $Q$ is positive on every compact subinterval.  Thus this derivative is locally bounded.  At $b_2$ in configuration B the values of $Q_N$ and $Q_I$ agree and their one-sided derivatives are finite; at $x_{\br}$ the left derivative is finite and the right derivative is zero.  The same argument applies when $b_2=x_{\br}$.  At zero, \eqref{int-QN} and \eqref{int-zero} give the right limit of the feedback, and the same derivative formula yields a finite right derivative.  This proves $u^*\in\operatorname{Lip}_{\mathrm{loc}}([0,\infty))$.

\medskip
\noindent\emph{The periodic selector.}
Before $b_2$ one has $v=sF$.  If $b_1>0$, it is the first crossing of $sF'=1$ on the decreasing side, and hence $v'\geq1$ on $(0,b_1]$. If $b_1=0$, then $s\leq1$; no equality $s=1$ is imposed.  In both cases, Lemma \ref{int-capacity-lemma} gives
\[
v'(x)=sF'(x)<1,\qquad b_1<x\leq b_2.
\]
In configuration B, $Q_I>0$ implies that $x=\chi_I(z)$ is increasing and $v'=\expo^{-z}$ is strictly decreasing on $(b_2,x_{\br})$; after saturation, \eqref{full-retention-tail-derivatives} with $c<0$ decreases from $y_b=p_\gamma<1$ to $q_\gamma<1$.  In configuration A, the derivative on the final tail is monotone between its matched value $v'(b_2)<1$ and $q_\gamma<1$, irrespective of the sign of $c$. These observations prove \eqref{intermediate-derivative-pattern} in both configurations and on their common boundary.

Together with the dividend indifference condition \eqref{cond1}, this pattern gives the periodic selector \eqref{intermediate-intervention-selector} by Lemma \ref{lmax1}; both waiting and paying down to $b_1$ are optimal at $b_2$.

\medskip
\noindent\emph{Global HJB, growth, and admissibility.}
The preceding two selector arguments identify the regional equations as the full HJB: in configuration A the successive regions are interior/no intervention on $(0,x_{\br})$, saturated/no intervention on $(x_{\br},b_2)$, and saturated/intervention on $(b_2,\infty)$; in configuration B they are interior/no intervention on $(0,b_2)$, interior/intervention on $(b_2,x_{\br})$, and saturated/intervention on $(x_{\br},\infty)$.  When $b_2=x_{\br}$, both switches occur at the same point.  At either switch the matched second derivatives and the coincidence of the interior feedback with full retention at saturation, and the zero intervention gain at $b_2$ extend the HJB across the point.

All pre-tail derivatives are positive.  Formula \eqref{full-retention-tail-derivatives} shows that the final derivative is positive and
\[
\lim_{x\to\infty}v'(x)=q_\gamma.
\]
The verified hypotheses of Lemma \ref{lmax1} and $v(0)=0$ give non-negativity and at-most-linear growth by Remark \ref{candidate-linear-growth}. Finally, $\xi_i^*=\xi^*(X_{T_i-}^*)$ is $\mathcal H_{T_i-}$-measurable and, because $0\leq b_1<b_2$,
\[
0\leq\xi_i^*\leq X_{T_i-}^*\qquad\text{on }\{T_i\leq\tau^{\pi^*}\}.
\]
The locally Lipschitz feedback, together with its technical extension \eqref{feedback-extension}, gives a unique strong solution recursively between intervention times.  Thus the strategy is admissible. The bounded feedback and linear growth give the terminal estimate proved in Theorem \ref{ver0}.  All hypotheses of its verification part are therefore satisfied.
\end{proof}

\begin{proof}[Optimality in Propositions \ref{int-A-optimal} and \ref{int-B-optimal}]
The existence arguments above supply a root in the stated regime. Proposition \ref{int-A-candidate} or \ref{int-B-candidate} gives the corresponding regional solution. Lemma \ref{intermediate-matching-selectors}, whose proof checks each configuration separately, establishes the global selectors, regularity, growth, the hypotheses of Lemma \ref{lmax1}, locally Lipschitz feedback and admissibility. Theorem \ref{ver0} therefore identifies the candidate with the value function and proves optimality. The curvature and derivative assertions are those established in the same lemma.
\end{proof}

\subsection{Cheap-regime technical proofs}\label{proof-cheap-technical}

\begin{proof}[Proof of Lemma \ref{cheap-S-existence}]
The trial function $CH_0$ uses the profile \eqref{cheap-H0}, with exponent $p$ and saturation point $x^\star$ from \eqref{cheap-constants}. We maximize the coefficient \eqref{cheap-C-S} over the domain \eqref{cheap-s-domain}.

Put $L=-\lambda_\gamma>0$ and
\begin{equation*}
\Psi(b_1,b_2)=H_0'(b_2)+L H_0(b_2)-q_\gamma{}L H_0(b_1),
\qquad
\zeta(b_2)=H_0''(b_2)+L H_0'(b_2).
\end{equation*}
We first record the sign and asymptotic properties needed on the non-compact domain $\mathcal C_\alpha$.  On $(0,x^\star]$, $H_0'(x)=px^{p-1}>0$.  For $x\geq x^\star$,
\[
H_0'(x)=\theta_+a_+\expo^{\theta_+(x-x^\star)}
+\theta_-a_-\expo^{\theta_-(x-x^\star)}.
\]
Both summands are positive.  Indeed, writing $r_0=1-p\in(0,1)$ and using $\delta=\mu^2p/[2\sigma^2(1-p)]$ gives
\[
\theta_+x^\star=\sqrt{r_0}-r_0<p,
\]
so $a_-<0$, while $a_+>0$ directly from \eqref{cheap-H0}; hence $\theta_-a_->0$.  Thus $H_0$ is positive and strictly increasing on $(0,\infty)$.

For $(b_1,b_2)\in\mathcal C_\alpha$ one has $b_2>b_1$ and therefore
\begin{equation}\label{cheap-S-denominator-bound}
\Psi=H_0'(b_2)+L[H_0(b_2)-q_\gamma{}H_0(b_1)]
\geq H_0'(b_2)+L(1-q_\gamma)H_0(b_2)>0.
\end{equation}
The numerator in \eqref{cheap-C-S} is positive on \eqref{cheap-s-domain}. Consequently $C$ is positive and continuous on the whole closed domain $\mathcal C_\alpha$.

The coefficient \eqref{cheap-C-S} imposes continuity of the branches and their first derivatives at $b_2$. The third equation of \eqref{cheap-S-barrier-system} is the additional periodic value-matching condition. We recover it below from stationarity.

We next exclude escape to infinity.  Since $0\leq b_1\leq b_2-\alpha$, the numerator satisfies
\[
q_\gamma[1+L(b_2-b_1-\alpha+\mu/\beta_\gamma)]
\leq q_\gamma[1+L(b_2+\mu/\beta_\gamma)].
\]
Moreover, $a_+>0$ and $\theta_+>0$ imply $H_0(b_2)\sim a_+\expo^{\theta_+(b_2-x^\star)}$.  The lower bound \eqref{cheap-S-denominator-bound} therefore yields
\begin{equation}\label{cheap-S-coercivity}
\sup_{0\leq b_1\leq b_2-\alpha}C(b_1,b_2)
\longrightarrow0\qquad(b_2\to\infty).
\end{equation}
In particular, an escape $b_1\to\infty$ is also impossible because the domain constraint forces $b_2\geq b_1+\alpha\to\infty$.

Choose one point in the strict interior of $\mathcal C_\alpha$ and call its positive value $c_0$.  By \eqref{cheap-S-coercivity}, there is $R<\infty$ such that $C<c_0/2$ whenever $b_2\geq R$.  Hence every global maximizer lies in the non-empty compact set
\[
K_R=\mathcal C_\alpha\cap\{0\leq b_1\leq b_2\leq R\}.
\]
The Weierstrass theorem gives a maximizer of $C$ on $K_R$, and its value is at least $c_0$; it is therefore also a global maximizer on $\mathcal C_\alpha$.  It remains to exclude all finite boundary faces.

Direct differentiation of \eqref{cheap-C-S} gives
\begin{equation}\label{cheap-C-derivatives}
C_{b_1}=\frac{q_\gamma\lambda_\gamma}{\Psi}
[1-CH_0'(b_1)],\qquad
C_{b_2}=\frac{-q_\gamma\lambda_\gamma-C\zeta}{\Psi}.
\end{equation}
On the face $b_1=0$, $C(b_1,b_2)$ tends to a positive finite limit while $H_0'(b_1)=pb_1^{p-1}\to\infty$.  Since $q_\gamma\lambda_\gamma/\Psi<0$, one has $C_{b_1}>0$ for all sufficiently small $b_1>0$.  Thus this face cannot contain a maximizer whenever increasing $b_1$ with $b_2$ fixed is feasible.

On the face $b_2=b_1+\alpha$, increasing $b_2$ enters the domain.  Put $k=1+L\mu/\beta_\gamma$.  The second characteristic equation in \eqref{f1}, with $\eta=\mu$, gives $k=\sigma^2L^2/(2\beta_\gamma)$.  Using the no-intervention equation \eqref{full-retention-no-intervention} for $H_0$ with $\eta=\mu$ at $b_2\geq x^\star$ gives
\begin{align}
L\Psi-k\zeta
&=q_\gamma L^2[H_0(b_2)-H_0(b_1)]>0,\label{cheap-saturated-face-identity}\\
q_\gamma L\Psi-q_\gamma k\zeta
&=q_\gamma^2L^2[H_0(b_2)-H_0(b_1)]>0.\notag
\end{align}
Since $C=q_\gamma{}k/\Psi$ on this face, the second line, obtained by multiplying \eqref{cheap-saturated-face-identity} by $q_\gamma$, is equivalent to $-q_\gamma\lambda_\gamma-C\zeta>0$, and hence $C_{b_2}>0$.  This excludes the entire face, including its intersections with other faces.  It also shows that the net shareholder payment $b_2-b_1-\alpha=0$ is admissible as a boundary value but cannot occur at the maximizing pair.

If $\alpha>x^\star$, the preceding are the only finite boundary faces. If $\alpha=x^\star$, the additional equality $b_2=x^\star$ occurs only at the already excluded corner $(b_1,b_2)=(0,x^\star)$.  This proves interiority for every $\gamma>0$ when $\alpha\geq x^\star$.

Suppose now that $0<\alpha<x^\star$.  The remaining face is $F_\star=\{(b_1,x^\star):0\leq b_1\leq x^\star-\alpha\}$.

\begingroup
The endpoints are excluded by the preceding inward-direction arguments. Suppose a maximizer on $\mathcal C_\alpha$ lies in the relative interior of $F_\star$, with lower threshold $t=b_1$. Stationarity along $F_\star$ gives $C(t,x^\star)H_0'(t)=1$. Write $\widehat C(t)=t^{1-p}/p$, so $\widehat C(t)H_0'(t)=1$ for $0<t<x^\star-\alpha$. Define, with $k=1+L\mu/\beta_\gamma$,
\[
\begin{aligned}
P(t)&=x^\star-t-\alpha-\widehat C(t)[H_0(x^\star)-H_0(t)],\\
E(t)&=q_\gamma[k+L(x^\star-t-\alpha)]-\widehat C(t)\Psi(t,x^\star).
\end{aligned}
\]
The constrained first-order condition is $E(t)=0$. Periodic value matching for the power branch is the separate condition $P(t)=0$. Both functions are strictly decreasing on $(0,x^\star-\alpha)$, since $\widehat C H_0'=1$ gives
\[
P'(t)=-\widehat C'(t)[H_0(x^\star)-H_0(t)]<0,
\qquad E'(t)=-\widehat C'(t)\Psi(t,x^\star)<0.
\]
Let $t_*=x^\star/\omega_*$. Equations \eqref{cheap-D-B} and \eqref{ch2: gamma_cond_1} give $P(t_*)=0$ and $x^\star-t_*-\alpha=(t_*/p)(\omega_*^p-1)>0$. The identity \eqref{cheap-saturated-face-identity} holds at $(t,x^\star)$ and yields
\begin{equation}\label{cheap-face-first-order-identity}
LE(t)=k[q_\gamma L-\widehat C(t)\zeta(x^\star)]+q_\gamma L^2P(t).
\end{equation}
Put $r=\omega_*^{1-p}$. At $t_*$ the curvature and slope of the power branch at $x^\star$ give
\begin{align*}
q_\gamma{}L-\widehat C(t_*)\zeta(x^\star)
&=q_\gamma{}L-\frac{L-\mu/\sigma^2}{r}\notag\\
&=(L-\mu/\sigma^2)\frac{r-a_\gamma}{ra_\gamma}.
\end{align*}
For $\gamma>\bar\gamma_1$ this is positive. Thus $E(t_*)>0$, and any stationary point $t$ on the face lies to the right of $t_*$. At such a point $P(t)<0$ and $E(t)=0$. Identity \eqref{cheap-face-first-order-identity} now gives $q_\gamma{}L-C(t,x^\star)\zeta(x^\star)>0$, so the inward derivative $C_{b_2}$ in \eqref{cheap-C-derivatives} is positive. This excludes the face in the stated C-regime. At $\gamma=\bar\gamma_1$, $t_*$ satisfies both $E(t_*)=0$ and $P(t_*)=0$, with zero normal derivative, consistently with Proposition \ref{cheap-boundary}.
\par\endgroup

At the interior maximizer both derivatives in \eqref{cheap-C-derivatives} vanish. Since $q_\gamma\lambda_\gamma/\Psi\ne0$, this gives the first two equations in \eqref{cheap-S-barrier-system}. To recover the third, use \eqref{full-retention-no-intervention} for $H_0$, the second characteristic equation in \eqref{f1} with $\eta=\mu$, and the second equation in \eqref{cheap-S-barrier-system} to obtain
\[
C[H_0'(b_2)-\lambda_\gamma H_0(b_2)]
=q_\gamma\left(1-\frac{\mu\lambda_\gamma}{\beta_\gamma}\right)
-q_\gamma\lambda_\gamma C H_0(b_2).
\]
Substitution in the defining identity \eqref{cheap-C-S} gives the third equation of \eqref{cheap-S-barrier-system}.  Because $H_0$ is strictly increasing, its left-hand side is positive, so $b_2>b_1+\alpha$.  The maximizer therefore supplies an admissible pair with $b_1>0$ and $b_2>\max\{b_1+\alpha,x^\star\}$ in each of the two parameter regions.
\end{proof}

\begin{proof}[Proof of Lemma \ref{cheap-matching-selectors}]
The candidates are \eqref{cheap-S-value} in configuration C and the power, interior-intervention and final branches in \eqref{cheap-I-barriers}, \eqref{cheap-QI} and \eqref{cheap-I-tail} in configuration D. The common final-branch derivatives are in \eqref{full-retention-tail-derivatives}.

In configuration D, the construction leading to \eqref{cheap-QI} matches $v$, $v'$ and $v''$ at $b_2$ and verifies \eqref{eq4.1} on the interior-intervention branch. At $x_{\br}$, \eqref{cheap-I-residual} gives $Q_I=Q^*$, while \eqref{cheap-a-gamma} gives
\begin{equation}\label{cheap-tail-slope-matching}
\lambda_\gamma(y_b-q_\gamma)=-\frac\mu{\sigma^2}y_b.
\end{equation}
Here $y_b=p_\gamma$ and $c_3=-(\mu/\sigma^2)p_\gamma/\lambda_\gamma^2$ by \eqref{cheap-tail-slope-matching}. The undifferentiated equation was verified after \eqref{cheap-QI}; at $Q_I=Q^*$ it has the limiting form required by Lemma \ref{common-saturation-matching}. That lemma gives equality of value and first two derivatives, including at $\eta=\mu$. The same three matching statements for $v_C$ follow from \eqref{cheap-S-barrier-system}.

On the power branch the feedback is $x/x^\star$.  In configuration D,
\[
u^*(x)=\begin{cases}
x/x^\star,&0\leq x\leq b_2,\\
\mu Q_I(\chi_I^{-1}(x))/\sigma^2,&b_2<x<x_{\br},\\
1,&x\geq x_{\br}.
\end{cases}
\]
At $b_2$ its two values agree because $\mu Q_2/\sigma^2=b_2/x^\star$; at $x_{\br}$ they equal one.  Moreover $\der Q_I/\der x=\kappa_\gamma-\rho \expo^z$ on the finite middle interval, so both one-sided slopes are finite.  In configuration C the feedback is $\min\{1,x/x^\star\}$, which is also locally Lipschitz.

The same derivative formula establishes the strict ordering in configuration D.  Since
\[
\frac1{1-p}=1+\delta/A,\qquad
\kappa_\gamma-\rho\expo^z
=\frac1{1-p}+\rho(1-\expo^z),
\]
and $z\geq z_2=(1-p)\ln\omega>0$ on the interior-intervention branch, we have
\[
\frac{\der u^*}{\der x}
=\frac{\mu}{\sigma^2}
\frac{Q_I'(z)}{Q_I(z)}
=\frac{\mu}{\sigma^2}
(\kappa_\gamma-\rho\expo^z)
<\frac{\mu}{\sigma^2(1-p)}
=\frac1{x^\star}.
\]
Together with $u^*(b_2)=\mu Q_2/\sigma^2=b_2/x^\star$, integration on $(b_2,x]$ yields
\[
u^*(x)<\frac{x}{x^\star},\qquad b_2<x\leq x_{\br}.
\]
At the first saturation point $u^*(x_{\br})=1$, and hence $1<x_{\br}/x^\star$, proving $x_{\br}>x^\star$.

\noindent\emph{Configuration C: derivative geometry and selectors.}
Use $x_m$ for the curvature zero defined in Lemma \ref{cheap-matching-selectors}. The coefficients in \eqref{cheap-H0} satisfy $a_+>0$ and $a_-<0$, as proved in Lemma \ref{cheap-S-existence}.  For $t=x-x^\star\geq0$,
\begin{align*}
H_0''(x)&=\theta_+^2a_+\expo^{\theta_+t}
 +\theta_-^2a_-\expo^{\theta_-t},\\
H_0'''(x)&=\theta_+^3a_+\expo^{\theta_+t}
 +\theta_-^3a_-\expo^{\theta_-t}>0.
\end{align*}
Indeed, both summands in the last line are positive.  Moreover, $H_0''(x^\star)=p(p-1)(x^\star)^{p-2}<0$, whereas the positive $\theta_+$-mode implies $H_0''(x)\to\infty$.  Hence $H_0''$ has exactly one zero $x_m>x^\star$.  Together with $H_0''(x)=p(p-1)x^{p-2}<0$ on $(0,x^\star)$ and the $C^2$ match at $x^\star$, this proves that $H_0'$ is strictly decreasing on $(0,x_m)$ and strictly increasing on $(x_m,\infty)$.

Put $d_2=CH_0'(b_2)$.  We first prove $d_2<1$.  Otherwise the second stationary equation in \eqref{cheap-S-barrier-system} would give $CH_0''(b_2)=\lambda_\gamma(d_2-q_\gamma)<0$, 
because $q_\gamma<1\leq d_2$ and $\lambda_\gamma<0$.  Thus $b_2<x_m$.  Since $b_1<b_2$ and $H_0'$ is strictly decreasing up to $x_m$, this would imply $d_2<CH_0'(b_1)=1$, a contradiction.  If $b_1\geq x_m$, the increasing part of $H_0'$ would similarly give $d_2>CH_0'(b_1)=1$.  Consequently $b_1<x_m$.  It now follows from the decrease of $H_0'$ up to $x_m$, followed, when $b_2>x_m$, by its increase to the endpoint value $d_2<1$, that
\[
CH_0'(x)\geq1\quad(0<x\leq b_1),\qquad
CH_0'(x)<1\quad(b_1<x\leq b_2).
\]
This argument covers both $b_1\leq x^\star$ and $x^\star<b_1<x_m$.  On the final branch use \eqref{full-retention-tail-derivatives} with $\bar{x}_{0}=b_2$ and $d_0=d_2$.
The $C^2$ match gives $v_C''(b_2)=CH_0''(b_2)$, while $H_0''$ is negative before $x_m$, zero at $x_m$, and positive afterward.  The tail has the constant curvature sign of its value at $b_2$.  This proves the three curvature alternatives for configuration C.  On the power branch, $\frac{v_C'}{v_C''}=\frac{x}{p-1}$, 
which is strictly decreasing.  On a concave part of the $H_0$ branch, \eqref{two-mode-ratio-identity} gives the same conclusion, and it follows on a concave exponential tail from \eqref{full-retention-tail-ratio}.  The $C^2$ matching makes the quotient continuous at every interface where the denominator is nonzero; at the first zero of $v_C''$ the quotient tends to $-\infty$.
The tail derivative in \eqref{full-retention-tail-derivatives} lies between the two positive numbers $d_2$ and $q_\gamma$, both smaller than one.  This completes the asserted global pattern of $v_C'$.

It remains to verify the continuous selector rather than infer it from the regional equations.  On $0<x<x^\star$, the Hamiltonian $h_x(u)=\mu v_C'(x)u+\frac{\sigma^2}{2}v_C''(x)u^2$ 
is strictly concave, and \eqref{cheap-power-control} gives its unique unconstrained maximizer as $u=x/x^\star\in(0,1)$.  Thus this is its global maximizer on $[0,1]$.

For the no-intervention continuation $v=CH_0$, \eqref{cheap-H0} solves \eqref{full-retention-no-intervention} with $\eta=\mu$, and the $C^2$ power-branch match and \eqref{cheap-power-control} give $v'(x^\star)>0$ and $H(x^\star)=0$. Lemma \ref{saturated-no-intervention-sign} gives $H(x)>0$ for $x^\star<x<b_2$. If $v_C''<0$, $h_x'(1)=H>0$; if $v_C''\geq0$, $v_C'>0$ makes $h_x$ strictly increasing. Thus $u=1$ maximizes in both cases. At $x^\star$ the power formula gives the vertex $u=1$.

On the tail put $d=d_2-q_\gamma$.  If $d\leq0$, then \eqref{full-retention-tail-derivatives} gives $v_C''\geq0$ and $v_C'>0$, so endpoint comparison again selects $u=1$.  If $d>0$, then $v_C''<0$. The $C^2$ match gives $H(b_2)\geq0$: it is positive when $b_2>x^\star$ and zero when $b_2=x^\star$. By \eqref{regI-H-tail}, $H(x)>0$ for $x>b_2$ and $H(b_2)\geq0$, so full retention maximizes the concave Hamiltonian on the tail. The derivative geometry and limits above, the continuous threshold just checked, and \eqref{cheap-S-barrier-system} verify the hypotheses of Lemma \ref{lmax1}, which gives the periodic selector; at $b_2$ waiting and paying down to $b_1$ both maximize. At $b_2$, the first- and second-derivative matches preserve the continuous selector $u=1$ and identify the two regional HJB equations. Thus the full HJB also holds at both $x^\star$ and $b_2$. 

In configuration D, the power derivative decreases through one at $b_1$. On the middle branch $z$ strictly increases with $x$, so $\expo^{-z}$ strictly decreases. On the tail, \eqref{full-retention-tail-derivatives} and \eqref{cheap-tail-slope-matching} give a positive decreasing slope with limit $q_\gamma<1$.

For configuration D, the power branch is strictly concave. The derivatives following \eqref{cheap-QI} and $Q_I>0$ give strict concavity on the middle branch.  From \eqref{cheap-tail-slope-matching} and $\lambda_\gamma<0$ we get $y_b>q_\gamma$ and therefore $c_3=(y_b-q_\gamma)/\lambda_\gamma<0$; the final tail is strictly concave.  Moreover, the specialization of \eqref{int-QI} to $Q_0=0$ and $z<\ln(\kappa_\gamma/\rho)$ give $Q_I'>0$, so $\frac{v'}{v''}=-Q_I$
is strictly decreasing on the middle branch.  The power and tail quotient calculations above complete the quotient verification across the $C^2$ interfaces.

The preceding matching, positivity, strict concavity, quotient monotonicity and tail limits verify the hypotheses of Lemma \ref{lmax1}; the continuous threshold is $x_{\br}$ by $0<\mu Q_I/\sigma^2<1$ before the first contact and equality at it. The derivative pattern identifies $b_1$, and indifference at the constructed $b_2$ identifies the unique zero in \eqref{eq2}. Lemma \ref{lmax1} therefore gives the periodic selector \eqref{xi^*}. At $b_2$ both waiting and paying down to $b_1$ are optimal.

Lemma \ref{lmax1} also gives the continuous selector in D. The periodic gain vanishes at $b_2$, and the continuous selector reaches one at $x_{\br}$, so the matched derivatives give the HJB at both junctions. In each configuration the positive derivative and $v(0)=0$ give non-negativity, while \eqref{full-retention-tail-derivatives} gives \eqref{cheap-asymptotic-slope}; the verified hypotheses of Lemma \ref{lmax1} then give linear growth by Remark \ref{candidate-linear-growth}.
\end{proof}

\begin{proof}[Proof of Proposition \ref{cheap-boundary}]
The candidate \eqref{cheap-boundary-value} joins the power branch directly to the full-retention branch at $x^\star$. The critical intensity is defined by \eqref{ch2: gamma_cond_2}.

Equations \eqref{ch2: gamma_cond_1} and \eqref{cheap-D-B} give indifference at $b_2^\star=x^\star$. At that point the power branch has slope $y_\star>0$, satisfies \eqref{int-hjb-N} with $d=0$, and reaches retention one by \eqref{cheap-power-control}; its second derivative is $-\mu y_\star/\sigma^2$. Equations \eqref{ch2: gamma_cond_2} and \eqref{cheap-a-gamma} identify $y_\star=p_{\bar\gamma_1}$ and give $c_\star=-(\mu/\sigma^2)y_\star/\bar\lambda^2$. The coincident-threshold case of Lemma \ref{common-saturation-matching} therefore proves the value and two derivative matches. Since $\omega_*>1$ and $0<p<1$, we have $y_\star<1$. The slope identity \eqref{matched-saturation-slope} gives $y_\star>\bar q$, so \eqref{full-retention-tail-derivatives}, evaluated at $\gamma=\bar\gamma_1$ with $\bar{x}_{0}=x^\star$ and $d_0=y_\star$, gives a slope in $(0,1)$ on the tail. The power-branch derivative decreases through one at $b_1^\star$, so $v(x)-x$ attains its global maximum at $b_1^\star$. Together with indifference this identifies the constructed $b_2^\star$ with the zero in \eqref{eq2}.
The power branch is strictly concave.  The identity $y_\star>\bar q$ and $\bar\lambda<0$ gives $c_\star<0$, so the tail is also strictly concave.  Their second derivatives match at $x^\star$.  Furthermore, $v'/v''=x/(p-1)$ on the power branch and the exponential-tail quotient is strictly decreasing by \eqref{full-retention-tail-ratio}; their values agree at $x^\star$ because $x^\star/(p-1)=-\sigma^2/\mu$.   Hence Lemma \ref{lmax1} applies.
Lemma \ref{lmax1} gives both selectors, including the tie at $b_2^\star$, and Remark \ref{candidate-linear-growth} gives growth.  The feedback specified in Proposition \ref{cheap-boundary} is Lipschitz and takes values in $[0,1]$. The matched regional equations, zero intervention gain and coincident retention controls give the HJB also at $x^\star$. The construction preceding Theorem \ref{ver0} gives an admissible strategy: the feedback is progressive, and the threshold payment is $\mathcal H_{T_i-}$-measurable and lies between zero and the pre-payment surplus. Theorem \ref{ver0} then proves optimality. 
\end{proof}

\end{document}